\documentclass[11pt,letterpaper]{amsart}
\usepackage[T1]{fontenc}
\usepackage{mathpazo,euler,microtype}
\usepackage{amsmath,amssymb,mathtools,tikz-cd}
\usepackage{booktabs}
\usepackage[margin=1in]{geometry}
\usepackage{enumerate,xcolor}
\usepackage{comment}
\usepackage{xcolor}
\definecolor{linkcolor}{RGB}{72,162,162}
\definecolor{linkblue}{RGB}{0,97,153}
\usepackage[colorlinks=true,linkcolor=linkblue,citecolor=linkcolor,
urlcolor=black,bookmarksopen=true]{hyperref}
\AtBeginDocument{\DeclareFontShape{T1}{ppl}{m}{up}{<->ssub*ppl/m/n}{}\DeclareFontShape{T1}{ppl}{b}{up}{<->ssub*ppl/b/n}{}}
\allowdisplaybreaks[2]
\newtheorem{theorem}{Theorem}[section]
\newtheorem{proposition}[theorem]{Proposition}
\newtheorem{lemma}[theorem]{Lemma}
\newtheorem{corollary}[theorem]{Corollary}
\theoremstyle{definition}
\newtheorem{definition}[theorem]{Definition}
\newtheorem{example}[theorem]{Example}

\theoremstyle{remark}
\newtheorem{remark}[theorem]{Remark}
\newcommand{\PP}{\mathbb{P}}

\newcommand{\bbZ}{\mathbb{Z}}
\newcommand{\cO}{\mathcal{O}}
\newcommand{\cF}{\mathcal{F}}

\DeclareMathOperator{\Sym}{Sym}
\DeclareMathOperator{\Tor}{Tor}
\DeclareMathOperator{\Ext}{Ext}
\DeclareMathOperator{\Hom}{Hom}
\DeclareMathOperator{\im}{im}
\DeclareMathOperator{\coker}{coker}

\DeclareMathOperator{\rank}{rank}

\DeclareMathOperator{\Proj}{Proj}

\hypersetup{pdftitle={Weighted Koszul cohomology and kernel bundles},pdfauthor={Peter Yi Wei}}

\makeatletter
\renewcommand{\subsection}{%
  \@startsection{subsection}{2}{\z@}%
    {3pt plus 1pt minus 1pt}{-.5em}%
    {\normalfont\bfseries}}
\makeatother

\begin{document}
\pagestyle{plain}
\address{Department of Mathematics,University of Arkansas, 850 W Dickson Street, Fayetteville, AR 72701}
\email{\href{mailto:peterwei.math@gmail.com}{peterwei.math@gmail.com}}
\title{On the Geometry of Weighted Syzygies}
\author{Peter Yi Wei}
\begin{abstract}
We study weighted syzygies of projective varieties by means of
kernel bundles. We introduce weighted Koszul cohomology and
prove weighted analogues of Green's syzygy, duality and
hyperplane section theorems. In characteristic zero, we realize
weighted syzygies of smooth projective varieties as ordinary
syzygies on smooth finite covers.

On curves, we determine the sharp range of weighted $(N_p)$ for powers of the hyperelliptic pencil and generalize a theorem of Brown and Erman to nonspecial log linear series. Using
weighted pencils, we bound the degrees of the generators and syzygies of section rings and give a geometric description of the extremal syzygies when the bound on the generator
weights is attained.
\end{abstract}
\maketitle

\section{Introduction}\label{sec:introduction}
\begingroup
\renewcommand{\thetheorem}{\Alph{theorem}}

A central theme in the study of syzygies is the relation between
the positivity of a line bundle and the degrees of the defining
equations and higher syzygies of the associated embedding.
One of the starting points of the modern theory is Green's
$(2g+1+p)$ theorem~\cite{green-koszul}. If $L$ is a line bundle
on a smooth projective curve $C$ of genus $g$, then for $p\geq0$,
\[
 \deg L\geq 2g+1+p
 \quad\Longrightarrow\quad
 L\text{ satisfies property }(N_p).
\]
In other words, in the minimal graded free resolution $F_\bullet$
of the section ring $R(C,L)$ over $S=\Sym H^0(C,L)$, we have
$F_0=S$ and $F_i$ is generated in degree $i+1$ for $1\leq i\leq p$.
The first two cases recover the classical theorems of Castelnuovo
\cite{castelnuovo-multiples} on normal generation and of Saint-Donat
and Fujita~\cite{saint-donat-curves,fujita-equations} on generation
of the ideal by quadrics.

Higher-dimensional analogues of Green's theorem have been
established for adjoint linear series
\cite{ein-lazarsfeld-arbitrary,pareschi-abelian,bangere-lacini-adjoint}.
For secant varieties~\cite{ein-niu-park-secant} and symmetric
products of curves~\cite{niu-wei-symmetric}, the degree of a line
bundle on the underlying curve again gives bounds on the degrees
of the syzygies. See also Park's survey~\cite{park-survey}.

To what extent does this principle persist for line bundles
of small degree? When $0<\deg L\leq2g$, $L$ need not be normally
generated or even very ample. For instance, the canonical map
of a complex hyperelliptic curve $C$ of genus $g\geq3$ is two-to-one
onto a rational normal curve, but adjoining the $g-2$ generators
of degree two gives an embedding $C\hookrightarrow\PP(1^g,2^{g-2})$.
We study the \emph{weighted syzygies} of this embedding and show
that $g-2$ is precisely the first index at which weighted $(N_p)$
fails (Theorem~\ref{thm:intro-weighted-hyperelliptic}).

More generally, let $L$ be an ample line bundle on an integral
projective variety $X$ of positive dimension over an algebraically
closed field $\mathbf{k}$. Put
$R=R(X,L):=\bigoplus_{m\geq0}H^0(X,L^m)$. Since $X\simeq\Proj R$,
a graded presentation $R\simeq\mathbf{k}[x_0,\ldots,x_r]/I$
with $\deg x_i=d_i>0$ gives an embedding
$X\hookrightarrow\PP(d_0,\ldots,d_r)$. For a minimal presentation,
both the weights and the graded Betti numbers are intrinsic to
$(X,L)$ (Proposition~\ref{prop:minimal-series-invariance}).
Motivated by recent work on weighted syzygies
\cite{brown-erman-linear-syzygy,banks-ramkumar-minimal,banks-cobb-sayrafi}
and nonstandard graded free resolutions
\cite{brown-erman-strands,brown-erman-positivity}, we are led
to the following question. \emph{How does the geometry of $(X,L)$
determine the weights of the minimal generators of $R$ and
the degrees of their syzygies?}

\subsection{Weighted Koszul cohomology}
\label{subsec:intro-kernel-bundles}
We approach this question by extending the kernel bundle method
of Green and Lazarsfeld~\cite{green-lazarsfeld-boundary} to the
weighted setting, as suggested by Brown and Erman
\cite[\S7.3]{brown-erman-linear-syzygy}.\footnote{As Daniel Erman
informed the author, the idea of a weighted kernel bundle has
been in the air for some time. Several people, including Erman
himself, Maya Banks and Juliette Bruce, had anticipated the
definition used here.} Let
$W=\bigoplus_{m\geq1}W_m\subseteq R_+$ be a \emph{weighted
series}, i.e., a finite-dimensional graded subspace. Put
$S=S(W)=\Sym_{\mathbf{k}}W$, with $W_m$ in degree $m$, and
$T=T(W)=\im(S\to R)$. We say that $W$ \emph{normally generates}
$R$ if $T=R$. Even when $W$ embeds $X$ in $\PP(W):=\Proj S$,
$T$ may be strictly smaller than $R$.

Following Brown and Erman
\cite[Definition~4.12 and Remark~4.13]{brown-erman-linear-syzygy},
we measure the linearity of weighted syzygies by the Koszul
resolution of $\mathbf{k}$ over $S$. The largest degree of a minimal generator of its
$(i+1)$-th term is $\overline w^{\,i+1}$, the sum of the $i+1$
largest weights of $W$, counted with multiplicity.
For $W$ base-point-free and $p\geq1$, we say that $R$ satisfies
\emph{weighted property $(N_p)$ over $S$} if
\[
 \beta_{i,j}(R,W):=\dim_{\mathbf{k}}\Tor_i^S(R,\mathbf{k})_j=0
 \qquad\text{for }1\leq i\leq p,\quad j>\overline w^{\,i+1}.
\]
For a closed immersion, Brown and Erman
\cite[Definitions~1.2 and~3.13]{brown-erman-linear-syzygy}
impose the same bounds on the resolution of $T$ and require
$H^1_{S_+}(T)=0$. The two definitions agree when $T=R$.

In the Koszul complex computing $\Tor_p^S(R,\mathbf{k})_{p+q}$,
a wedge of weight $m$ has coefficients in $H^0(X,L^{p+q-m})$.
This leads us to consider the twisted evaluation map
\[
 \phi_W:\widetilde W:=\bigoplus_{m\geq1}W_m\otimes L^{-m}
 \longrightarrow\cO_X.
\]
The series $W$ is base-point-free if and only if $\phi_W$ is surjective.
For a coherent sheaf $\mathcal F$ on $X$, $p\geq0$ and
$q\in\bbZ$, we define the \emph{weighted Koszul cohomology group}
$K_{p,q}(X,\mathcal F,L;W)$ as the middle cohomology 
\[
 H^0(X,\wedge^{p+1}\widetilde W\otimes\mathcal F\otimes L^{p+q})
 \xrightarrow{d_{p+1,q-1}}
 H^0(X,\wedge^p\widetilde W\otimes\mathcal F\otimes L^{p+q})
 \xrightarrow{d_{p,q}}
 H^0(X,\wedge^{p-1}\widetilde W\otimes\mathcal F\otimes L^{p+q}),
\]
where the differentials are induced by contraction with $\phi_W$.
For $\mathcal F=\cO_X$ we write $K_{p,q}(X,L;W)$.

\begin{theorem}[Theorem~\ref{thm:weighted-syzygy} and
Proposition~\ref{prop:weighted-kernel-bundle}]
\label{thm:intro-weighted-syzygy}
Put $B=\bigoplus_{m\in\bbZ}H^0(X,\mathcal F\otimes L^m)$. Then
\[
 K_{p,q}(X,\mathcal F,L;W)\simeq\Tor_p^S(B,\mathbf{k})_{p+q}.
\]
If $W$ is base-point-free, let $M_{\widetilde W}=\ker\phi_W$
be the weighted kernel bundle. Then
\[
 K_{p,q}(X,\mathcal F,L;W)\simeq
 \ker\big[H^1(X,\wedge^{p+1}M_{\widetilde W}\otimes\mathcal F\otimes L^{p+q})
 \longrightarrow H^1(X,\wedge^{p+1}\widetilde W\otimes\mathcal F\otimes L^{p+q})\big].
\]
\end{theorem}

Thus weighted $(N_p)$ amounts to the vanishing of
$K_{i,j}(X,L;W)$ for $1\leq i\leq p$ and
$i+j>\overline w^{\,i+1}$.
The kernel bundle description also yields a weighted version of
Green's duality theorem (Theorem~\ref{thm:weighted-duality}).

A key ingredient in our applications is the filtration of
$\wedge^p M_{\widetilde W}$ induced by a weighted subseries
$U\subseteq W$. If $W=U\oplus V$ is base-point-free and
$\im\phi_U=\cO_X(-D)$ for an effective Cartier divisor $D$,
possibly zero, Proposition~\ref{prop:weighted-kernel-comparison}
gives an exact sequence
\[
 0\longrightarrow\ker\phi_U\longrightarrow M_{\widetilde W}
 \longrightarrow\Gamma_{V,D}\longrightarrow0,
 \qquad\Gamma_{V,D}:=\ker(\widetilde V\to\cO_D).
\]
Taking $U=W_1$, we apply this filtration to hyperelliptic
curves ($D=0$) and log linear series ($D>0$) in
Theorems~\ref{thm:intro-weighted-hyperelliptic} and
\ref{thm:intro-log-series}, respectively.

\subsection{Weighted syzygies via finite covers}
\label{subsec:intro-finite-cover}

A sufficiently high power of $L$ is very ample and normally
generated. Passing to $L^m$, however, replaces $R$ by its
$m$-th Veronese subring. We show that by passing to a finite
cover of $X$, one can realize the entire weighted Betti table
of $R$ as that of a projectively normal embedding.

\begin{theorem}[Theorem~\ref{thm:finite-cover-comparison} and
Corollary~\ref{cor:finite-cover-smooth}]
\label{thm:intro-finite-cover}
Suppose that $\operatorname{char}(\mathbf{k})=0$, $X$ is smooth
and $W$ normally generates $R$. Let $d_0,\ldots,d_r$ be the
weights of $W$. There is a finite flat cover $\pi:Y\to X$ of
degree $\prod_{i=0}^r d_i$ with $Y$ smooth and integral such
that $H=\pi^*L$ is very ample and normally generated, and
\[
 K_{p,q}(X,\mathcal F,L;W)\simeq K_{p,q}(Y,\pi^*\mathcal F,H)
\]
for every coherent sheaf $\mathcal F$ on $X$.
\end{theorem}

More generally, for any nonzero weighted series $W$ in
characteristic zero, Theorem~\ref{thm:finite-cover-comparison}
realizes the graded Betti numbers of both $R$ and $T$ on a
finite cover with respect to a possibly incomplete linear series.

If $W$ minimally generates $R$, adjoining the generators of
higher weights to $W_1=H^0(X,L)$ preserves the linear strand
(Remark~\ref{rem:ordinary-weighted-comparison}). Thus in
Theorem~\ref{thm:intro-finite-cover} we have
\[
 K_{p,1}(X,L)\simeq K_{p,1}(X,L;W)\simeq K_{p,1}(Y,H)
 \qquad\text{for all }p\geq1.
\]

\subsection{Weighted syzygies of hyperelliptic curves}
\label{subsec:intro-hyperelliptic}

Let $C$ be a hyperelliptic curve of genus $g\geq3$ in
characteristic zero. Theorem~\ref{thm:intro-finite-cover}
gives a cover $\pi:Y\to C$ of degree $2^{g-2}$ with $Y$
smooth. The embedding $Y\hookrightarrow\PP^{2g-3}$ by
$|\pi^*\omega_C|$ is projectively normal and has the same
linear Betti numbers as the rational normal curve
$\varphi_{\omega_C}(C)\subseteq\PP^{g-1}$.

To study the syzygies beyond the linear strand, we work directly
with the hyperelliptic pencil. More generally, let $C$ be a
hyperelliptic curve of genus $g\geq2$ in characteristic different
from two. Let $f:C\to\PP^1$ be the hyperelliptic map and put
$A=f^*\cO_{\PP^1}(1)$ and $L=A^k$, $1\leq k\leq g$.
The first anti-invariant sections of $R(C,L)$ occur in weight
$d=\lceil(g+1)/k\rceil$ and span a subspace
$W_d\simeq H^0(\PP^1,\cO_{\PP^1}(r-1))$, where $r=dk-g$.
In forming $\PP(W_d)$ we place $W_d$ in degree one.

\begin{theorem}[Lemma~\ref{lem:hyp-generators} and
Theorem~\ref{thm:hyp-sharp}]
\label{thm:intro-weighted-hyperelliptic}
The series $W=H^0(C,L)\oplus W_d$ minimally generates $R(C,L)$
with weights $(1^{k+1},d^r)$. For $p\geq1$, $(C,L,W)$ satisfies
weighted $(N_p)$ if and only if $p<r$. Moreover, for
$1\leq p\leq r$, we have
\[
 K_{p,d(p+1)-p}(C,L;W)
 \simeq H^0\big(\PP(W_d),\Omega^{p-1}_{\PP(W_d)}(p+1)\big).
\]
In particular, $\beta_{p,d(p+1)}(C,L;W)=p\binom{r+1}{p+1}$.
\end{theorem}

In the embedding by $|L^d|$, the secant lines joining conjugate
points meet $\PP(W_d)$ in points spanning it. Projection from
$\PP(W_d)$ recovers $f$ followed by the $dk$-th Veronese
embedding of $\PP^1$ (Remark~\ref{rem:hyp-projection}).

\subsection{The weighted Lefschetz hyperplane theorem}
\label{subsec:intro-weighted-lefschetz}

Let $C\in|L|$ be a smooth hyperelliptic curve on a K3 surface
$X$. Since $L|_C\simeq\omega_C$, what does
Theorem~\ref{thm:intro-weighted-hyperelliptic} imply for the
weighted syzygies of $(X,L)$?

We extend Green's hyperplane section theorem
\cite[Corollary~(3.b.4) and Theorem~(3.b.7)]{green-koszul}
to sections of arbitrary weight. For minimal generating series,
the key distinction is whether the defining section can be
chosen as a minimal generator of $R$.

\begin{theorem}[Theorem~\ref{thm:weighted-lefschetz} and
Corollaries~\ref{cor:weighted-lefschetz-minimal}
and~\ref{cor:weighted-lefschetz-Np}]
\label{thm:intro-weighted-lefschetz}
Let $\dim X\geq2$ and let $0\neq s\in R_d$, $d\geq1$, cut out
an integral divisor $Y$. Suppose that the restriction map
$R\to R_Y:=R(Y,L|_Y)$ is surjective. Let $W$ and $V$ minimally
generate $R$ and $R_Y$, respectively. Denote by $[s]$ the
class of $s$ in $R_+/R_+^2$. Then
\[
 \beta_{i,j}(R_Y,V)=
 \begin{cases}
 \beta_{i,j}(R,W),&[s]\neq0,\\
 \beta_{i,j}(R,W)+\beta_{i-1,j-d}(R,W),&[s]=0.
 \end{cases}
\]
Here $\beta_{-1,j}=0$. If $V$ satisfies weighted $(N_p)$, then so does $W$.
The converse holds if $\sum_{a\geq d}\dim V_a\geq p+1$.
\end{theorem}

Thus restriction to a hyperplane section defined by a minimal
generator preserves the graded Betti numbers but may change
the range of weighted $(N_p)$. For instance, let $L$ be ample
and base-point-free on a complex K3 surface $X$ with
$L^2=2g-2$, $g\geq4$. Suppose that a general $C\in|L|$ is
hyperelliptic and take a general $D\in|2L|$. Then $(X,L)$,
$(C,\omega_C)$ and $(D,L|_D)$ have the same graded Betti
numbers. Restriction to $D$ removes one generator of weight
two, so weighted $(N_p)$ first fails at $p=g-3$ on $D$ and
at $p=g-2$ on $X$ and $C$
(Proposition~\ref{prop:weighted-lefschetz-k3}).
Taking $g=p+3$, we see that the bound $p+1$ in
Theorem~\ref{thm:intro-weighted-lefschetz} is sharp for
every $p\geq1$.

\subsection{Weighted pencils on curves}
\label{subsec:intro-weighted-pencils}

On a curve, we can carry the reduction in
Theorem~\ref{thm:intro-weighted-lefschetz} one step further.
Let $C$ be a smooth projective curve, $L$ an
ample line bundle on $C$ and $R=R(C,L)$. Two sections
$x\in R_a$ and $z\in R_b$ of positive weights with disjoint
zero divisors span a \emph{weighted pencil} $U$ of weights
$(a,b)$. Castelnuovo's base-point-free pencil trick takes
the form (Proposition~\ref{prop:wp-trick})
\[
 0\longrightarrow L^{-a-b}\xrightarrow{(-z,x)}
 L^{-a}\oplus L^{-b}\xrightarrow{(x,z)}\cO_C\longrightarrow0.
\]
It follows that $R$ is free of rank $ab\deg L$ over
$\mathbf{k}[x,z]$ (Corollary~\ref{cor:wp-section-ring}).
Thus if $U\subseteq W$, passing to the Artinian reduction
$A_R:=R/(x,z)$ over $S(W/U)$ preserves the graded Betti
numbers (Lemma~\ref{lem:weighted-regular-reduction}).

A base-point-free weighted series $W$ need not contain a
weighted pencil, but its coordinate ring $T=T(W)$ always
does. For a weighted pencil $U\subseteq T$, putting $Q=R/T$,
the pencil trick gives (Proposition~\ref{prop:wp-cm}) $T\text{ is Cohen--Macaulay}
 \Longleftrightarrow
 Q\xrightarrow{(-z,x)}Q(b)\oplus Q(a)
 \text{ is injective}$.

\subsection{Weighted syzygies of log linear series}
\label{subsec:intro-log-series}

Even when $W$ embeds $C$, the rings $T$ and $R$ may differ
already in degree one. How does this affect their syzygies?

Let $D>0$ be an effective divisor on $C$ and put $A=L(-D)$.
Suppose that $A$ is globally generated and nonspecial.
Consider a base-point-free \emph{log linear series of type $D$}
\[
W=H^0(C,A)\oplus V,\qquad V=\oplus_{a\geq2}W_a.
\]
Then $Q_1\simeq H^0(D,L|_D)$, so $\dim Q_1=\deg D$.
Put $m=\dim V\geq1$ and $\lambda(V)=\sum_{a\geq2}a\dim W_a$.

For a log complete series of type $(D,d)$, $d\geq2$, $V=W_d$
is a complement to the image of $\Sym^d W_1$ in $H^0(C,L^d)$.
Brown and Erman~\cite[Theorems~1.4 and~1.5]{brown-erman-linear-syzygy}
proved that if $\deg A\geq2g+1+p$, $p\geq0$, then $T$ is
Cohen--Macaulay and the embedding satisfies weighted
$(N_{p+d\deg D})$. Under this degree hypothesis, $A$ is normally
generated, so $d\deg D=\dim W_d=m$. We prove the same shift holds
when the additional sections have different weights.

\begin{theorem}[Theorem~\ref{thm:log-series-Np},
Proposition~\ref{prop:log-series-comparison} and
Corollary~\ref{cor:log-coordinate-Np}]
\label{thm:intro-log-series}
For $1\leq i\leq\dim W-2$ and $i+j>\overline w^{\,i+1}$, we have
\[
 K_{i,j}(C,L;W)\simeq
 \begin{cases}
 K_{i-m,2}(C,A),
 & i\geq m,\quad i+j=\overline w^{\,i+1}+1,\\[2pt]
 0,&\text{otherwise}.
 \end{cases}
\]
In particular, if $\deg A>0$, then for every $p\geq0$,
\[
 (C,A)\text{ satisfies ordinary }(N_p)
 \quad\Longleftrightarrow\quad
 R\text{ satisfies weighted }(N_{p+m})\text{ over }S(W).
\]
If $W$ embeds $C$ and $T$ is Cohen--Macaulay, the inclusion
$T\hookrightarrow R$ induces isomorphisms on
$\Tor_i^{S(W)}(-,\mathbf{k})_{i+j}$ in the above range.
If, moreover, $\deg A>0$, the equivalence holds also for
the embedding $C\subseteq\PP(W)$ in the sense of Brown and Erman.
\end{theorem}

Thus the shift in $(N_p)$ depends only on the number of
additional sections, regardless of their weights. For log
complete series, Green's theorem recovers Brown and Erman's
bound. If $g\geq2$ and $\deg A=2g+p$ with $p\geq1$, it
follows from~\cite[Theorem~2]{green-lazarsfeld-boundary}
that the embedding fails weighted $(N_{p+d\deg D})$ precisely
when $C$ is hyperelliptic or $|A|$ admits a $(p+2)$-secant
$p$-plane.

It remains to determine when $T$ is Cohen--Macaulay. Suppose
that $W$ embeds $C$. For a weighted pencil
$\langle x,z\rangle\subseteq T$ of weights $(1,d)$, the pencil
criterion reduces to the injectivity of $z:Q\to Q(d)$
(Corollary~\ref{cor:wp-division}). We show that $\{\dim Q_n, n \geq 0\}$ determines whether $T$ is Cohen--Macaulay.

For $P\in C$, let $e_P$ be the greatest common divisor of the
weights of the coordinates nonvanishing at $P$. Put
$\delta=\operatorname{lcm}\{e_P:P\in\operatorname{Supp}(D)\}$
and $M=\max\{a:W_a\neq0\}$. By
Proposition~\ref{prop:finite-cover-degrees}, for $n\gg0$ we have
$Q_n=0$ if and only if $\delta\mid n$.

\begin{theorem}[Theorem~\ref{cor:log-cm-hilbert}]
\label{thm:intro-log-periodicity}
The sequence $\{\dim Q_n\}_{n\geq0}$ has least eventual period
$\delta$. It is periodic from degree zero if and only if $T$
is Cohen--Macaulay, or equivalently, if
$\dim Q_\ell=\dim Q_{\ell+\delta}$ for every $0\leq\ell\leq M$.
\end{theorem}

For instance, if $\delta=1$, then $T$ cannot be Cohen--Macaulay
since $Q_0=0$ and $\dim Q_1=\deg D>0$. In
Example~\ref{ex:log-series-multiple-weights}, we construct log
linear series with arbitrarily many distinct higher weights
for which $T$ is Cohen--Macaulay.

\subsection{Extremal syzygies and weighted pencils}
\label{subsec:intro-extremal-syzygies}

To test whether $T$ is Cohen--Macaulay, we used a weighted
pencil in $T$. What can we say about the syzygies of $R$ if
two of its minimal generators form a weighted pencil?
Suppose that $g\geq1$ and $W=U\oplus V$ minimally generates
$R$, where $U$ is a weighted pencil of weights $(a,b)$. Put
$\tau=\max\{n\in\bbZ:H^1(C,L^n)\neq0\}$ and $D=a+b+\tau$.
By Corollary~\ref{cor:wp-section-ring}, the last nonzero piece
of $A_R$ is $(A_R)_D\simeq H^1(C,L^\tau)$. For the weights
$v_1\leq\cdots\leq v_s$ of $V$, let $\underline v_p$ and
$\overline v^{\,p}$ denote the sums of the $p$ smallest and
the $p$ largest, respectively.

\begin{theorem}[Proposition~\ref{prop:pencil-generator-bounds} and
Theorems~\ref{thm:sharp-pencil-support}
and~\ref{thm:sharp-weighted-pencil-Np}]
\label{thm:intro-pencil-bounds}
There are at most $ab\deg L+1$ minimal generators, all of weight
at most $D$. For $p\geq1$,
\[
 K_{p,q}(C,L;W)\neq0\quad\Longrightarrow\quad
 1\leq p\leq s,\qquad
 \underline v_p+v_1\leq p+q\leq\overline v^{\,p}+D.
\]
The upper bound is attained for $p=s$. The lower bound is attained
in every column if and only if it is attained for $p=s$, or
equivalently, if $K_{0,a+b-v_1}(C,\omega_C,L;W)\neq0$.

If $\gamma=\dim W_D>0$, the upper bound is attained in every
column and weighted $(N_p)$ first fails at $p=\gamma$. Moreover,
the pencil determines a linear subsystem
$\PP(W_D)\subseteq|\omega_C\otimes L^{-\tau}|$, where $W_D$
is placed in degree one. For $1\leq p\leq\gamma$ we have
\[
 K_{p,(p+1)D-p}(C,L;W)\simeq
 H^0\big(\PP(W_D),\Omega^{p-1}_{\PP(W_D)}(p+1)\big).
\]
In particular, $\beta_{p,(p+1)D}=p\binom{\gamma+1}{p+1}$.
\end{theorem}

When $W_D\neq0$, the extremal syzygies admit the same description
as in Theorem~\ref{thm:intro-weighted-hyperelliptic}. In the
hyperelliptic case, $\PP(W_d)$ is the center of projection
from the embedding by $|L^d|$ onto a rational normal curve
(Remark~\ref{rem:hyp-projection}). Here the weighted pencil
$U$ realizes $\PP(W_D)$ as a linear subsystem of the residual
series $|\omega_C\otimes L^{-\tau}|$.
In this case the resolution is pure if and only if
$v_1=\cdots=v_s=D$ (Corollary~\ref{cor:weighted-pencil-pure}).

For $L=\cO_C(dP)$, $d\geq1$, the pencil in
Proposition~\ref{prop:pointed-minimal-pencil} recovers the bounds
of Banks, Cobb and Sayrafi~\cite[Theorems~A and~B]{banks-cobb-sayrafi}.

If $L$ is nonspecial and base-point-free, taking $a=b=1$ gives
$D=2$ and $\gamma=\dim K_{0,2}(C,L)$. In this case the lower
bound in Theorem~\ref{thm:intro-pencil-bounds} is attained in
every column if and only if $\varphi_L(C)$ is a rational normal
curve (Corollary~\ref{cor:nonspecial-weighted-Np}).

\subsection*{Organization}

In Section~\ref{sec:weighted-koszul-cohomology}, we develop
weighted Koszul cohomology via kernel bundles and in
Section~\ref{sec:finite-cover-comparison}, we relate it to
ordinary Koszul cohomology on finite covers. We study the
weighted syzygies of hyperelliptic curves in
Section~\ref{sec:hyperelliptic} and extend the results to K3
surfaces via the weighted Lefschetz hyperplane theorem in
Section~\ref{sec:weighted-lefschetz}. Finally, we establish
the weighted pencil trick in Section~\ref{sec:wp-cm} and apply
it to log linear series in Section~\ref{sec:log-series} and
to extremal syzygies in Section~\ref{sec:sharp-weighted-pencil}.

\subsection*{Acknowledgments}

The author thanks Michael Brown, Juliette Bruce, Daniel Erman, Lawrence Ein, Gavril Farkas, Michael Kemeny, Wenbo Niu and John Voight for their encouragement and discussions on weighted syzygies.

He is also grateful to the seminar organizers at Auburn
University, the University of Illinois Chicago and Brown University
for their invitations and hospitality. A conversation with John Cobb at Auburn improved the application of weighted pencils. Discussions with Maya Banks at UIC inspired the comparison
via finite covers in Section~\ref{sec:finite-cover-comparison},
and a question of Dan Abramovich during the author's talk at
Brown led to the example of hyperelliptic K3 surfaces in
Subsection~\ref{subsec:hyperelliptic-k3}.

Most of this paper was written during the Fall 2026 semester
program \emph{Computations on K3 Surfaces and Related Varieties}
at ICERM. The author thanks the organizers and staff for making
his stay so pleasant. Special thanks go to Yinan Dong, Yinrui Liu
and Zhuoning Zou for a warm Christmas dinner in 2025, during
which one of the key ideas of this paper took shape.
\subsection*{AI usage statement}

The author used ChatGPT-6.3 Astra primarily to improve the
exposition and clarity of the manuscript, as well as to explore
examples, refine proof strategies and search for references.
The author takes full responsibility for the contents of the paper.

\endgroup

\section{Weighted Koszul cohomology}\label{sec:weighted-koszul-cohomology}

The formalism in this section works over an arbitrary field $\mathbf{k}$.

\subsection{Weighted series and weighted Koszul complex}\label{subsec:weighted-series}

Let $X$ be an integral projective variety of dimension $\geq 1$ over $\mathbf{k}$,
and let $L$ be an ample line bundle on $X$. The section ring
\[
R:=R(X,L)=\bigoplus_{m\geq 0}R_m,\qquad R_m:=H^0(X,L^m),
\]
is a finitely generated graded $k$-algebra by~\cite[Tag~0B5T]{Stacks},
and it is a domain since $X$ is integral. Moreover, the canonical
morphism $X\to\Proj R$ is an isomorphism by~\cite[Tag~0C6J]{Stacks}.

A \emph{weighted series} of $(X,L)$ is a finite-dimensional graded subspace
\[
W=\bigoplus_{m\geq1}W_m\subseteq
\bigoplus_{m\geq1}H^0(X,L^m)=R_+.
\]
Put $r=r(W):=\dim W-1$. Let $S(W)=\Sym_{\mathbf{k}} W$, with
$W_m$ in degree $m$. Denote $\PP(W):=\Proj S(W)$ as weighted projective space. Choosing a homogeneous
basis $\{x_0,\ldots,x_r\}$ of $W$ identifies $S(W)$ with the weighted
polynomial ring $\mathbf{k}[x_0,\ldots,x_r]$, where $\deg x_i=d_i\geq1$.
The inclusion $W\subseteq R_+$ extends to a homomorphism of graded
$\mathbf{k}$-algebras
\[
\varphi(W)\colon S(W)\longrightarrow R,
\]
which yields a rational map
\begin{equation}\label{eq:weighted-rational-map}
\varphi_W\colon X\dashrightarrow\PP(W).
\end{equation}

Although we are primarily interested in the case where $\varphi_W$
is a closed immersion, the definition of weighted Koszul cohomology
given below applies to any weighted series.

Since $R$ is a domain, $I_X:=\ker(\varphi(W))$ is a homogeneous
prime ideal of $S(W)$. Put
\[
T(W):=\im(\varphi(W))\simeq S(W)/I_X\subseteq R.
\]
$T(W)$ is the homogeneous coordinate ring of the
closure of $\varphi_W(X)$ in $\PP(W)$. Even when $\varphi_W$ is a
closed immersion, the inclusion $T(W)\subseteq R$ may be strict.
This occurs, for instance, for the log complete series of Brown and
Erman~\cite{brown-erman-linear-syzygy}. We will compare the syzygies
of the two rings in Section~\ref{sec:log-series}.

For each $m\geq1$, let $\mathrm{ev}_m:W_m\otimes\cO_X\to L^m$
denote the evaluation map. Twisting each $\mathrm{ev}_m$ by $L^{-m}$
and taking their direct sum gives the evaluation map
\[
\phi_W\colon\widetilde W:=\bigoplus_{m\geq1}W_m\otimes L^{-m}
\longrightarrow\cO_X.
\]
Under $X\simeq\Proj R$, it is the sheafification of the graded
multiplication map $\bigoplus_m W_m\otimes_k R(-m)\to R$.
Let $I:=WR=S(W)_+R$ be the ideal of $R$ generated by $W$, and let
$Z:=\Proj(R/I)$ be the common zero locus of $W$. Then
$\im(\phi_W)=\widetilde I=\mathcal I_{Z/X}$. We say that $W$ is
\emph{base-point-free} if $Z=\varnothing$, or equivalently, if
$\phi_W$ is surjective. In this case the sections of $W$ define
a morphism $\varphi_W:X\to\PP(W)$.
\begin{remark}\label{rem:weighted-series-module-finite}
A weighted series $W$ is base-point-free if and only if $R$ is
finite as a graded $S(W)$-module. Indeed, since $R/I$ is a
finitely generated graded $\mathbf{k}$-algebra, we have
$\Proj(R/I)=\varnothing$ if and only if
$\dim_{\mathbf{k}}(R/I)<\infty$. Since $I=S(W)_+R$,
the assertion follows by lifting a homogeneous basis of $R/I$
to $R$ and arguing by induction on the degree.
\end{remark}

Let $W$ be a weighted series. Put
$\overline W:=\bigoplus_{m\geq1}W_m(-m)$, where each $W_m$ is
regarded as a vector space, so that $W_m(-m)$ is concentrated
in degree $m$. The augmented \emph{weighted Koszul complex}
\[
K_\bullet^W(\mathbf{k})\colon\ 0\longrightarrow
\wedge^{r+1}\overline W\otimes S(W)\longrightarrow\cdots
\longrightarrow\wedge^2\overline W\otimes S(W)
\longrightarrow\overline W\otimes S(W)
\longrightarrow S(W)\longrightarrow \mathbf{k}\longrightarrow0
\]
is a graded free resolution of the residue field $\mathbf{k}$.

On $X$, contraction with $\phi_W$ defines the Koszul complex of sheaves on $X$
\[
\cdots\longrightarrow\wedge^{p+1}\widetilde W
\xrightarrow{d_{p+1}^W}\wedge^p\widetilde W
\xrightarrow{d_p^W}\wedge^{p-1}\widetilde W\longrightarrow\cdots
\longrightarrow\widetilde W\xrightarrow{\phi_W}\cO_X\longrightarrow0,
\]
where, for local sections $s_1,\ldots,s_p$ of $\widetilde W$,
\[
d_p^W(s_1\wedge\cdots\wedge s_p)
=\sum_{i=1}^p(-1)^{i-1}\phi_W(s_i)\,
s_1\wedge\cdots\wedge\widehat{s_i}\wedge\cdots\wedge s_p.
\]
A wedge of $p$ sections of weights $d_{i_1},\ldots,d_{i_p}$
contributes a summand $L^{-(d_{i_1}+\cdots+d_{i_p})}$ to
$\wedge^p\widetilde W$. Thus, to obtain the part of total degree
$p+q$, we twist the entire complex by $L^{p+q}$.

\begin{definition}[weighted Koszul cohomology]\label{def:weighted-koszul-cohomology}
Let $\mathcal F$ be a coherent sheaf on $X$, and let $p\geq0$
and $q\in\bbZ$. We define the \emph{weighted Koszul cohomology group}
$K_{p,q}(X,\mathcal F,L;W)$ to be the middle cohomology of
\begin{equation}\label{eq:weighted-koszul-complex}
H^0(X,\wedge^{p+1}\widetilde W\otimes\mathcal F\otimes L^{p+q})
\xrightarrow{d_{p+1,q-1}}H^0(X,\wedge^p\widetilde W\otimes\mathcal F\otimes L^{p+q})
\xrightarrow{d_{p,q}}H^0(X,\wedge^{p-1}\widetilde W\otimes\mathcal F\otimes L^{p+q}),
\end{equation}
obtained by tensoring the Koszul complex of sheaves on $X$ with
$\mathcal F\otimes L^{p+q}$ and taking global sections.
If $\mathcal F=\cO_X$, we suppress it and write $K_{p,q}(X,L;W)$.
\end{definition}

In the classical case $W=W_1=H^0(X,L)$, we have
$\wedge^p\widetilde W=\wedge^p H^0(X,L)\otimes L^{-p}$.
Then~\eqref{eq:weighted-koszul-complex} becomes
\[
\wedge^{p+1}H^0(L)\otimes H^0(\mathcal F\otimes L^{q-1})\longrightarrow
\wedge^pH^0(L)\otimes H^0(\mathcal F\otimes L^q)\longrightarrow
\wedge^{p-1}H^0(L)\otimes H^0(\mathcal F\otimes L^{q+1}),
\]
so $K_{p,q}(X,\mathcal F,L;W)$ recovers the usual Koszul
cohomology group $K_{p,q}(X,\mathcal F,L)$.

\begin{theorem}[Weighted syzygy theorem]\label{thm:weighted-syzygy}
Let $\mathcal F$ be a coherent sheaf on $X$, and let $W$ be
a weighted series of $(X,L)$. Put
$B=\bigoplus_{m\in\bbZ}H^0(X,\mathcal F\otimes L^m)$.
Then for every $p\geq0$ and $q\in\bbZ$, we have
\[
K_{p,q}(X,\mathcal F,L;W)\simeq\Tor_p^{S(W)}(B,\mathbf{k})_{p+q}.
\]
If $B$ admits a minimal graded free resolution over $S(W)$ of the form
\[
F_\bullet\colon\ \cdots\longrightarrow
\bigoplus_j S(W)(-j)\otimes M_{1,j}(B,W)\longrightarrow
\bigoplus_j S(W)(-j)\otimes M_{0,j}(B,W)
\longrightarrow B\longrightarrow0,
\]
then $K_{p,q}(X,\mathcal F,L;W)\simeq M_{p,p+q}(B,W)$.
\end{theorem}

\begin{proof}
Computing $\Tor_p^{S(W)}(B,\mathbf{k})_{p+q}$ by the weighted Koszul
resolution of $k$, we obtain the middle cohomology of
\[
(\wedge^{p+1}\overline W\otimes B)_{p+q}\longrightarrow
(\wedge^p\overline W\otimes B)_{p+q}\longrightarrow
(\wedge^{p-1}\overline W\otimes B)_{p+q}.
\]
By the definitions of $\overline W$ and $\widetilde W$, we have
\[
(\wedge^i\overline W\otimes B)_{p+q}
\simeq H^0(X,\wedge^i\widetilde W\otimes\mathcal F\otimes L^{p+q}).
\]
Under these identifications the differentials are induced by
contraction with $\phi_W$. Thus the above complex is precisely
\eqref{eq:weighted-koszul-complex}. On the other hand, if we
compute $\Tor_p^{S(W)}(B,k)_{p+q}$ using $F_\bullet$, the
differentials of $F_\bullet\otimes_{S(W)}\mathbf{k}$ are zero by minimality.
This proves the second assertion.
\end{proof}

We write $\beta_{i,j}(B,W)=\dim_k\Tor_i^{S(W)}(B,\mathbf{k})_j$ for the
graded Betti numbers of $B$ over $S(W)$. In particular, taking
$\mathcal F=\cO_X$, we have $B=R$ and
\[
\beta_{p,p+q}(R,W)=\dim_{\mathbf{k}} K_{p,q}(X,L;W).
\]

\begin{remark}\label{rem:finite-generation}
The identification with $\Tor$ holds for any weighted series $W$, even when $B$ is not bounded below. 
As in~\cite[\S1.b]{green-koszul}, to obtain a minimal graded free resolution with each $M_{p,q}(B,W)$ finite-dimensional, it suffices
to assume that
\begin{equation}\label{eq:B-bounded-below}
H^0(X,\mathcal F\otimes L^m)=0\qquad\text{for }m\ll0.
\end{equation}
Under~\eqref{eq:B-bounded-below}, $B$ is finite over $R$ and
$\widetilde B=\mathcal F$. As in
Remark~\ref{rem:weighted-series-module-finite}, $B$ is finite over
$S(W)$ if and only if $\dim_{\mathbf{k}}(B/IB)<\infty$. This holds if and only if the associated sheaf $\mathcal F\otimes\mathcal O_Z$ vanishes, i.e. $\operatorname{Supp}\,\mathcal{F}\cap Z=\varnothing$. For a nonzero vector bundle $E$,
\eqref{eq:B-bounded-below} always holds. In this case $B$ is finite over $S(W)$ if and
only if $W$ is base-point-free. 
\end{remark}

Put $\lambda_m:=\dim W_m$. We call $\lambda(W):=\sum_{m\geq1}m\lambda_m$ the \emph{total weight} of $W$.

For later use, we recall the following duality for graded
Cohen--Macaulay modules, following the argument of Brown and
Erman~\cite[proof of Theorem~1.7]{brown-erman-linear-syzygy}.

\begin{lemma}\label{lem:weighted-cm-duality}
Put $S=S(W)$. Let $M$ be a finitely generated graded
Cohen--Macaulay $S$-module of codimension $c$ and denote by
\[
\omega_M:=\Ext^c_S\bigl(M,S(-\lambda(W))\bigr)
\]
its graded canonical module. Then for $0\leq i\leq c$ and
$j\in\bbZ$, we have a natural isomorphism
\[
\Tor_i^S(M,\mathbf{k})_j^\vee
\simeq \Tor_{c-i}^S(\omega_M,\mathbf{k})_{\lambda(W)-j}.
\]
\end{lemma}

\begin{proof}
Let $F_\bullet$ be the minimal graded free resolution of $M$
over $S$. By~\cite[Definition~13.36 and Theorem~13.37(2), (11)]{miller-sturmfels},
$F_\bullet$ has length $c$ and the complex with terms
\[
G_i=\Hom_S\bigl(F_{c-i},S(-\lambda(W))\bigr)
\]
is a minimal graded free resolution of $\omega_M$.
Reducing modulo $S_+$, we obtain
\[
(G_{c-i}\otimes_S\mathbf{k})_{\lambda(W)-j}
\simeq (F_i\otimes_S\mathbf{k})_j^\vee,
\]
as desired. To see the naturality, let $M\to N$ be a graded homomorphism
between two Cohen--Macaulay $S$-modules of codimension $c$.
This map lifts to a map of their minimal graded free resolutions.
Dualizing, we obtain a lift of the induced homomorphism
$\omega_N\to\omega_M$. The naturality follows by reducing
modulo $S_+$.
\end{proof}
We conclude this subsection with an observation on reduction
modulo a regular sequence. We will apply it to hyperplane
sections in Section~\ref{sec:weighted-lefschetz} and weighted
pencils in Section~\ref{sec:sharp-weighted-pencil}.

\begin{lemma}\label{lem:weighted-regular-reduction}
Let $B$ be a graded $S(W)$-module and $U\subseteq W$ a
graded subspace. Suppose that a homogeneous basis of $U$
forms a regular sequence on $B$. Then for every $i\geq0$
and $j\in\bbZ$, we have
\[
\Tor_i^{S(W)}(B,\mathbf{k})_j
\simeq\Tor_i^{S(W/U)}(B/UB,\mathbf{k})_j.
\]
\end{lemma}

\begin{proof}
Since a homogeneous basis of $U$ is a regular sequence on
both $S(W)$ and $B$, the Koszul resolution of $S(W/U)$
over $S(W)$ gives
\[
\Tor_i^{S(W)}(B,S(W/U))=0
\qquad\text{for all }i>0.
\]
Thus tensoring a graded free resolution of $B$ over $S(W)$
with $S(W/U)$ gives a graded free resolution of $B/UB$
over $S(W/U)$. The assertion follows.
\end{proof}

\subsection{Normal generation and weighted property \texorpdfstring{$(N_p)$}{(Np)}}\label{subsec:normal-generation-weighted-Np}

Suppose that $W$ induces a closed immersion
$\varphi_W:X\hookrightarrow\PP(W)$. The equations of $\varphi_W(X)$
and their syzygies are given by the minimal graded free resolution
of $T(W)$ over $S(W)$. On the other hand, the groups $K_{p,q}(X,L;W)$
compute the syzygies of $R(X,L)$ over $S(W)$. We first discuss
when the two rings coincide and how to choose a minimal set of
homogeneous generators of $R(X,L)$.

Throughout this subsection we assume that $R_0=H^0(X,\cO_X)=\mathbf{k}$.

\begin{definition}\label{def:minimality-normal-generation}
Let $W$ be a weighted series of $(X,L)$. Consider the natural map
\begin{equation}\label{eq:indecomposables-projection}
\pi_W:W\longrightarrow Q(R):=R_+/R_+^2.
\end{equation}
We say that $W$ is \emph{minimal} if $\pi_W$ is injective, and
that $R(X,L)$ is \emph{normally generated} by $W$ if $\pi_W$ is
surjective. We call $W$ a \emph{minimal weighted generating series}
of $(X,L)$ if $\pi_W$ is an isomorphism.
\end{definition}

Indeed, $\pi_W$ is surjective if and only if
$R_m=W_m+(R_+^2)_m$ for every $m\geq1$. Since $(R_+^2)_m$
consists of sums of products of sections of smaller positive
weights, induction on $m$ gives
\[
\pi_W\text{ is surjective}
\quad\Longleftrightarrow\quad T(W)=R
\quad\Longleftrightarrow\quad WR=R_+.
\]
Since $K_{0,m}(X,L;W)\simeq(R/WR)_m$ by
Theorem~\ref{thm:weighted-syzygy}, these conditions are
equivalent to $K_{0,m}(X,L;W)=0$ for every $m\geq1$.

A minimal weighted generating series of $(X,L)$ is obtained
by lifting a homogeneous basis of $Q(R)$ to $R_+$.

For later use, let $U\subseteq R_+$ be a graded subspace and denote by
$\overline U$ its image in $Q(R)$. Since $UR=U+UR_+$ and
$UR_+\subseteq R_+^2$, we have
\begin{equation}\label{eq:minimal-generators-quotient}
Q(R/UR)\simeq R_+/(R_+^2+U)
\simeq Q(R)/\overline U.
\end{equation}
In particular, if $W$ minimally generates $R$ and
$U\subseteq W$, then $W/U$ minimally generates $R/UR$.

If $W$ normally generates $R$, then $WR=R_+$, so $W$ is
base-point-free. The surjection $S(W)\to R$ induces a closed
immersion $X\simeq\Proj R\hookrightarrow\PP(W)$
(cf.~\cite[Proposition~3.2]{brown-erman-linear-syzygy}).
For $W=W_1=H^0(X,L)$, we recover the usual notion of normal
generation of $L$.

\begin{remark}\label{rem:normal-generation-embedding}
\label{rem:normal-generation-comparison}
Suppose that $\varphi_W$ is a closed immersion. Following
Brown and Erman~\cite[Definition~3.13]{brown-erman-linear-syzygy},
we say that $\varphi_W$ is \emph{normally generated} if
$H^1_{\mathfrak m}(T)=0$, where $T=T(W)$ and
$\mathfrak m=S(W)_+$.

Throughout this paper, we distinguish between saying that
$W$ \emph{normally generates $R$} and that $\varphi_W$ is
\emph{normally generated}. The former implies the latter,
but the converse need not hold.

To compare the two notions, put $Q=R/T$. We claim that
for any base-point-free $W$, we have
\[
H^1_{\mathfrak m}(T)\simeq H^0_{\mathfrak m}(Q).
\]
Indeed, by Remark~\ref{rem:weighted-series-module-finite},
$R/\mathfrak mR$ is finite-dimensional over $\mathbf{k}$.
Thus $R_n=(\mathfrak mR)_n$ for $n\gg0$, and hence
$\sqrt{\mathfrak mR}=R_+$. Since $R$ is the full section
ring and $H^0(X,L^n)=0$ for $n<0$, the natural map
$R\longrightarrow\bigoplus_{n\in\bbZ}H^0(X,L^n)$
is an isomorphism. By the Serre--Grothendieck correspondence,
we obtain $H^i_{\mathfrak m}(R)=H^i_{R_+}(R)=0$ for $i=0,1.$
The claim follows by taking local cohomology of the short
exact sequence $0\to T\to R\to Q\to0$.

Thus $W$ normally generates $R$ if and only if $Q=0$,
whereas $\varphi_W$ is normally generated if and only if
$H^0_{\mathfrak m}(Q)=0$. The latter may hold even when
$Q\neq0$, as happens for the log complete series in
\cite[Example~2.1 and Remark~3.15]{brown-erman-linear-syzygy}.
We will return to this question in Sections~\ref{sec:wp-cm}
and~\ref{sec:log-series}.
\end{remark}

One motivation for considering weighted series is to achieve
normal generation without replacing $L$ by a higher power.
Suppose, for instance, that $L$ is very ample but fails to
be normally generated. By adjoining sections of higher weights
to $H^0(X,L)$, we obtain a minimal weighted generating series
$W$ of $(X,L)$. To what extent are the ordinary syzygies of
$(X,L)$ preserved in passing to $W$?

\begin{remark}\label{rem:ordinary-weighted-comparison}
More generally, let $L$ be an ample line bundle which fails
to be normally generated and let $W$ be a minimal weighted
generating series of $(X,L)$. Put
$d=\min\{m\geq2:W_m\neq0\}$. Then the inclusion
$W_1=H^0(X,L)\subseteq W$ induces isomorphisms
\[
K_{p,q}(X,L)\xrightarrow{\ \sim\ }K_{p,q}(X,L;W)
\qquad\text{for }p\geq1\text{ and }q<d.
\]
In particular, adjoining the generators of higher weights
preserves the linear strand.

Indeed, for $q<d$, the source of $d_{p+1,q-1}$ is
$\wedge^{p+1}W_1\otimes R_{q-1}$. If $q<d-1$, the source
of $d_{p,q}$ is $\wedge^p W_1\otimes R_q$, so the assertion
is immediate.

For $q=d-1$, the only additional summand in the source of
$d_{p,d-1}$ is $\wedge^{p-1}W_1\otimes W_d$. Composing
$d_{p,d-1}$ with the projection onto
$\wedge^{p-1}W_1\otimes Q(R)_d$, we obtain zero on
$\wedge^p W_1\otimes R_{d-1}$ and an isomorphism on the
additional summand by minimality. Thus every Koszul cycle
lies in $\wedge^p W_1\otimes R_{d-1}$, proving the assertion.
\end{remark}

A minimal weighted generating series of $(X,L)$ is in general
not unique. We now show that the graded Betti numbers of
finitely generated graded $R$-modules are independent of
this choice.

\begin{proposition}\label{prop:minimal-series-invariance}
Let $W,W'$ be minimal weighted generating series of $(X,L)$.
There is a graded isomorphism
\[
\Phi:S(W)\xrightarrow{\sim}S(W'),
\qquad
\varphi(W')\circ\Phi=\varphi(W).
\]
Thus every finitely generated graded $R$-module has the same
graded Betti numbers over $S(W)$ and $S(W')$.
\end{proposition}

\begin{proof}
Choose homogeneous bases $w_0,\ldots,w_r$ of $W$ and
$w_0',\ldots,w_r'$ of $W'$ with the same images in $Q(R)$,
and put $d_i=\deg w_i=\deg w_i'$.
Since $w_i-w_i'\in R_+^2$ and $W'$ generates $R$, we may write
\[
w_i-w_i'=F_i(w_0',\ldots,w_r'),
\qquad
F_i\in\bigl(S(W')_+^2\bigr)_{d_i}.
\]
Every variable occurring in $F_i$ has weight strictly less
than $d_i$. Thus the substitutions
\[
\Phi:S(W)\longrightarrow S(W'),\qquad
\Phi(w_i)=w_i'+F_i(w_0',\ldots,w_r')
\]
are invertible by induction on the weights and satisfy
$\varphi(W')\circ\Phi=\varphi(W)$. Since $\Phi$ preserves
degree shifts and identifies the irrelevant ideals, it identifies
the minimal graded free resolutions of a finitely generated graded
$R$-module over the two polynomial rings.
\end{proof}

Suppose that $\varphi_W$ is a closed immersion. Recall that
$\varphi_W$ is \emph{nondegenerate} if $I_X\subseteq S(W)_+^2$
\cite[Definition~3.6]{brown-erman-linear-syzygy}.
Equivalently, the natural map $W\to T(W)_+/T(W)_+^2$
is injective. Since $\pi_W$ in~\eqref{eq:indecomposables-projection}
factors through this map, minimality implies nondegeneracy,
and the two notions agree when $T(W)=R$. In general, a minimal generator of $T(W)$ as a $\mathbf{k}$-algebra
need not be a minimal generator of the ideal $WR$. We record
how adjoining a redundant generator of $WR$ affects the
Koszul cohomology of $R$.

\begin{remark}\label{rem:weighted-redundant-section}
Let $W$ be a weighted series of $(X,L)$ and put
$W'=W\oplus\langle y\rangle$, where
$y\in(WR)_d\setminus W_d$ for some $d\geq2$.
Since $W'R=WR$, we have
$K_{0,q}(X,L;W')\simeq K_{0,q}(X,L;W)$.
For $p\geq1$ and $q\in\bbZ$, we have noncanonical
isomorphisms
\[
K_{p,q}(X,L;W')\simeq K_{p,q}(X,L;W)
\oplus K_{p-1,q+1-d}(X,L;W),
\]
where the inclusion of the first summand is induced by
$W\subseteq W'$.

Indeed, let $e_y$ denote the basis element corresponding
to $y$ and choose $u\in(\overline W\otimes R)_d$ mapping
to $y$ under multiplication. Since $e_y-u$ is a Koszul
cycle of weight $d$, taking exterior powers of
\[
\overline{W'}\otimes R
=(\overline W\otimes R)\oplus R(e_y-u)
\]
decomposes the Koszul complex of $W'$ into that of $W$
and a copy shifted by one in homological degree and by $d$
in weight. The assertion follows since
$p+q-d=(p-1)+(q+1-d)$.
\end{remark}

We conclude this subsection with the definition of weighted property
$(N_p)$. Write the weights of $W$ in increasing order
$d_0\leq d_1\leq\cdots\leq d_r$, counted with multiplicity.
Put $\overline w^{\,0}=\underline w_0=0$ and
\begin{equation}\label{eq:maximal-weight}
\overline w^{\,i}:=d_{r-i+1}+\cdots+d_r,\qquad
\underline w_i:=d_0+\cdots+d_{i-1}
\qquad(1\leq i\leq r+1).
\end{equation}
In the ordinary grading, the $(i+1)$-st term of the Koszul
resolution of $\mathbf{k}$ is generated in degree $i+1$. In the weighted
case, $\wedge^{i+1}\overline W\otimes S(W)$ is generated in the
degrees $d_{j_0}+\cdots+d_{j_i}$ with $j_0<\cdots<j_i$.
The largest such degree is $\overline w^{\,i+1}$.
Following Brown and Erman~\cite{brown-erman-linear-syzygy}, we
use this bound in place of $i+1$ in the $i$-th step of the resolution.

\begin{definition}\label{def:weighted-Np-section-ring}
Let $W$ be a base-point-free weighted series of $(X,L)$.
For $p\geq1$, we say that $R(X,L)$ satisfies \emph{weighted
property $(N_p)$ over $S(W)$} if
\[
\dim_{\mathbf{k}} K_{i,j}(X,L;W)=\beta_{i,i+j}(R(X,L),W)=0
\qquad\text{for }1\leq i\leq p,\quad i+j>\overline w^{\,i+1}.
\]
When $W$ normally generates $R(X,L)$, we also say that $W$
satisfies \emph{weighted property $(N_p)$}.

For convenience, we adopt the convention that $W$ satisfies
\emph{weighted property $(N_0)$} if and only if $W$ is a
minimal weighted generating series of $(X,L)$.
\end{definition}

When $W=H^0(X,L)$ is concentrated in weight one, we recover
the ordinary property $(N_p)$.

For a closed immersion $\varphi_W$, Brown and Erman
\cite[Definitions~1.2 and~3.13]{brown-erman-linear-syzygy}
require that $\varphi_W$ be normally generated and that
$\beta_{i,i+j}(T(W),W)=0$ for $1\leq i\leq p$ and
$i+j>\overline w^{\,i+1}$. By
Remark~\ref{rem:normal-generation-comparison}, the two
definitions agree for $p\geq1$ when $T(W)=R$.

For log linear series, we will see in
Proposition~\ref{prop:log-series-comparison} that, under
suitable hypotheses, the inclusion $T(W)\hookrightarrow R$
induces isomorphisms on the $\Tor$ groups in the above range
even when $T(W)\subsetneq R$.

\subsection{Weighted kernel bundle}\label{subsec:weighted-kernel-bundle}

We now give a weighted version of the kernel bundle interpretation
of Koszul cohomology~\cite{green-lazarsfeld-boundary}.
Throughout this subsection, let $W$ be a base-point-free
weighted series of $(X,L)$.

\begin{definition}[weighted kernel bundle]\label{def:weighted-kernel-bundle}
The \emph{weighted kernel bundle} $M_{\widetilde W}$ is defined
by the evaluation sequence
\begin{equation}\label{eq:weighted-kernel-bundle}
0\longrightarrow M_{\widetilde W}\longrightarrow\widetilde W
\xrightarrow{\;\,\phi_W\;\,}\cO_X\longrightarrow0.
\end{equation}
\end{definition}

When $W=W_1$, we have $M_{\widetilde W}=M_W\otimes L^{-1}$,
where $M_W$ is the ordinary kernel bundle.

If $H^0(X,\cO_X)=\mathbf{k}$ and $W$ minimally generates $R$,
then the isomorphism class of $M_{\widetilde W}$ is independent
of the choice of $W$. Indeed, with the notation of the proof of
Proposition~\ref{prop:minimal-series-invariance}, write
\[
w_i-w_i'=\sum_{d_j<d_i}a_{ij}w_j',
\qquad a_{ij}\in H^0(X,L^{d_i-d_j}).
\]
Viewing $a_{ij}$ as a homomorphism $L^{-d_i}\to L^{-d_j}$,
we obtain a triangular isomorphism
$\widetilde W\xrightarrow{\sim}\widetilde W'$ with diagonal
entries one, compatible with the evaluation maps. Hence
$M_{\widetilde W}\simeq M_{\widetilde{W'}}$.
\begin{proposition}\label{prop:weighted-kernel-bundle}
Let $\mathcal F$ be a coherent sheaf on $X$. Then we have
\begin{align*}
K_{p,q}(X,\mathcal{F},L;W)
&\simeq\coker\big[H^0\big(X,\wedge^{p+1}\widetilde W\otimes \mathcal F\otimes L^{p+q}\big)
\longrightarrow H^0\big(X,\wedge^p M_{\widetilde{W}}\otimes \mathcal F\otimes L^{p+q}\big)\big]\\
&\simeq\ker\big[H^1\big(X,\wedge^{p+1} M_{\widetilde{W}}\otimes \mathcal F\otimes L^{p+q}\big)
\longrightarrow H^1\big(X,\wedge^{p+1}\widetilde W\otimes \mathcal F\otimes L^{p+q}\big)\big].
\end{align*}
In particular, if $H^1\big(X,\wedge^{p+1}\widetilde W\otimes\mathcal F\otimes L^{p+q}\big)=0$,
then
\[
K_{p,q}(X,\mathcal F,L;W)
\simeq H^1\big(X,\wedge^{p+1}M_{\widetilde W}\otimes\mathcal F\otimes L^{p+q}\big).
\]
\end{proposition}

\begin{proof}
Taking exterior powers of~\eqref{eq:weighted-kernel-bundle}, we
obtain for every $p\geq1$ a short exact sequence
\[
0\longrightarrow\wedge^p M_{\widetilde W}
\longrightarrow\wedge^p\widetilde W
\longrightarrow\wedge^{p-1}M_{\widetilde W}\longrightarrow0.
\]
The Koszul differential
$d^W_p:\wedge^p\widetilde W\longrightarrow\wedge^{p-1}\widetilde W$
is the composition of the last surjection with the inclusion
$\wedge^{p-1}M_{\widetilde W}\hookrightarrow\wedge^{p-1}\widetilde W$.
Since the sequence is locally split, it remains exact after
tensoring by $\mathcal F\otimes L^{p+q}$. Hence the kernel of the
Koszul differential
\[
d_{p,q}:H^0\big(X,\wedge^p\widetilde W\otimes\mathcal F\otimes L^{p+q}\big)
\longrightarrow
H^0\big(X,\wedge^{p-1}\widetilde W\otimes\mathcal F\otimes L^{p+q}\big)
\]
is given by
\[
\ker d_{p,q}\simeq
H^0\big(X,\wedge^p M_{\widetilde W}\otimes\mathcal F\otimes L^{p+q}\big).
\]
For $p=0$ the same equality holds since $d_{0,q}=0$.
Under this identification, the image of $d_{p+1,q-1}$ is the
image on global sections of the last surjection in
\begin{equation}\label{eq:wedge-kernel-F}
0\longrightarrow\wedge^{p+1}M_{\widetilde W}\otimes\mathcal F\otimes L^{p+q}
\longrightarrow\wedge^{p+1}\widetilde W\otimes\mathcal F\otimes L^{p+q}
\longrightarrow\wedge^p M_{\widetilde W}\otimes\mathcal F\otimes L^{p+q}
\longrightarrow0.
\end{equation}
This gives the cokernel description. The kernel description follows
from the long exact cohomology sequence of~\eqref{eq:wedge-kernel-F}.
\end{proof}

To apply Proposition~\ref{prop:weighted-kernel-bundle},
we would like to compute the cohomology of the exterior
powers of $M_{\widetilde W}$. In the applications, we often
choose a suitable weighted subseries $U\subseteq W$ and
consider the natural inclusion
$\ker\phi_U\hookrightarrow M_{\widetilde W}$.
The following proposition describes the quotient and the
induced filtration on the exterior powers of
$M_{\widetilde W}$.

\begin{proposition}\label{prop:weighted-kernel-comparison}
Let $W=U\oplus V$ be a base-point-free weighted series of $(X,L)$.
Suppose that the image of $\phi_U:\widetilde U\to\cO_X$ is
$\cO_X(-D)$ for some effective Cartier divisor $D$, possibly zero.
Then the induced map $\widetilde V\to\cO_D$ is surjective. The sheaf
$\Gamma_{V,D}:=\ker\bigl(\widetilde V\longrightarrow\cO_D\bigr)$ is locally free, and we have a short
exact sequence
\[
0\longrightarrow\ker\phi_U
\longrightarrow M_{\widetilde W}
\longrightarrow\Gamma_{V,D}\longrightarrow0.
\]
In particular, $\wedge^p M_{\widetilde W}$ admits a filtration
with graded pieces
$\wedge^a(\ker\phi_U)\otimes\wedge^b\Gamma_{V,D}$, where $a+b=p$.
\end{proposition}

\begin{proof}
Since $\phi_W$ is surjective, so is
$\widetilde V\to\cO_X/\im(\phi_U)=\cO_D$. We have a commutative
diagram with exact rows and columns
\[
\begin{tikzcd}[row sep=small]
&0\arrow[d]&0\arrow[d]&0\arrow[d]&\\
0\arrow[r]&\ker\phi_U\arrow[r]\arrow[d]
&\widetilde U\arrow[r]\arrow[d]
&\cO_X(-D)\arrow[r]\arrow[d]&0\\
0\arrow[r]&M_{\widetilde W}\arrow[r]\arrow[d]
&\widetilde W\arrow[r,"\phi_W"]\arrow[d]
&\cO_X\arrow[r]\arrow[d]&0\\
0\arrow[r]&\Gamma_{V,D}\arrow[r]\arrow[d]
&\widetilde V\arrow[r]\arrow[d]
&\cO_D\arrow[r]\arrow[d]&0\\
&0&0&0&
\end{tikzcd}
\]
where the exactness of the first column follows from the
snake lemma. The last row exhibits $\Gamma_{V,D}$ as an
elementary transformation of $\widetilde V$ along $D$,
which is locally free by
Lemma~\ref{lem:exterior-elementary-transform} below.
The desired filtration follows by taking exterior powers
of the first column.
\end{proof}

If $U$ is base-point-free, then $D=0$ and the first column
of the above diagram becomes
\[
0\longrightarrow M_{\widetilde U}
\longrightarrow M_{\widetilde W}
\longrightarrow\widetilde V\longrightarrow0.
\]
In particular, if $U$ is a weighted pencil of weights $(a,b)$
as in Section~\ref{sec:wp-cm}, then
$M_{\widetilde U}\simeq L^{-a-b}$.

Suppose now that $U=W_1=H^0(X,L(-D))$ and that $A=L(-D)$
is globally generated. Then $\ker\phi_U=M_A\otimes L^{-1}$
and we obtain
\[
0\longrightarrow M_A\otimes L^{-1}
\longrightarrow M_{\widetilde W}
\longrightarrow\Gamma_{V,D}\longrightarrow0.
\]
For the hyperelliptic curves in Section~\ref{sec:hyperelliptic},
$D=0$ and the quotient is simply $\widetilde V$.
For the log linear series in Section~\ref{sec:log-series},
$D>0$ and the quotient is an elementary transformation
of $\widetilde V$ along $D$.

To study the graded pieces of the filtration in
Proposition~\ref{prop:weighted-kernel-comparison}, we therefore
need to compare $\wedge^b\Gamma_{V,D}$ with
$\wedge^b\widetilde V$. For this we apply the following lemma
with $F=\widetilde V$ and $Q=\cO_D$. The lemma
extends~\cite[Lemma~2.4]{niu-wei-symmetric} to nonreduced divisors
on arbitrary schemes.

\begin{lemma}\label{lem:exterior-elementary-transform}
Let $X$ be a scheme and $D$ an effective Cartier divisor
on $X$, with inclusion $\iota:D\hookrightarrow X$. Let $F$ be a locally free sheaf of
rank $n$ on $X$ and $Q$ a locally free $\cO_D$-module of rank one.
Suppose that $E$ is an \emph{elementary transformation} of $F$
along $Q$, given by a short exact sequence
\[
0\longrightarrow E\xrightarrow{\varphi}F
\longrightarrow\iota_*Q\longrightarrow0.
\]
Put $M:=\ker(F|_D\to Q)$. Then $E$ is locally free and,
for every $r\geq1$, there are exact sequences
\begin{equation}\label{eq:exterior-transform-first}
0\longrightarrow\wedge^r E
\xrightarrow{\wedge^r\varphi}\wedge^r F
\longrightarrow\iota_*(\wedge^{r-1}M\otimes Q)
\longrightarrow0
\end{equation}
\begin{equation}\label{eq:exterior-transform-second}
0\longrightarrow(\wedge^r F)(-D)
\longrightarrow\wedge^r E
\longrightarrow\iota_*\wedge^r M
\longrightarrow0.
\end{equation}
\end{lemma}

\begin{proof}
We follow the proof of~\cite[Lemma~2.4]{niu-wei-symmetric}.
The key observation is that $\wedge^r E$ is the inverse image
of $\iota_*\wedge^r M$ under the restriction map
\[
\wedge^r F\longrightarrow\iota_*\wedge^r(F|_D),
\]
even when $D$ is nonreduced.

Indeed, locally along $D$, let $t$ be a local equation of $D$.
Trivializing $Q$, we may choose a basis $\{e_1,\ldots,e_n\}$ of
$F$ whose images in $Q$ are $\{1,0,\ldots,0\}$. Then
$\{te_1,e_2,\ldots,e_n\}$ form a basis of $E$, while the
restrictions of $e_2,\ldots,e_n$ form a basis of $M$.
The observation follows immediately by taking exterior powers.

Since $Q$ has rank one, we obtain $\displaystyle\frac{\wedge^r F}{\wedge^r E}
\simeq\iota_*\bigg(\frac{\wedge^r(F|_D)}{\wedge^r M}\bigg)
\simeq\iota_*(\wedge^{r-1}M\otimes Q)$,
proving~\eqref{eq:exterior-transform-first}.
The second sequence~\eqref{eq:exterior-transform-second}
follows from the snake lemma as in the proof
of~\cite[Lemma~2.4]{niu-wei-symmetric}.
\end{proof}

As an application of Proposition~\ref{prop:weighted-kernel-bundle},
we now prove a weighted version of Green's duality theorem~\cite{green-koszul}.
For this, we need a higher cohomological description of $K_{p,q}$.

\begin{proposition}\label{prop:kernel-bundle-higher-cohomology}
In the situation of Proposition~\ref{prop:weighted-kernel-bundle},
let $k\geq1$. Suppose that for every $1\leq i\leq k-1$,
\[
H^i\big(X,\wedge^{p+i}\widetilde W\otimes\mathcal F\otimes L^{p+q}\big)
=H^i\big(X,\wedge^{p+i+1}\widetilde W\otimes\mathcal F\otimes L^{p+q}\big)=0.
\]
Then
\[
K_{p,q}(X,\mathcal F,L;W)
\simeq\ker\big[H^k\big(X,\wedge^{p+k}M_{\widetilde W}\otimes\mathcal F\otimes L^{p+q}\big)
\longrightarrow H^k\big(X,\wedge^{p+k}\widetilde W\otimes\mathcal F\otimes L^{p+q}\big)\big].
\]
In particular, if $H^k\big(X,\wedge^{p+k}\widetilde W\otimes\mathcal F\otimes L^{p+q}\big)=0$,
then
\[
K_{p,q}(X,\mathcal F,L;W)
\simeq H^k\big(X,\wedge^{p+k}M_{\widetilde W}\otimes\mathcal F\otimes L^{p+q}\big).
\]
\end{proposition}

\begin{proof}
For $k=1$ this is Proposition~\ref{prop:weighted-kernel-bundle}.
Suppose that $k\geq2$. By induction and the vanishing of
$H^{k-1}\big(X,\wedge^{p+k-1}\widetilde W\otimes\mathcal F\otimes L^{p+q}\big)$,
we have
\[
K_{p,q}(X,\mathcal F,L;W)
\simeq H^{k-1}\big(X,\wedge^{p+k-1}M_{\widetilde W}\otimes\mathcal F\otimes L^{p+q}\big).
\]
Apply~\eqref{eq:wedge-kernel-F} with $p$ and $q$ replaced by
$p+k-1$ and $q-k+1$, respectively. Since
$H^{k-1}\big(X,\wedge^{p+k}\widetilde W\otimes\mathcal F\otimes L^{p+q}\big)=0$,
the connecting homomorphism identifies the above group with
the desired kernel.
\end{proof}

Recall that $\rank M_{\widetilde W}=r(W)=\dim W-1$ and
$\lambda(W)=\sum_{m\geq1}m\lambda_m$, where $\lambda_m=\dim W_m$.
Identifying $\det W$ with $\mathbf{k}$ by the choice of a
homogeneous basis, we obtain from~\eqref{eq:weighted-kernel-bundle}
\[
\det M_{\widetilde W}\simeq\det\widetilde W
\simeq\bigotimes_{m\geq1}L^{-m\lambda_m}
\simeq L^{-\lambda(W)}.
\]

\begin{theorem}[Weighted duality]\label{thm:weighted-duality}
Let $X$ be a smooth projective variety of dimension $n\geq1$,
$L$ a line bundle and $E$ a vector bundle on $X$. Let $W$ be a
base-point-free weighted series of $(X,L)$ and put $r=r(W)$.
Fix $0\leq p\leq r-n$ and $q\in\bbZ$. Suppose that for every
$1\leq i\leq n-1$,
\[
H^i\big(X,\wedge^{p+i}\widetilde W\otimes E\otimes L^{p+q}\big)
=H^i\big(X,\wedge^{p+i+1}\widetilde W\otimes E\otimes L^{p+q}\big)=0.
\]
Then
\begin{equation}\label{eq:weighted-duality}
K_{p,q}(X,E,L;W)^\vee
\simeq K_{r-p-n,n+\lambda(W)-r-q}(X,K_X\otimes E^\vee,L;W).
\end{equation}
\end{theorem}

\begin{proof}
By Proposition~\ref{prop:kernel-bundle-higher-cohomology} with
$k=n$, $K_{p,q}(X,E,L;W)$ is the kernel of
\[
H^n\big(X,\wedge^{p+n}M_{\widetilde W}\otimes E\otimes L^{p+q}\big)
\longrightarrow
H^n\big(X,\wedge^{p+n}\widetilde W\otimes E\otimes L^{p+q}\big).
\]
Since $\rank\widetilde W=r+1$ and $\rank M_{\widetilde W}=r$,
taking complementary exterior powers gives
\[
\big(\wedge^{p+n}\widetilde W\big)^\vee
\simeq\wedge^{r-p-n+1}\widetilde W\otimes L^{\lambda(W)},
\qquad
\big(\wedge^{p+n}M_{\widetilde W}\big)^\vee
\simeq\wedge^{r-p-n}M_{\widetilde W}\otimes L^{\lambda(W)}.
\]
Under these identifications the dual of the inclusion is, up to
sign, contraction with $\phi_W$ tensored by $L^{\lambda(W)}$.
By Serre duality, $K_{p,q}(X,E,L;W)^\vee$ is therefore the cokernel of
\[
H^0\big(X,\wedge^{r-p-n+1}\widetilde W\otimes K_X\otimes E^\vee\otimes L^{\lambda(W)-p-q}\big)
\longrightarrow
H^0\big(X,\wedge^{r-p-n}M_{\widetilde W}\otimes K_X\otimes E^\vee\otimes L^{\lambda(W)-p-q}\big).
\]
Since $\lambda(W)-p-q=(r-p-n)+(n+\lambda(W)-r-q)$,
we conclude by Proposition~\ref{prop:weighted-kernel-bundle}.
\end{proof}

Suppose now that $L$ is ample. Put $S=S(W)$, $\mathfrak m=S_+$
and $B=\bigoplus_{d\in\bbZ}H^0(X,E\otimes L^d)$.
Since $W$ is base-point-free, $\sqrt{\mathfrak mR}=R_+$ and
$B$ is finite over $S$ by Remark~\ref{rem:finite-generation}.
If $B$ is Cohen--Macaulay of dimension $n+1$, graded local
duality and Serre duality give
\[
(\omega_B)_d\simeq H^{n+1}_{m}(B)_{-d}^\vee
\simeq H^n(X,E\otimes L^{-d})^\vee
\simeq H^0(X,K_X\otimes E^\vee\otimes L^d).
\]
Taking $c=r-n$, $i=p$ and $j=p+q$ in
Lemma~\ref{lem:weighted-cm-duality}, we recover
\eqref{eq:weighted-duality} by Theorem~\ref{thm:weighted-syzygy}.

When $X$ is a curve, the vanishing assumptions in
Theorem~\ref{thm:weighted-duality} are vacuous. If $L$ is ample,
$B$ is also Cohen--Macaulay, since
$H^0_{m}(B)=H^1_{\mathfrak m}(B)=0$.

\begin{corollary}\label{cor:curve-duality}
Let $C$ be a smooth projective curve of genus $g\geq2$, and let
$W$ be a base-point-free weighted series of $(C,\omega_C)$.
Then for $0\leq p\leq r(W)-1$,
\begin{equation}\label{eq:canonical-curve-duality}
K_{p,q}(C,\omega_C;W)^\vee
\simeq K_{r(W)-p-1,2+\lambda(W)-r(W)-q}(C,\omega_C;W).
\end{equation}
\end{corollary}

\begin{proof}
Take $E=\cO_C$ and $L=\omega_C$ in~\eqref{eq:weighted-duality}
and absorb the twist by $\omega_C$ into the second index.
\end{proof}

When $W=W_1=H^0(C,\omega_C)$, we have $\lambda(W)=r(W)+1=g$
and recover the usual duality
\[
K_{p,q}(C,\omega_C)^\vee\simeq K_{g-p-2,3-q}(C,\omega_C).
\]

As another application of Proposition~\ref{prop:weighted-kernel-bundle},
we determine the largest shift in the last step of the minimal
graded free resolution of $R(C,L)$ and give an explicit description
of the corresponding Koszul cohomology group.

\begin{corollary}\label{cor:weighted-duality-last-column}
Let $C$ be a smooth projective curve, $L$ an ample line bundle
on $C$ and $W$ a base-point-free weighted series of $(C,L)$.
Put $r=r(W)$ and
\[
\tau:=\max\{m\in\bbZ:H^1(C,L^m)\neq0\}.
\]
Then $\beta_{i,j}(R,W)=0$ for $i\geq r$ and
$\beta_{r-1,j}(R,W)=0$ for $j>\lambda(W)+\tau$.
Moreover,
\[
K_{r-1,\lambda(W)+\tau-r+1}(C,L;W)
\simeq H^1(C,L^\tau)\neq0.
\]
\end{corollary}

\begin{proof}
Since $\rank M_{\widetilde W}=r$, we have
$\wedge^{i+1}M_{\widetilde W}=0$ for $i\geq r$.
The first assertion follows from
Proposition~\ref{prop:weighted-kernel-bundle}.

Suppose now that $j\geq\lambda(W)+\tau$.
Since $\wedge^r\widetilde W
\simeq\widetilde W^\vee\otimes\det\widetilde W$, every summand
of $\wedge^r\widetilde W\otimes L^j$
is a power of $L$ of exponent strictly greater than $\tau$.
Thus $H^1\!\big(C,\wedge^r\widetilde W\otimes L^j\big)=0$.
By Proposition~\ref{prop:weighted-kernel-bundle} and
$\det M_{\widetilde W}\simeq L^{-\lambda(W)}$,
we obtain
\[
K_{r-1,j-r+1}(C,L;W)
\simeq H^1(C,\det M_{\widetilde W}\otimes L^j)
\simeq H^1(C,L^{j-\lambda(W)}).
\]
The remaining assertions follow from the definition of $\tau$.
\end{proof}
\section{Weighted syzygies via finite covers}
\label{sec:finite-cover-comparison}

In this section we realize the weighted syzygies of $(X,L)$
as ordinary syzygies on a finite cover of $X$. We first
establish the comparison theorem for an arbitrary weighted
series and determine when the induced linear series on the
cover gives an embedding. When $X$ is smooth and $W$ is
base-point-free, we show that the cover can be deformed to
a smooth integral cover without changing the graded Betti
numbers of the section ring and the coordinate ring.

\subsection{The comparison theorem and the induced linear series}

Let $X$ be an integral projective variety of dimension $n\geq1$
over an algebraically closed field $\mathbf{k}$ of characteristic
zero, $L$ an ample line bundle on $X$, and $W$ a nonzero weighted
series of $(X,L)$. Put $R=R(X,L)$, $T=T(W)$ and $r=r(W)$.
Choose a homogeneous basis $x_0,\ldots,x_r$ of $W$ of weights
$d_0,\ldots,d_r$.

Let $p\colon\mathbb T=\operatorname{Tot}(L^{\oplus(r+1)})\to X$
be the projection and write $z_0,\ldots,z_r$ for the tautological
sections of $p^*L$. Let $Y\subseteq\mathbb T$ be cut out by
\[
z_i^{d_i}=p^*x_i,\qquad 0\leq i\leq r.
\]
Put $\pi=p|_Y$, $H=\pi^*L$ and $V=\langle z_0,\ldots,z_r\rangle
\subseteq H^0(Y,H)$. The cover may depend on the basis and need
not be integral. We denote by $K_{p,q}(Y,\pi^*\cF,H;V)$ the
ordinary Koszul cohomology group with respect to $V$.

\begin{theorem}\label{thm:finite-cover-comparison}
The scheme $Y$ is connected and reduced of pure dimension $n$,
and $\pi$ is finite flat of degree $\prod_{i=0}^r d_i$.
Moreover, $z_0,\ldots,z_r$ form a basis of $V$ and pullback
induces an isomorphism
$H^0(X,L)/W_1\xrightarrow{\ \sim\ }H^0(Y,H)/V$.
For any coherent sheaf $\cF$ on $X$, we have
\begin{equation}\label{eqn:finite-cover-comparison}
K_{p,q}(X,\cF,L;W)\simeq K_{p,q}(Y,\pi^*\cF,H;V)
\qquad (p\geq0,\ q\in\bbZ).
\end{equation}
In particular,
\[
\beta_{i,j}(R,W)=\beta_{i,j}(R(Y,H),V),\qquad
\beta_{i,j}(T,W)=\beta_{i,j}(T(V),V).
\]
Furthermore, $Y$ is Gorenstein if and only if $X$ is
Gorenstein. In this case,
\begin{equation}\label{eqn:finite-cover-adjunction}
\omega_Y\simeq\pi^*(\omega_X\otimes L^{\lambda(W)-r-1}).
\end{equation}
\end{theorem}

\begin{proof}
Put $S=S(W)$ and $P=\mathbf{k}[z_0,\ldots,z_r]$ with $\deg z_i=1$.
Via $x_i\mapsto z_i^{d_i}$, $P$ is a free graded $S$-module
with decomposition
\begin{equation}\label{eqn:finite-cover-free-module}
P=\bigoplus_{0\leq\alpha_i<d_i} Sz^\alpha
\simeq\bigoplus_{0\leq\alpha_i<d_i} S(-|\alpha|),
\end{equation}
where $\alpha=(\alpha_0,\ldots,\alpha_r)$,
$z^\alpha=z_0^{\alpha_0}\cdots z_r^{\alpha_r}$ and
$|\alpha|=\sum_{i=0}^r\alpha_i$.

Let $t$ be a local frame of $L$ on $U$ and put $u_i=z_i/\pi^*t$.
Since $\pi^*x_i=z_i^{d_i}$, we have
\[
(\pi_*\cO_Y)|_U
\simeq\cO_U[u_0,\ldots,u_r]/
(u_i^{d_i}-x_i/t^{d_i})_{0\leq i\leq r}
=\bigoplus_{0\leq\alpha_i<d_i}\cO_Uu^\alpha.
\]
Thus $\pi$ is finite flat of degree $\prod_{i=0}^r d_i$.
For another local frame $t'$ of $L$ on $U'$, we have
$(u')^\alpha=\pi^*(t/t')^{|\alpha|}u^\alpha$ on
$\pi^{-1}(U\cap U')$. Thus the above local decompositions
glue to give
\begin{equation}\label{eqn:finite-cover-pushforward}
\pi_*\cO_Y\simeq
\bigoplus_{0\leq\alpha_i<d_i}L^{-|\alpha|}.
\end{equation}
In particular, $H^0(Y,\cO_Y)=\mathbf{k}$, so $Y$ is connected.
By the projection formula,
\[
H^0(Y,H)=\pi^*H^0(X,L)\oplus\bigoplus_{d_i>1}\mathbf{k}z_i,
\qquad
V=\pi^*W_1\oplus\bigoplus_{d_i>1}\mathbf{k}z_i,
\]
since $z_i=\pi^*x_i$ for $d_i=1$. This proves the assertion
about $V$. In particular, $P=\Sym V$.

Since each $x_i$ is a nonzero section of $L^{d_i}$ and
$\operatorname{char}(\mathbf{k})=0$, the generic fiber of $\pi$
is \'etale. On every nonempty affine open subset of $X$ the
algebra of $\pi$ is torsion-free, hence injects into its generic
fiber. Thus $Y$ is reduced. By flatness every irreducible
component of $Y$ dominates $X$, so $Y$ has pure dimension $n$.

The defining equations $z_i^{d_i}=p^*x_i$ of $Y$ are locally
monic in distinct variables. Thus they form a regular sequence
on $\mathbb T$ and on every fiber of $p$. Since $\pi$ is
faithfully flat with Gorenstein fibers, $Y$ is Gorenstein if
and only if $X$ is Gorenstein \cite[Tag~0BJL]{Stacks}.
In this case,
\[
\omega_{\mathbb T}\simeq p^*(\omega_X\otimes L^{-r-1}),
\qquad N_{Y/\mathbb T}\simeq\bigoplus_{i=0}^r\pi^*L^{d_i}.
\]
Adjunction gives
\[
\omega_Y\simeq\omega_{\mathbb T}|_Y\otimes\det N_{Y/\mathbb T}
\simeq\pi^*(\omega_X\otimes L^{\lambda(W)-r-1}).
\]

Put $B=\bigoplus_{m\in\bbZ}H^0(X,\cF\otimes L^m)$.
Pullback and multiplication give a graded $P$-linear map
\[
B\otimes_S P\longrightarrow
\bigoplus_{m\in\bbZ}H^0(Y,\pi^*\cF\otimes H^m),
\qquad b\otimes z^\alpha\longmapsto\pi^*b\cdot z^\alpha.
\]
It is an isomorphism since, by the projection formula and
\eqref{eqn:finite-cover-pushforward}, its degree $m$ part is
\[
(B\otimes_S P)_m\simeq
\bigoplus_{0\leq\alpha_i<d_i}B_{m-|\alpha|}
=\bigoplus_{0\leq\alpha_i<d_i}H^0(X,\cF\otimes L^{m-|\alpha|})
\xrightarrow{\ \simeq\ }H^0(Y,\pi^*\cF\otimes H^m).
\]
In particular, taking $\cF=\cO_X$, we obtain
$R(Y,H)\simeq R\otimes_S P$ and
$T(V)\simeq T\otimes_S P\simeq P/I_XP$,
where $I_X=\ker(S\to R)$. Indeed, $T(V)$ is the image of
$P\to R\otimes_S P$ and $P$ is free over $S$. Thus
\begin{equation}\label{eqn:finite-cover-quotient}
R(Y,H)/T(V)\simeq(R/T)\otimes_S P.
\end{equation}

Let $F_\bullet$ be a graded free resolution of $B$ over $S$.
Since $P$ is free over $S$, $F_\bullet\otimes_S P$ resolves
$B\otimes_S P$ over $P$. Tensoring both resolutions with
$\mathbf{k}$ gives the same complex. Thus
\[
\Tor_p^S(B,\mathbf{k})_{p+q}\simeq
\Tor_p^P(B\otimes_S P,\mathbf{k})_{p+q}.
\]
Computing both sides by the Koszul resolutions of $\mathbf{k}$
gives~\eqref{eqn:finite-cover-comparison}. Taking $B=R$ and
applying the same argument to $T$ gives the two equalities
of Betti numbers.
\end{proof}
\begin{remark}\label{rem:finite-cover-duality}
The shift in Theorem~\ref{thm:weighted-duality} admits a
geometric interpretation. Suppose that $X$ is Gorenstein
and $W$ is base-point-free. By~\eqref{eqn:finite-cover-adjunction},
we have $\omega_Y\simeq\pi^*\omega_X\otimes H^{\lambda(W)-r-1}$.
Thus, whenever ordinary Koszul duality applies on $Y$,
absorbing this twist into the second index
in~\eqref{eqn:finite-cover-comparison} gives the shift $n+\lambda(W)-r-q=(n+1-q)+(\lambda(W)-r-1)$.
\end{remark}
Suppose now that $W$ is base-point-free. Since
$\pi^*x_i=z_i^{d_i}$, $V$ is also base-point-free.
We next describe~\eqref{eqn:finite-cover-comparison} in terms
of kernel bundles. Let $M_V$ be the kernel bundle of $V$, so that
$M_V=M_H$ when $W_1=H^0(X,L)$.

\begin{proposition}\label{prop:finite-cover-kernel}
There is a short exact sequence
\[
0\longrightarrow\pi^*M_{\widetilde W}
\xrightarrow{\psi} M_V\otimes H^{-1}
\longrightarrow\Omega^1_{Y/X}\longrightarrow0.
\]
Under the kernel bundle description of Koszul cohomology,
the isomorphism~\eqref{eqn:finite-cover-comparison} is induced
by pullback followed by $\wedge^p\psi$.
\end{proposition}

\begin{proof}
Pulling back the evaluation sequence of $W$ to $Y$ and using
$\pi^*x_i=z_i^{d_i}$, we obtain a commutative diagram
\[
\begin{tikzcd}[column sep=1.7em,row sep=1.5em]
0 \arrow[r] & \pi^*M_{\widetilde W} \arrow[r] \arrow[d,"\psi"']
 & \displaystyle\bigoplus_{i=0}^r H^{-d_i}
 \arrow[r,"{(\pi^*x_i)}"] \arrow[d,"D"]
 & \cO_Y \arrow[r] \arrow[d,equal] & 0\\
0 \arrow[r] & M_V\otimes H^{-1} \arrow[r]
 & V\otimes H^{-1} \arrow[r,"{(z_i)}"] & \cO_Y \arrow[r] & 0,
\end{tikzcd}
\]
where $D=\operatorname{diag}(z_0^{d_0-1},\ldots,z_r^{d_r-1})$.
Since $\pi$ is flat, each $\pi^*x_i$ is a nonzerodivisor,
so $D$ is injective. On the other hand, the relative conormal
sequence of $Y\subseteq\mathbb T$ over $X$ identifies
$\Omega^1_{Y/X}$ with the cokernel of
$\operatorname{diag}(d_i z_i^{d_i-1})$, hence with $\coker D$
since each $d_i$ is invertible. The first assertion follows
from the snake lemma.

The same matrix $D$ induces a map from the Koszul complex
on the $x_i$ to that on the $z_i$ lifting the identity on
$\mathbf{k}$. Since $P$ is free over $S$, both complexes
are free resolutions of $\mathbf{k}$ over $S$. Thus tensoring
over $S$ with the section module $B$ of $\cF$ and taking
degree $p+q$ induces~\eqref{eqn:finite-cover-comparison}.
In homological degree $p$, the map is pullback followed by
$\wedge^p D$, which restricts to $\wedge^p\psi$ on the
sheaves of Koszul cycles by the above diagram.
\end{proof}

By Theorem~\ref{thm:finite-cover-comparison}, the induced
linear series $V$ is complete if and only if $W_1=H^0(X,L)$.
We next determine when $\varphi_V$ is a closed immersion.
We have a commutative diagram
\begin{equation}\label{eqn:finite-cover-square}
\begin{tikzcd}[column sep=large,row sep=1.8em]
Y \arrow[r,"\varphi_V"] \arrow[d,"\pi"'] & \PP^r \arrow[d,"\rho"] \\
X \arrow[r,"\varphi_W"'] & \PP(W)
\end{tikzcd}
\qquad
\rho([z_0:\cdots:z_r])=[z_0^{d_0}:\cdots:z_r^{d_r}],
\end{equation}
where $\rho$ is the quotient map of Dolgachev
\cite[\S1.2.2]{dolgachev-weighted}. Put
\[
e:=\gcd(d_0,\ldots,d_r),\qquad
e_P:=\gcd\{d_i:x_i(P)\neq0\}
\quad\text{for }P\in X.
\]
The stabilizer of a lift of $\varphi_W(P)$ under the
weighted $\mathbb G_m$-action is $\mu_{e_P}$
\cite[\S1.2.1]{dolgachev-weighted}. Clearly, $e_P=e$
for a general $P\in X$.

For any closed point $P\in X$, trivializing $L$ at $P$,
every point of $\rho^{-1}(\varphi_W(P))$ admits a
representative $z=(z_0,\ldots,z_r)$ with
$z_i^{d_i}=x_i(P)$. Thus for $z,z'\in Y_P(\mathbf{k})$,
we have
\[
\varphi_V(z)=\varphi_V(z')
\quad\Longleftrightarrow\quad
z'=\zeta z\quad\text{for some }\zeta\in\mu_{e_P}.
\]
Consequently, the general fiber of $\varphi_V$ over its
image consists of $e\deg(\varphi_W)$ points. In particular,
if $\varphi_W$ is a closed immersion, then $\varphi_V$
is generically one-to-one if and only if the weights of
$W$ are relatively prime.

\begin{proposition}\label{prop:finite-cover-embedding}
The diagram~\eqref{eqn:finite-cover-square} is Cartesian
if and only if $e_P=1$ for every $P\in X$. Moreover,
the following are equivalent.
\begin{enumerate}[\normalfont(i)]
\item $\varphi_V$ is a closed immersion.
\item $R/T$ is finite-dimensional over $\mathbf{k}$.
\item $\varphi_W$ is a closed immersion and $e_P=1$
for every $P\in X$.
\end{enumerate}
\end{proposition}

\begin{proof}
If $e_P>1$ at some closed point $P\in X$, then by the
above observation, $\varphi_V$ is not injective on
$Y_P(\mathbf{k})$. Thus~\eqref{eqn:finite-cover-square}
is not Cartesian.

Conversely, suppose that $e_P=1$ for every $P\in X$.
Given $P\in X$, by B\'ezout's identity we may choose
monomials $f\in S_{m+1}$ and $g\in S_m$ nonvanishing
at $P$. Put $U=\varphi_W^{-1}(D_+(fg))$ and write
$\widetilde f,\widetilde g$ for their images in
$\mathbf{k}[z_0,\ldots,z_r]$.
Then $t=f/g$ and $\widetilde t=\widetilde f/\widetilde g$
trivialize $L$ on $U$ and $\cO_{\PP^r}(1)$ on
$\rho^{-1}(D_+(fg))$, respectively.

Put $u_i=z_i/\widetilde t$. Localizing
\eqref{eqn:finite-cover-free-module} at $fg$ and taking
degree zero, we see that the pullback of $\rho$ to $U$
has algebra
\[
\cO_U[u_0,\ldots,u_r]/
\bigl(u_i^{d_i}-x_i/t^{d_i}\bigr)_{0\leq i\leq r}.
\]
Since $\varphi_V^*\widetilde t=\pi^*t$, the map
$u_i\mapsto z_i/\pi^*t$ identifies the above algebra
with $(\pi_*\cO_Y)|_U$. Hence~\eqref{eqn:finite-cover-square}
is Cartesian.

Suppose that \textup{(i)} holds. By Serre vanishing,
$T(V)_m=H^0(Y,H^m)$ for $m\gg0$. Since $R/T$ is a
graded direct summand of $R(Y,H)/T(V)$
by~\eqref{eqn:finite-cover-quotient}
and~\eqref{eqn:finite-cover-free-module},
\textup{(ii)} follows.

Suppose that \textup{(ii)} holds. Since $T_m=R_m$ for
$m\gg0$, taking a sufficiently high Veronese gives
$X\simeq\Proj R\simeq\Proj T$. Thus $\varphi_W$ is a
closed immersion. Moreover, since $L^m$ is globally
generated for $m\gg0$, we have $e_P\mid m$ for all
$m\gg0$ and every $P\in X$. Hence $e_P=1$ for every
$P\in X$, proving \textup{(iii)}.

Finally, \textup{(iii)} implies \textup{(i)} by base change.
\end{proof}

\begin{corollary}\label{cor:finite-cover-complete}
Suppose that $W_1=H^0(X,L)$ and $\dim_{\mathbf{k}}(R/T)<\infty$.
Then $Y=X\times_{\PP(W)}\PP^r$, $H\simeq\cO_Y(1)$ is very ample,
and the embedding $Y\hookrightarrow\PP^r$ is given by the complete
linear series $|H|$. Moreover, $H$ is normally generated if and
only if $W$ generates $R$.
\end{corollary}

\begin{proof}
By Theorem~\ref{thm:finite-cover-comparison}, we have
$V=H^0(Y,H)$. The first assertion follows from
Proposition~\ref{prop:finite-cover-embedding}.
By~\eqref{eqn:finite-cover-quotient}, $T(V)=R(Y,H)$ if and only
if $T=R$.
\end{proof}

\begin{remark}\label{rem:stack-weighted-embedding}
Let $\mathcal P(W)=[(\mathbb A^{r+1}\setminus\{0\})/\mathbb G_m]$
be the weighted projective stack. The sections $x_i$ and $z_i^{d_i}$
give morphisms $\widetilde\varphi_W\colon X\to\mathcal P(W)$ and
$\widetilde\rho\colon\PP^r\to\mathcal P(W)$, respectively
\cite[Lemma~2.1.3]{abramovich-hassett}. Then
\[
Y\simeq X\times_{\mathcal P(W)}\PP^r.
\]
Indeed, over $f\colon U\to X$ the fiber product parametrizes
sections $u_i$ of $f^*L$ satisfying $u_i^{d_i}=f^*x_i$.
The same description after any base change by a scheme shows
that $\widetilde\rho$ is finite faithfully flat. Thus by descent
\cite[Tag~02L6]{Stacks} the conditions in
Proposition~\ref{prop:finite-cover-embedding} are also equivalent
to $\widetilde\varphi_W$ being a closed immersion.
\end{remark}

Suppose that $\varphi_W$ is a closed immersion. By
Proposition~\ref{prop:finite-cover-embedding}, we have
$T_n=R_n$ for all $n\gg0$ if and only if $e_P=1$ for
every $P\in X$. More generally, the integers $e_P$
determine the degrees $n\gg0$ for which $T_n=R_n$.
The following proposition holds over an algebraically
closed field of arbitrary characteristic.

\begin{proposition}\label{prop:finite-cover-degrees}
Suppose that $\varphi_W$ is a closed immersion. Put $Q=R/T$
and $\mathfrak m=S(W)_+$. If $e_P\mid n$ for every $P\in X$,
then $Q_n=H^0_{\mathfrak m}(Q)_n\simeq H^1_{\mathfrak m}(T)_n$.
In particular, for $n\gg0$, we have
\[
T_n=R_n\quad\Longleftrightarrow\quad
e_P\mid n\quad\text{for every }P\in X.
\]
Moreover, if $\varphi_W$ is normally generated in the sense
of~\cite[Definition~3.13]{brown-erman-linear-syzygy}, then
$T_n=R_n$ whenever $e_P\mid n$ for every $P\in X$.
\end{proposition}

\begin{proof}
Suppose that $e_P\mid n$ for every $P\in X$. Let $\sigma\in R_n$.
At each $P\in X$, by B\'ezout's identity, we may choose
monomials $f,g\in T$ of positive weights nonvanishing at $P$
such that $\deg f-\deg g=n$. Since $X\simeq\Proj T$, the
rational function $\sigma g/f$ is regular on $D_+(fg)$.
Thus we may write $(\sigma g)/f=h/(fg)^a$
for some $a\geq0$ and $h\in T_{a\deg(fg)}$. It follows that
$(fg)^{a+1}\sigma=f^2h\in T$. Since the open sets $D_+(fg)$
cover $X$, the class of $\sigma$ in $Q_n$ is annihilated by
a power of $\mathfrak m$. Hence $Q_n=H^0_{\mathfrak m}(Q)_n$,
and the first assertion follows from
Remark~\ref{rem:normal-generation-comparison}.

By Remark~\ref{rem:weighted-series-module-finite}, $Q$ is
finite over $S(W)$. Thus $H^0_{\mathfrak m}(Q)$ is
finite-dimensional, so $T_n=R_n$ for $n\gg0$ whenever
$e_P\mid n$ for every $P\in X$. Conversely, if $e_P\nmid n$
for some $P\in X$, then every section of $T_n$ vanishes at
$P$, whereas $L^n$ is globally generated for $n\gg0$.

The last assertion follows from the vanishing of
$H^1_{\mathfrak m}(T)$.
\end{proof}

For instance, for a log complete series of type $(D,d)$
with $D>0$ and $L(-D)$ globally generated, we have $e_P=d$
on $\operatorname{Supp}(D)$ and $e_P=1$ elsewhere. Thus,
if $W$ induces a closed immersion and $T$ is Cohen--Macaulay,
then $T_n=R_n$ whenever $d\mid n$. We will return to this
question in Section~\ref{sec:log-series}.

\subsection{Deformation to a smooth integral cover}

By Corollary~\ref{cor:finite-cover-complete}, if $W$ normally
generates $R$, then $H$ is very ample and normally generated.
Even when $X$ is smooth, however, $Y$ may be reducible, and
its integrality may depend on the choice of a homogeneous
basis of $W$ (see Example~\ref{ex:reducible-finite-cover}).
It is therefore natural to ask whether we can deform $Y$ to
a smooth integral cover of $X$ while preserving the graded
Betti numbers of the section ring and the coordinate ring.

\begin{remark}\label{rem:finite-cover-choice}
Suppose that $X$ is smooth. For each $i$ with $d_i>1$, let
$D_i:=V(x_i)$ be the zero divisor of $x_i$. We claim that
$Y$ is smooth if and only if the $D_i$ are smooth and meet
transversally (cf.~\cite[p.~722]{pardini-period-map}).
Indeed, let $y\in Y$ and put $x=\pi(y)$. Trivializing $L$
locally around $x$, we see by the Jacobian criterion that
$Y$ is smooth at $y$ if and only if the differentials
$\{d_i z_i^{d_i-1}\,\mathrm{d}z_i-\mathrm{d}x_i\}_{0\leq i\leq r}$
are linearly independent at $y$. Since $\mathrm{d}z_i$ occurs
only in the $i$-th differential, it suffices to check the
linear independence of the $\mathrm{d}x_i(x)$ for $d_i>1$
and $x\in D_i$. This is precisely the condition that the
$D_i$ passing through $x$ are smooth at $x$ and meet
transversally there.

In particular, if $X$ is a curve, then $Y$ is smooth if and
only if $\sum_{d_i>1}D_i$ is reduced.
\end{remark}

Even when $W$ is base-point-free, the individual $W_{d_i}$
may have base points. To deform $Y$, we keep the sections
$x_i$ fixed and vary the forms $z_i^{d_i}$ in its defining
equations.

\begin{corollary}\label{cor:finite-cover-smooth}
Suppose that $\operatorname{char}(\mathbf{k})=0$, $X$ is smooth
and $W$ is base-point-free. Then for some open neighborhood
$U$ of $0\in\mathbb A^1$, there is a finite flat cover of
$X\times U$ of degree $\prod_i d_i$ whose fiber at $0$ is $Y$
and whose general fiber over $U$ is smooth and integral.
The graded Betti numbers of the section ring and the coordinate
ring with respect to the induced series are constant on $U$.

In particular, if $W$ normally generates $R$, there is a
smooth integral cover $\pi'\colon Y'\to X$ of degree
$\prod_i d_i$ such that $H'=(\pi')^*L$ is very ample and
normally generated, and
\[
K_{p,q}(X,\cF,L;W)\simeq K_{p,q}(Y',(\pi')^*\cF,H')
\]
for every coherent sheaf $\cF$ on $X$.
\end{corollary}

\begin{proof}
With $S$ and $P$ as in the proof of
Theorem~\ref{thm:finite-cover-comparison}, choose general
$F_i\in P_{d_i}$. For $t\in\mathbb A^1$, let $Y_t\subseteq
\mathbb T$ be defined by
\[
(1-t)z_i^{d_i}+tF_i=p^*x_i,\qquad 0\leq i\leq r.
\]
Since $W$ is base-point-free, $Y_t$ is disjoint from the
zero section of $\mathbb T$. On its complement, each linear
system $\bigl|\mathbf{k}p^*x_i+P_{d_i}\bigr|
\subseteq\bigl|p^*L^{d_i}\bigr|$ is base-point-free.
By successive applications of Bertini's theorem
\cite[III, Remark~10.9.2]{hartshorne}, the equations
$G_i=p^*x_i$ define a smooth intersection for $(G_i)_i$ in a
dense open subset of $\prod_{i=0}^r P_{d_i}$. Since $(F_i)_i$
belongs to this open set, so does $((1-t)z_i^{d_i}+tF_i)_i$
for general $t$. Thus $Y_0=Y$ and $Y_t$ is smooth for
general $t$.

We claim that the decomposition~\eqref{eqn:finite-cover-free-module}
persists in a neighborhood of $0$. Indeed, via
$x_i\mapsto(1-t)z_i^{d_i}+tF_i$, consider the graded
$S[t]$-linear map
\[
\bigoplus_{0\leq\alpha_i<d_i}S[t](-|\alpha|)
\longrightarrow P[t],\qquad
(f_\alpha)_\alpha\longmapsto\sum_\alpha f_\alpha z^\alpha,
\]
where $\deg t=0$. For each $m\geq0$, its degree-$m$ component
\[
\bigoplus_{0\leq\alpha_i<d_i}
S_{m-|\alpha|}\otimes_{\mathbf{k}}\mathbf{k}[t]
\longrightarrow P_m\otimes_{\mathbf{k}}\mathbf{k}[t]
\]
is a map of finite free $\mathbf{k}[t]$-modules of the same
rank. Since it is an isomorphism at $t=0$ by
\eqref{eqn:finite-cover-free-module}, its determinant is
nonzero at $t=0$. Thus, for any fixed $N\geq0$, we may
choose an open neighborhood $U$ of $0$ over which the
degree-$m$ component is an isomorphism for every $0\leq m\leq N$.

Taking $N=1+\sum_i(d_i-1)$, we see that the image contains
$z_i z^\alpha$ for every $i$ and every $\alpha$ in the above
range. Since the image is generated by the $z^\alpha$ as an
$S[t]$-module over $U$, it is closed under multiplication
by each $z_i$. As it contains $1$, it contains every monomial
in $P$. Thus the map is surjective and therefore an
isomorphism in every degree.

Trivializing $L$ locally on $X$, we obtain the family by
base change from $S[t]\to P[t]$. Thus it is finite flat over
$X\times U$ of degree $\prod_i d_i$. Writing
$\pi_t\colon Y_t\to X$ for the projection, we obtain as
in~\eqref{eqn:finite-cover-pushforward}
\[
(\pi_t)_*\cO_{Y_t}\simeq
\bigoplus_{0\leq\alpha_i<d_i}L^{-|\alpha|}.
\]
In particular, $H^0(Y_t,\cO_{Y_t})=\mathbf{k}$ for every
$t\in U$. Thus the general fiber is smooth and connected,
hence integral.

Put $H_t=\pi_t^*L$ and let $V_t\subseteq H^0(Y_t,H_t)$
be the linear series spanned by the restrictions of the
tautological sections $z_0,\ldots,z_r$ to $Y_t$.
As in the proof of Theorem~\ref{thm:finite-cover-comparison},
we have
\[
R(Y_t,H_t)\simeq R\otimes_S P,\qquad
T(V_t)\simeq T\otimes_S P\simeq P/I_XP,
\]
where $S$ acts on $P$ via $x_i\mapsto(1-t)z_i^{d_i}+tF_i$.
In particular, $V_t=T(V_t)_1\simeq P_1$ since $(I_XP)_1=0$.
By the freeness of $P$ over $S$, the same comparison of
graded $\Tor$ groups gives the assertion about the Betti
numbers and
\[
K_{p,q}(X,\cF,L;W)\simeq K_{p,q}(Y_t,\pi_t^*\cF,H_t;V_t).
\]
Finally, if $W$ normally generates $R$, then
$T(V_t)=R(Y_t,H_t)$. Taking degree-one components gives
$V_t=H^0(Y_t,H_t)$. Since $H_t$ is ample and normally
generated, it is very ample. Taking a general $t\in U$
proves the last assertion.
\end{proof}

We conclude this section with an example showing that even
a general choice of a homogeneous basis of $W$ may fail to
give a smooth cover.

\begin{example}\label{ex:reducible-finite-cover}
Let $C$ be a hyperelliptic curve of genus five with
hyperelliptic pencil $A$, and put $L=\omega_C=A^4$.
By Lemma~\ref{lem:hyp-generators} and
Corollary~\ref{cor:hyp-canonical} below, a minimal weighted
generating series of $(C,L)$ is given by
\[
W_1=H^0(C,L),\qquad W_2=\langle s^2y,sty,t^2y\rangle,
\]
where $s,t$ form a basis of $H^0(C,A)$ and
$y\in H^0(C,A^6)$ is the anti-invariant generator.
Since $V(y)$ is a fixed divisor of $W_2$, the cover $Y$
is singular for any choice of a basis of $W_2$ by
Remark~\ref{rem:finite-cover-choice}.

The integrality of $Y$, however, depends on this choice.
Indeed, taking $u^2=s^2y$, $v^2=sty$ and $w^2=t^2y$, we have
\[
(v^2-uw)(v^2+uw)=0.
\]
Both factors are nonzero by~\eqref{eqn:finite-cover-pushforward},
so $Y$ is reducible. For a general basis $q_1y,q_2y,q_3y$
of $W_2$, each $q_i y$ has a simple zero away from the
other two divisors. Thus adjoining the three square roots
successively gives quadratic extensions of the function
field, so $Y$ is integral by flatness.

Nevertheless, by Corollary~\ref{cor:finite-cover-smooth},
we may deform $Y$ to a smooth integral cover of $C$ without
changing the graded Betti numbers.
\end{example}

\section{Weighted syzygies of hyperelliptic curves}
\label{sec:hyperelliptic}
In Example~\ref{ex:reducible-finite-cover}, we considered the
canonical series of a hyperelliptic curve of genus five.
More generally, we study the powers of the hyperelliptic
pencil in the non-very-ample range.

Throughout this section, let $C$ be a smooth hyperelliptic
curve of genus $g\geq2$ over an algebraically closed field
$\mathbf{k}$ of characteristic different from $2$.
Let $f\colon C\to\mathbb{P}^1$ be the hyperelliptic map and
put $A=f^*\mathcal{O}_{\mathbb{P}^1}(1)$.
For $L=A^k$, $1\leq k\leq g$, we determine the weights of
the minimal generators of $R=R(C,L)$ and the sharp range
of weighted property $(N_p)$.

The complete linear series $|L|$ maps $C$ two-to-one onto
a rational normal curve. The additional generators of higher
weights separate the two points of each reduced fiber of $f$,
giving a weighted embedding of $C$.

Since $f_*\mathcal{O}_C\simeq\mathcal{O}_{\mathbb{P}^1}
\oplus\mathcal{O}_{\mathbb{P}^1}(-g-1)$, by the projection
formula we have
\begin{equation}\label{eq:hyp-ring-pieces}
R_m\simeq H^0(\mathbb{P}^1,\mathcal{O}(mk))
\oplus H^0(\mathbb{P}^1,\mathcal{O}(mk-g-1)).
\end{equation}
The two summands are the invariant and anti-invariant parts
of $R_m$ under the hyperelliptic involution, respectively. Put
\begin{equation}\label{eq:hyp-dr}
d=\left\lceil\frac{g+1}{k}\right\rceil\geq2,
\qquad r=dk-g\geq1.
\end{equation}

\begin{lemma}\label{lem:hyp-generators}
The section ring $R(C,L)$ has a minimal weighted generating series
$W=W_1\oplus W_d$, where
\[
W_1=H^0(C,L)\simeq H^0(\mathbb P^1,\mathcal O(k)),
\qquad
W_d\simeq H^0(\mathbb P^1,\mathcal O(r-1)).
\]
In particular, the generator weights are $\bigl(1^{\,k+1},d^{\,r}\bigr)$.
\end{lemma}

\begin{proof}
Let $d,r$ as defined in~\eqref{eq:hyp-dr}. The invariant part in~\eqref{eq:hyp-ring-pieces} corresponds to the $k$-th Veronese ring corresponding to $\PP^1$, hence generated by $W_1$. $R_m$ for $m<d$ are all invariant. $W_d\simeq H^0(\PP^1,\mathcal O(r-1))$ is the first anti-invariant summand, thus indecomposable by generators of lower weights.

If $m\geq d$, multiplication of binary forms gives a surjection to the anti-invariant part of $R_m$:
\[
H^0(\mathbb P^1,\mathcal O(dk-g-1))\otimes
H^0(\mathbb P^1,\mathcal O((m-d)k))
\longrightarrow H^0(\mathbb P^1,\mathcal O(mk-g-1)),
\]
by projective normality of $\PP^1$. 
It follows that $W_1$ and $W_d$ generate every graded piece of $R(C,L)$. Therefore, $W=W_1\oplus W_d$ forms a minimal weighted generating series.
\end{proof}
\begin{remark}\label{rem:hyp-projection}
In the embedding by $|L^d|$, projection from $\PP(W_d)$
recovers the hyperelliptic map followed by the $dk$-th
Veronese embedding of $\PP^1$. By~\eqref{eq:hyp-ring-pieces},
the secant lines joining conjugate points meet $\PP(W_d)$
in points tracing out a rational normal curve of degree $r-1$
if $r\geq2$, and a single point if $r=1$.
Here we place $W_d$ in degree one.
\end{remark}

We now prove the main theorem of this section on the shape
of weighted syzygies of hyperelliptic curves. The key idea
is to use the kernel bundle associated to $W_1$ to filter
the exterior powers of the weighted kernel bundle
$M_{\widetilde W}$.

\begin{theorem}\label{thm:hyp-sharp}
Let $L=A^{\otimes k}$ with $1\leq k\leq g$, and define $d,r$
by \eqref{eq:hyp-dr}. For the minimal weighted series
$W=W_1\oplus W_d$ of Lemma~\ref{lem:hyp-generators},
\[
(C,L,W)\text{ satisfies weighted property }(N_p)
\quad\Longleftrightarrow\quad 0\leq p\leq r-1.
\]
Moreover, for every $1\leq p\leq r$, we have
\begin{equation}\label{eq:hyp-direct-obstruction}
K_{p,d(p+1)-p}(C,L;W)
\simeq H^0\big(\PP(W_d),\Omega^{p-1}_{\PP(W_d)}(p+1)\big).
\end{equation}
In particular,
$\beta_{p,d(p+1)}(C,L;W)=p\binom{r+1}{p+1}$.
\end{theorem}
\begin{proof}
Suppose first that $r=1$, so $dk=g+1$. Write
$W_d=\mathbf{k}y$ and let $I\subseteq S(W_1)$ be the ideal
of the rational normal curve of degree $k$.
By~\eqref{eq:hyp-ring-pieces}, we have $R\simeq S(W)/(I,y^2-F)$
for some $F\in\Sym^{2d}W_1$. Since $I$ is generated by
quadrics, projection onto $\Sym^2 W_d$ induces
\[
K_{1,2d-1}(C,L;W)\simeq\Sym^2 W_d\simeq W_d\otimes W_d.
\]
Thus weighted $(N_1)$ fails since $\overline w^{\,2}=d+1<2d$.

Suppose now that $r\geq2$. Pulling back the evaluation
sequence of $\cO_{\PP^1}(k)$ by $f$, we obtain
$M_L\simeq(A^{-1})^{\oplus k}$. Since $W_1=H^0(C,L)$
is base-point-free, Proposition~\ref{prop:weighted-kernel-comparison}
gives a short exact sequence
\begin{equation}\label{eq:hyp-kb-weight-one}
0\longrightarrow M_L\otimes L^{-1}
\longrightarrow M_{\widetilde W}
\longrightarrow W_d\otimes L^{-d}\longrightarrow0.
\end{equation}

Fix $1\leq p\leq r$ and $p+q\geq d(p+1)$. The exterior
power filtration of~\eqref{eq:hyp-kb-weight-one} induces
a surjection
\begin{equation}\label{eq:hyp-direct-quotient}
\pi_p\colon\wedge^p M_{\widetilde W}\otimes L^{p+q}
\twoheadrightarrow\wedge^p W_d\otimes L^{p+q-pd},
\end{equation}
whose kernel admits a filtration with graded pieces
\[
\wedge^a M_L\otimes\wedge^{p-a}W_d
\otimes L^{p+q-pd+a(d-1)},\qquad a\geq1.
\]
These are direct sums of copies of $A^m$, where
\[
m=k(p+q-pd)+a((d-1)k-1)\geq dk\geq g.
\]
Since $\omega_C\simeq A^{g-1}$, we have
$H^1(C,\ker\pi_p)=0$. Thus $H^0(\pi_p)$ is surjective.

We claim that $H^0(C,\ker\pi_p)\subseteq\im d_{p+1,q-1}$.
Consider the commutative diagram
\[
\begin{tikzcd}[column sep=1.65em,row sep=small]
\displaystyle\bigoplus_{a\geq1}
\wedge^a W_1\otimes\wedge^{p+1-a}W_d
\otimes L^{p+q-(p+1)d+a(d-1)}
\arrow[r,two heads] \arrow[d,two heads]
& \wedge^p M_{\widetilde W}\otimes L^{p+q}
\arrow[d,two heads,"\pi_p"]\\
W_1\otimes\wedge^p W_d\otimes L^{p+q-pd-1}
\arrow[r,two heads]
& \wedge^p W_d\otimes L^{p+q-pd}.
\end{tikzcd}
\]
Here the first vertical map is the projection onto the
summand with $a=1$ and the second horizontal map is induced
by the evaluation of $L$. Since $W_1$ is base-point-free,
locally we may choose a section $e$ of $W_1\otimes L^{-1}$
with $\phi_{W_1}(e)=1$. For any local section $\eta$ of
$\wedge^p M_{\widetilde W}\otimes L^{p+q}$, we have
\[
e\wedge\eta\in
\bigoplus_{a\geq1}
\wedge^a W_1\otimes\wedge^{p+1-a}W_d
\otimes L^{p+q-(p+1)d+a(d-1)}.
\]
Since $\phi_W$ vanishes on $M_{\widetilde W}$, contraction
with $\phi_W$ sends $e\wedge\eta\longmapsto\phi_W(e)\eta=\eta$.
Thus exterior multiplication by $e$ gives a local splitting
of the first horizontal map.

By~\eqref{eq:hyp-kb-weight-one}, the kernel of the first
horizontal map admits a filtration with graded pieces
\[
\wedge^a M_L\otimes\wedge^{p+1-a}W_d
\otimes L^{p+q-(p+1)d+a(d-1)},\qquad a\geq1.
\]
The induced map between the horizontal kernels is precisely
the natural quotient onto the graded piece with $a=1$.
Thus, by the snake lemma, the induced map between the
vertical kernels is surjective with kernel filtered by
the above graded pieces with $a\geq2$.
These are direct sums of copies of $A^m$, where
\[
m=k(p+q-(p+1)d)+a((d-1)k-1)
\geq2((d-1)k-1)=g+(d-2)k+r-2\geq g.
\]
Taking global sections proves the claim.

By the above diagram, the image of the summand with $a=1$
under $H^0(\pi_p)\circ d_{p+1,q-1}$ is
$\wedge^pW_d\otimes W_1R_{p+q-pd-1}$.
Thus Proposition~\ref{prop:weighted-kernel-bundle} gives
an exact sequence
\[
\wedge^{p+1}W_d\otimes R_{p+q-(p+1)d}
\longrightarrow
\wedge^pW_d\otimes
\frac{R_{p+q-pd}}{W_1R_{p+q-pd-1}}
\longrightarrow K_{p,q}(C,L;W)\longrightarrow0.
\]
By~\eqref{eq:hyp-ring-pieces} and multiplication of binary
forms, we have
\[
\frac{R_{p+q-pd}}{W_1R_{p+q-pd-1}}\simeq
\begin{cases}
0 & \text{if }p+q>d(p+1),\\
W_d & \text{if }p+q=d(p+1).
\end{cases}
\]
Hence $K_{p,q}(C,L;W)=0$ for $p+q>d(p+1)$.
When $p+q=d(p+1)$, the first map is the usual Koszul
inclusion.

Taking the $p$-th exterior power of the Euler sequence on
$\PP(W_d)$ and twisting by $\cO_{\PP(W_d)}(1)$, we obtain
\begin{equation}\label{eq:gp-exterior-euler}
0\longrightarrow\Omega^p_{\PP(W_d)}(p+1)
\longrightarrow\wedge^p W_d\otimes\cO_{\PP(W_d)}(1)
\longrightarrow\Omega^{p-1}_{\PP(W_d)}(p+1)
\longrightarrow0.
\end{equation}
Since
\[
H^0(\PP(W_d),\Omega^p_{\PP(W_d)}(p+1))\simeq\wedge^{p+1}W_d,
\qquad H^1(\PP(W_d),\Omega^p_{\PP(W_d)}(p+1))=0,
\]
taking global sections in~\eqref{eq:gp-exterior-euler}
and comparing with the above exact sequence
proves~\eqref{eq:hyp-direct-obstruction}.
In particular,
\[
\beta_{p,d(p+1)}(C,L;W)
=r\binom{r}{p}-\binom{r}{p+1}
=p\binom{r+1}{p+1}.
\]

Since $\overline w^{\,p+1}=d(p+1)$ for $1\leq p\leq r-1$,
the above vanishing proves weighted $(N_{r-1})$.
On the other hand, $\beta_{r,d(r+1)}(C,L;W)=r>0$ and
$\overline w^{\,r+1}=rd+1<d(r+1)$, so weighted $(N_r)$
fails.
\end{proof}

\begin{corollary}[The hyperelliptic canonical ring]
\label{cor:hyp-canonical}
If $g\geq3$ and $L=\omega_C=A^{\otimes(g-1)}$, the minimal
generator weights are $(1^g,2^{g-2})$. The corresponding
weighted series satisfies weighted $(N_{g-3})$ but not
weighted $(N_{g-2})$. Moreover,
\[
\beta_{p,2p+2}(R(C,\omega_C),W)
=p\binom{g-1}{p+1}
\qquad\text{for }1\leq p\leq g-2.
\]
For $g=2$, the minimal weights are $(1,1,3)$, and the
weighted series fails weighted $(N_1)$.
\end{corollary}
\begin{proof}
Since $\omega_C\simeq A^{g-1}$, taking $k=g-1$ in
\eqref{eq:hyp-dr} gives $(d,r)=(2,g-2)$ for $g\geq3$
and $(d,r)=(3,1)$ for $g=2$. The assertions follow from
Lemma~\ref{lem:hyp-generators} and
Theorem~\ref{thm:hyp-sharp}.
\end{proof}

The generator calculation in Corollary~\ref{cor:hyp-canonical} recovers
the classical presentation of the hyperelliptic canonical ring;
see \cite[\S2.3 and Proposition~2.7.2]{voight-zureick-brown}.
Theorem~\ref{thm:hyp-sharp} determines the sharp weighted $(N_p)$ range
for all the powers $A^{\otimes k}$ considered here.

\section{The weighted Lefschetz hyperplane theorem}
\label{sec:weighted-lefschetz}

Throughout this section, we work over an algebraically closed
field $\mathbf{k}$. We establish weighted analogues of Green's
hyperplane section theorems
\cite[Corollary~(3.b.4) and Theorem~(3.b.7)]{green-koszul}.
We study the behavior of weighted Koszul cohomology and
weighted property $(N_p)$ under restriction to a divisor.
We then apply these results to hyperelliptic K3 surfaces
and compare their hyperplane sections of weights one and two.

\subsection{Restriction of weighted syzygies}
\label{subsec:weighted-restriction}

 Let $X$ be an integral projective variety
of dimension $\geq2$ and let $L$ be an ample line bundle on $X$.
Put $R=R(X,L)$.

Let $0\neq s\in R_d$, $d\geq1$, cut out an integral divisor
$Y\subset X$. Write $L_Y=L|_Y$ and $R_Y=R(Y,L_Y)$.
We assume that the restriction map
\begin{equation}\label{eq:weighted-lefschetz-restriction}
H^0(X,L^m)\longrightarrow H^0(Y,L_Y^m)
\quad\text{is surjective for every }m\geq1.
\end{equation}
By the divisor sequence, a sufficient condition for
\eqref{eq:weighted-lefschetz-restriction} is
\begin{equation}\label{eq:weighted-lefschetz-vanishing}
H^1(X,L^m)=0\qquad\text{for all }m\geq1-d.
\end{equation}
If $X$ is smooth and $\operatorname{char}(\mathbf{k})=0$,
Serre duality and Kodaira vanishing give $H^1(X,L^m)=0$
for $m<0$, so it suffices to assume the vanishing for $m\geq0$.

For a weighted series $W$ of $(X,L)$, denote by $W_Y$ its
image under restriction to $Y$.

\begin{theorem}[Weighted Lefschetz hyperplane theorem]
\label{thm:weighted-lefschetz}
Let $W$ be a weighted series of $(X,L)$. Let $s\in R_d$
cut out an integral divisor $Y\subset X$ satisfying
\eqref{eq:weighted-lefschetz-restriction}. Assume that
$W\cap sR_+=0$.
Then the following hold for all $p\geq0$ and $q\in\bbZ$.
\begin{enumerate}[\normalfont(i)]
\item\label{itm:lefschetz-in-series}
If $s\in W_d$, then $W_Y\simeq W/\mathbf{k}s$ and restriction
induces a natural isomorphism
\begin{equation}\label{eq:weighted-lefschetz-koszul}
K_{p,q}(X,L;W)\xrightarrow{\ \sim\ }K_{p,q}(Y,L_Y;W_Y).
\end{equation}

\item\label{itm:lefschetz-outside-series}
If $s\notin W_d$, then restriction identifies $W$ with $W_Y$
and induces a natural long exact sequence
\begin{equation}\label{eq:weighted-lefschetz-long-exact}
\begin{aligned}
\cdots\longrightarrow K_{p,q-d}(X,L;W)
&\xrightarrow{\cdot s}K_{p,q}(X,L;W)
\longrightarrow K_{p,q}(Y,L_Y;W_Y)\\
&\longrightarrow K_{p-1,q+1-d}(X,L;W)
\xrightarrow{\cdot s}K_{p-1,q+1}(X,L;W)
\longrightarrow\cdots.
\end{aligned}
\end{equation}
If, in addition, $s\in WR$, then we have a natural short
exact sequence
\begin{equation}\label{eq:weighted-lefschetz-short-exact}
0\longrightarrow K_{p,q}(X,L;W)
\longrightarrow K_{p,q}(Y,L_Y;W_Y)
\longrightarrow K_{p-1,q+1-d}(X,L;W)
\longrightarrow0.
\end{equation}
\end{enumerate}
\end{theorem}

\begin{proof}
Since $X$ and $Y$ are integral of positive dimension, negative
powers of $L$ and $L_Y$ have no global sections. Restriction is
an isomorphism in degree zero. Thus the divisor sequence and
\eqref{eq:weighted-lefschetz-restriction} give a short exact
sequence of graded $S(W)$-modules
\begin{equation}\label{eq:weighted-lefschetz-section-rings}
0\longrightarrow R(-d)\xrightarrow{\cdot s}R
\longrightarrow R_Y\longrightarrow0.
\end{equation}
In particular, $R_Y\simeq R/(s)$. By assumption, we have
\[
\ker(W\to W_Y)
=W\cap sR
=(W_d\cap\mathbf{k}s)\oplus(W\cap sR_+)
=W_d\cap\mathbf{k}s.
\]

For~\textup{(\ref{itm:lefschetz-in-series})}, we have
$W_Y\simeq W/\mathbf{k}s$. Since $s$ is a nonzerodivisor
on $R$, applying Lemma~\ref{lem:weighted-regular-reduction}
with $B=R$ and $U=\langle s\rangle$, we obtain
\[
\Tor_p^{S(W)}(R,\mathbf{k})_{p+q}
\simeq\Tor_p^{S(W_Y)}(R_Y,\mathbf{k})_{p+q}.
\]
The assertion follows from Theorem~\ref{thm:weighted-syzygy}.

For~\textup{(\ref{itm:lefschetz-outside-series})}, we have
$S(W)\simeq S(W_Y)$. Applying
$\Tor^{S(W)}_\bullet(-,\mathbf{k})$ to
\eqref{eq:weighted-lefschetz-section-rings} and taking the
component of degree $p+q$ gives
\eqref{eq:weighted-lefschetz-long-exact}.

Suppose further that $s\in WR$. Recall that the natural
$S(W)$-module structure on $\Tor_p^{S(W)}(R,\mathbf{k})$
factors through $\mathbf{k}=S(W)/S(W)_+$. In particular,
multiplication by any element of $W$ induces the zero map on
$\Tor_p^{S(W)}(R,\mathbf{k})$, as in
\cite[(1.b.11)]{green-koszul}.
Since $\Tor_p^{S(W)}(R,\mathbf{k})$ is naturally an $R$-module,
it is annihilated by $WR$. Thus the maps induced by
multiplication by $s$ in
\eqref{eq:weighted-lefschetz-long-exact} vanish, giving
\eqref{eq:weighted-lefschetz-short-exact}.
\end{proof}

The assumption $W\cap sR_+=0$ in
Theorem~\ref{thm:weighted-lefschetz} holds whenever $d$ is
at least the largest weight of $W$. In particular, taking
$W=H^0(X,L)$ in weight one and $d=1$ in
Theorem~\ref{thm:weighted-lefschetz}~\textup{(\ref{itm:lefschetz-in-series})}
recovers Green's hyperplane section theorem.

We now specialize to the case when $W$ minimally generates $R$.
Since $W$ maps isomorphically onto $Q(R)$ and
$sR_+\subseteq R_+^2$, we have $W\cap sR_+=0$. Moreover,
$WR=R_+$, so the additional assumption in
Theorem~\ref{thm:weighted-lefschetz}~\textup{(\ref{itm:lefschetz-outside-series})}
is automatic. Denote by $[s]$ the image of $s$ under the natural
projection $R_+\to Q(R)=R_+/R_+^2$.

\begin{corollary}\label{cor:weighted-lefschetz-generators}
Let $W$ be a minimal weighted generating series of $(X,L)$.
Let $s\in R_d$ cut out an integral divisor $Y\subset X$
satisfying \eqref{eq:weighted-lefschetz-restriction}.
Then $W_Y$ generates $R_Y$, and the following hold.
\begin{enumerate}[\normalfont(i)]
\item\label{itm:lefschetz-generators-in-series}
If $s\in W_d$, then $W_Y\simeq W/\mathbf{k}s$ is a minimal
weighted generating series of $(Y,L_Y)$, and
\eqref{eq:weighted-lefschetz-koszul} holds.

\item\label{itm:lefschetz-generators-outside-series}
If $s\notin W_d$, then $W_Y\simeq W$ and
\eqref{eq:weighted-lefschetz-short-exact} holds.
In this case $W_Y$ is minimal if and only if $[s]=0$.
\end{enumerate}
\end{corollary}

\begin{proof}
Since $R_Y\simeq R/(s)$, the series $W_Y$ generates $R_Y$.
By Theorem~\ref{thm:weighted-lefschetz}, it remains to
prove the assertions on minimality. By
\eqref{eq:minimal-generators-quotient}, we have
$Q(R_Y)\simeq Q(R)/\langle[s]\rangle$.
Since $W\simeq Q(R)$, if $s\in W_d$, then
$W_Y\simeq W/\mathbf{k}s\simeq Q(R_Y)$. If $s\notin W_d$,
then $W_Y\simeq W$, so the natural map $W_Y\to Q(R_Y)$
is an isomorphism if and only if $[s]=0$.
\end{proof}

By Corollary~\ref{cor:weighted-lefschetz-generators},
the restriction $W_Y$ of a minimal weighted generating
series $W$ need not be minimal. Nevertheless, the graded
Betti numbers of $R_Y$ with respect to a minimal weighted
generating series are determined by those of $R$, the
degree of $s$, and whether $[s]$ vanishes.

\begin{corollary}[Graded Betti numbers]
\label{cor:weighted-lefschetz-minimal}
Let $W$ and $V$ be minimal weighted generating series of
$(X,L)$ and $(Y,L_Y)$, respectively. Then for all $i\geq0$
and $j\in\bbZ$,
\[
\beta_{i,j}(R_Y,V)=
\begin{cases}
\beta_{i,j}(R,W), & [s]\neq0,\\[2pt]
\beta_{i,j}(R,W)+\beta_{i-1,j-d}(R,W), & [s]=0,
\end{cases}
\]
Moreover, $V$ has the
same weights as $W$, except that the number of generators
of weight $d$ decreases by one if $[s]\neq0$.
\end{corollary}

\begin{proof}
The assertion about the weights follows from
$Q(R_Y)\simeq Q(R)/\langle[s]\rangle$. By
Proposition~\ref{prop:minimal-series-invariance}, the graded
Betti numbers are independent of the choice of minimal weighted
generating series. Thus we may choose $W$ and $V$ as follows.

If $[s]\neq0$, extend $[s]$ to a homogeneous basis of $Q(R)$
and lift this basis to $R$, taking $s$ as the lift of $[s]$.
Then $s\in W_d$, so we may take $V=W_Y$ by
Corollary~\ref{cor:weighted-lefschetz-generators}~\textup{(\ref{itm:lefschetz-generators-in-series})}.
The first equality follows from
\eqref{eq:weighted-lefschetz-koszul}.

If $[s]=0$, then $s\notin W_d$ since $W\cap R_+^2=0$.
By Corollary~\ref{cor:weighted-lefschetz-generators}~\textup{(\ref{itm:lefschetz-generators-outside-series})},
we may again take $V=W_Y$. Taking dimensions in
\eqref{eq:weighted-lefschetz-short-exact} with $p=i$, $q=j-p$ gives
the second equality.
\end{proof}

\begin{remark}\label{rem:weighted-lefschetz-redundant-generator}
If $[s]\neq0$ and $s\notin W_d$, then $W_Y$ contains
one redundant generator of weight $d$. By
Remark~\ref{rem:weighted-redundant-section}, this
accounts for the additional term in
\eqref{eq:weighted-lefschetz-short-exact}.
\end{remark}

We next consider the behavior of weighted property $(N_p)$
under restriction.

\begin{corollary}\label{cor:weighted-lefschetz-Np}
In the notation of Corollary~\ref{cor:weighted-lefschetz-minimal},
the following hold.
\begin{enumerate}[\normalfont(i)]
\item\label{itm:lefschetz-Np-lifting}
If $V$ satisfies weighted $(N_p)$, then so does $W$.
\item\label{itm:lefschetz-Np-restriction}
If $V$ contains $p+1$ generators of weight at least $d$,
then the converse to~\textup{(\ref{itm:lefschetz-Np-lifting})}
holds.
\end{enumerate}
\end{corollary}

\begin{proof}
Let $\overline w^{\,i+1}$ and $\overline v^{\,i+1}$ denote
the sums of the $i+1$ largest weights of $W$ and $V$,
respectively. By Corollary~\ref{cor:weighted-lefschetz-minimal},
we have $\beta_{i,j}(R,W)\leq\beta_{i,j}(R_Y,V)$ and
$\overline v^{\,i+1}\leq\overline w^{\,i+1}$,
proving~\textup{(\ref{itm:lefschetz-Np-lifting})}.

For~\textup{(\ref{itm:lefschetz-Np-restriction})}, suppose that
$W$ satisfies weighted $(N_p)$. By assumption,
$\overline v^{\,i+1}=\overline w^{\,i+1}$ for
$1\leq i\leq p$. If $[s]\neq0$, the assertion follows
immediately from the equality of graded Betti numbers.

If $[s]=0$, then for $1\leq i\leq p$ and
$j>\overline w^{\,i+1}$, we have $j-d>\overline w^{\,i}$,
since the $(i+1)$-st largest weight of $W$ is at least $d$.
Hence
\[
\beta_{i,j}(R_Y,V)
=\beta_{i,j}(R,W)+\beta_{i-1,j-d}(R,W)=0,
\]
as desired.
\end{proof}

\subsection{Hyperelliptic K3 surfaces}
\label{subsec:hyperelliptic-k3}

By Corollary~\ref{cor:weighted-lefschetz-minimal}, restriction
to a hyperplane section defined by a minimal generator
preserves the graded Betti numbers. We show that weighted
property $(N_p)$ may nevertheless fail to be preserved,
even for a general hyperplane section of weight two.

Assume $\operatorname{char}(\mathbf{k})=0$. Let $X$ be a K3
surface and $L$ an ample base-point-free line bundle with
$L^2=2g-2$, $g\geq2$. Suppose that a general member
$C=V(s)\in|L|$ is hyperelliptic. By adjunction and
$H^1(X,\cO_X)=0$, the restriction of $|L|$ to $C$ is the
complete canonical series. Thus $|L|$ maps $X$ two-to-one
onto its image.

Put $R=R(X,L)$ and let $W$ be a minimal weighted generating
series of $(X,L)$. By Kodaira vanishing, Serre duality and
$H^1(X,\cO_X)=0$, we have $H^1(X,L^m)=0$ for all
$m\in\bbZ$. In particular,
\eqref{eq:weighted-lefschetz-restriction} holds for every
integral member of $|dL|$, $d\geq1$.

\begin{corollary}\label{cor:weighted-hyperelliptic-k3}
The minimal generator weights of $R$ are
\[
\begin{cases}
(1^3,3),&g=2,\\
(1^{g+1},2^{g-2}),&g\geq3.
\end{cases}
\]
For $g\geq3$, $W$ satisfies weighted $(N_{g-3})$ and fails
weighted $(N_{g-2})$, with
$\beta_{g-2,2g-2}(R,W)=g-2$. For $g=2$, $W$ fails
weighted $(N_1)$.
\end{corollary}

\begin{proof}
Since $s\in W_1=H^0(X,L)$ and $L|_C\simeq\omega_C$,
Corollary~\ref{cor:weighted-lefschetz-generators}~\textup{(\ref{itm:lefschetz-generators-in-series})}
shows that $W_C\simeq W/\mathbf{k}s$ minimally generates
$R(C,\omega_C)$ and restriction induces isomorphisms
\[
K_{p,q}(X,L;W)\xrightarrow{\ \sim\ }
K_{p,q}(C,\omega_C;W_C).
\]
Thus the minimal weights of $R$ are obtained from those of
$R(C,\omega_C)$ by adjoining one generator of weight one.
Since removing a generator of weight one preserves the
relevant weight sums, $W$ and $W_C$ satisfy weighted
$(N_p)$ simultaneously. The assertions follow from
Corollary~\ref{cor:hyp-canonical}.
\end{proof}

\begin{remark}\label{rem:hyperelliptic-k3-cover}
For $g\geq3$, Corollary~\ref{cor:finite-cover-smooth}
gives a smooth integral cover $\pi\colon Y\to X$
of degree $2^{g-2}$ such that, putting $H=\pi^*L$, we have
\[
K_{p,q}(X,L;W)\simeq K_{p,q}(Y,H).
\]
Since $\omega_X\simeq\cO_X$ and
$\lambda(W)-r(W)-1=g-2$, adjunction as
in~\eqref{eqn:finite-cover-adjunction} gives
$\omega_Y\simeq H^{g-2}$. In particular, when $g=3$,
the weighted syzygies of $(X,L)$ are precisely the
canonical syzygies of the smooth double cover $Y$.
\end{remark}

We now compare hyperplane sections of weights one and two.
Suppose that $g\geq3$ and take a general member
$D=V(t)\in|2L|$. Put $\theta=L|_D$. By adjunction,
$g(D)=4g-3$ and $\theta^{\otimes2}\simeq\omega_D$,
so $\theta$ is a theta characteristic on $D$.

By Corollary~\ref{cor:weighted-hyperelliptic-k3},
$\dim Q(R)_2=g-2>0$. Thus a general $t\in R_2$ has
$[t]\neq0$, and we may choose $W$ with $t\in W_2$.

\begin{proposition}\label{prop:weighted-lefschetz-k3}
The weighted embeddings of $(X,L)$, $(C,\omega_C)$ and
$(D,\theta)$ have the same graded Betti numbers. For
$g\geq4$, their minimal generator weights and the ranges
of weighted property $(N_p)$ are given by
\[
\begin{array}{@{}lcc@{}}
\toprule
 & \text{Generator weights} & \text{Range of weighted }(N_p)\\
\midrule
(X,L) & (1^{g+1},2^{g-2}) & 0\leq p\leq g-3\\
(C,\omega_C) & (1^g,2^{g-2}) & 0\leq p\leq g-3\\
(D,\theta) & (1^{g+1},2^{g-3}) & 0\leq p\leq g-4\\
\bottomrule
\end{array}
\]
\end{proposition}

\begin{proof}
Since $s\in W_1$ and $t\in W_2$, by
Corollary~\ref{cor:weighted-lefschetz-generators}~\textup{(\ref{itm:lefschetz-generators-in-series})},
$W_C\simeq W/\mathbf{k}s$ and $W_D\simeq W/\mathbf{k}t$
minimally generate $R(C,\omega_C)$ and $R(D,\theta)$,
respectively. Moreover, restriction induces isomorphisms
\[
K_{p,q}(C,\omega_C;W_C)
\xleftarrow{\ \sim\ }K_{p,q}(X,L;W)
\xrightarrow{\ \sim\ }K_{p,q}(D,\theta;W_D)
\]
for all $p\geq0$ and $q\in\bbZ$. This proves the assertions
on the generator weights and the graded Betti numbers.

Suppose now that $g\geq4$. By
Corollaries~\ref{cor:hyp-canonical} and
\ref{cor:weighted-hyperelliptic-k3}, both $W$ and $W_C$
satisfy weighted $(N_{g-3})$ and fail weighted $(N_{g-2})$.
Since $W_D$ has $g-3$ generators of weight two,
Corollary~\ref{cor:weighted-lefschetz-Np}~\textup{(\ref{itm:lefschetz-Np-restriction})}
gives weighted $(N_{g-4})$ for $W_D$ when $g\geq5$.
We claim that $W_D$ fails weighted $(N_{g-3})$.

Indeed, by Corollary~\ref{cor:hyp-canonical}, we have
\[
\beta_{g-3,2g-4}(R(D,\theta),W_D)
=\beta_{g-3,2g-4}(R(C,\omega_C),W_C)
=(g-3)(g-1)>0.
\]
However, the sum of the $g-2$ largest weights is
$2g-4$ for $W$ and $W_C$, and $2g-5$ for $W_D$.
Thus $W_D$ fails weighted $(N_{g-3})$.
\end{proof}

Such hyperelliptic K3 surfaces exist for every $g\geq4$.
Indeed, let $\mathbb F_e=\PP_{\PP^1}(\cO_{\PP^1}
\oplus\cO_{\PP^1}(e))$ be the Hirzebruch surface with
$e=0,1$. Denote by $E$ and $F$ a minimal section and
a fiber of the ruling, respectively. Let
$f\colon X\to\mathbb F_e$ be a double cover branched
along a smooth member of $|-2K_{\mathbb F_e}|$ and put
$L=f^*\cO_{\mathbb F_e}(E+nF)$ for $n\geq2$.
Since $(K_{\mathbb F_e}+E+nF)\cdot F=-1$, the projection
formula gives $|L|=f^*|E+nF|$. Since a general member of
$|E+nF|$ is rational and $L^2=2(2n-e)$, we obtain a
hyperelliptic K3 surface $X$ of genus $2n-e+1$.

For any $p\geq1$, taking $g=p+3$ in
Proposition~\ref{prop:weighted-lefschetz-k3}, we see that
$W_D$ has exactly $p$ generators of weight two and fails
weighted $(N_p)$, although $W$ satisfies weighted $(N_p)$.
Thus the numerical assumption in
Corollary~\ref{cor:weighted-lefschetz-Np}~\textup{(\ref{itm:lefschetz-Np-restriction})}
is sharp, even when restriction preserves the graded Betti
numbers.

\section{Weighted pencils on curves}
\label{sec:wp-cm}

Throughout this section, let $C$ be a smooth projective curve
of genus $g$ over an algebraically closed field $\mathbf{k}$
and let $L$ be an ample line bundle on $C$. Put $R:=R(C,L)$.

We introduce a weighted version of Castelnuovo's base-point-free
pencil trick and apply it to characterize the Cohen--Macaulayness
of the coordinate ring of a weighted series. We will use this
criterion for log linear series in Section~\ref{sec:log-series}.
In Section~\ref{sec:sharp-weighted-pencil}, we apply the weighted
pencil trick to bound the support of the graded Betti table of $R$.

\subsection{The weighted base-point-free pencil trick}
\label{subsec:weighted-pencil-trick}

\begin{definition}[Weighted pencil]\label{def:wp-curve}
A \emph{weighted pencil of weights $(a,b)$} on $(C,L)$ is a
two-dimensional base-point-free weighted series
$U=\langle x\rangle\oplus\langle z\rangle\subseteq R(C,L)$
with $\deg x=a$, $\deg z=b$ and $a,b>0$.
\end{definition}

Observe that a base-point-free weighted series $W$ of $(C,L)$
need not contain a weighted pencil. However, the graded algebra
$T(W)$ generated by $W$ always contains one. Indeed, let $e$
be a common multiple of the weights of $W$. Taking suitable
powers of the generators of $W$, we see that $T(W)_e$
globally generates $L^e$. Hence a general pencil in $T(W)_e$
is base-point-free. In particular, $T(W)$ contains a weighted
pencil of weights $(e,e)$.

In the next subsection it suffices to take a weighted pencil
$U\subseteq T(W)$, whereas in Section~\ref{sec:sharp-weighted-pencil}
we require $U\subseteq W$.

\begin{proposition}[Weighted base-point-free pencil trick]
\label{prop:wp-trick}
Let $U=\langle x\rangle\oplus\langle z\rangle$ be a weighted
pencil of weights $(a,b)$. The evaluation sequence
\eqref{eq:weighted-kernel-bundle} for $U$ is given by
\begin{equation}\label{eq:wp-evaluation}
0\longrightarrow L^{-a-b}\xrightarrow{(-z,x)}
L^{-a}\oplus L^{-b}\xrightarrow{(x,z)}\cO_C\longrightarrow0.
\end{equation}
Put $A_R:=R/(x,z)$. For every $m\in\bbZ$, we have an
exact sequence
\begin{equation}\label{eq:wp-sections}
0\longrightarrow R_{m-a-b}\xrightarrow{(-z,x)}
R_{m-a}\oplus R_{m-b}\xrightarrow{(x,z)}R_m
\longrightarrow (A_R)_m\longrightarrow0
\end{equation}
and an isomorphism
\begin{equation}\label{eq:wp-cohomology}
(A_R)_m\simeq\ker\bigl[H^1(C,L^{m-a-b})\xrightarrow{(-z,x)}
H^1(C,L^{m-a})\oplus H^1(C,L^{m-b})\bigr].
\end{equation}
\end{proposition}

\begin{proof}
Since $r(U)=1$ and $\lambda(U)=a+b$, we have
\[
M_{\widetilde U}=\det M_{\widetilde U}
\simeq L^{-\lambda(U)}=L^{-a-b},
\]
giving~\eqref{eq:wp-evaluation}. Twisting
\eqref{eq:wp-evaluation} by $L^m$ and taking cohomology
gives both assertions, as
$(A_R)_m=R_m/(xR_{m-a}+zR_{m-b})$.
When $a=b=1$, twisting~\eqref{eq:wp-evaluation} by $L$
gives the ordinary base-point-free pencil sequence.
\end{proof}

\begin{corollary}\label{cor:wp-section-ring}
With the above notation, $R$ is a free $S(U)$-module
of rank $ab\deg L$ and $x,z$ form a regular sequence
on $R$. In particular, $R$ is Cohen--Macaulay of
dimension two. Put
\[
\tau:=\max\{n\in\bbZ:H^1(C,L^n)\neq0\},
\qquad D:=a+b+\tau.
\]
Then $(A_R)_m=0$ for $m>D$, $(A_R)_D\simeq H^1(C,L^\tau)$
and $\dim_{\mathbf{k}}A_R=ab\deg L$.
\end{corollary}

\begin{proof}
By~\eqref{eq:wp-sections} and Theorem~\ref{thm:weighted-syzygy},
we have
\[
\Tor_p^{S(U)}(R,\mathbf{k})_{p+q}
\simeq K_{p,q}(C,L;U)
\simeq
\begin{cases}
(A_R)_q & \text{if }p=0,\\
0 & \text{if }p\geq1.
\end{cases}
\]
Since $R$ is finite over $S(U)$ by
Remark~\ref{rem:weighted-series-module-finite}, it follows
that $R$ is free over $S(U)=\mathbf{k}[x,z]$. Thus $x,z$
form a regular sequence on $R$ and $R$ is Cohen--Macaulay
of dimension two.

Since $D=a+b+\tau$, we have $m-a,m-b>\tau$ for $m\geq D$.
Thus~\eqref{eq:wp-cohomology} gives
\[
(A_R)_m\simeq H^1(C,L^{m-a-b})
\qquad\text{for }m\geq D.
\]
In particular, $(A_R)_m=0$ for $m>D$ and
$(A_R)_D\simeq H^1(C,L^\tau)$.

Finally, taking $N\gg0$ and summing~\eqref{eq:wp-sections}
over $0\leq m\leq N$, we obtain
\[
\rank_{S(U)}R=\dim_{\mathbf{k}}A_R
=\sum_{m=N-a+1}^N
\bigl(h^0(C,L^m)-h^0(C,L^{m-b})\bigr)
=ab\deg L,
\]
where the last equality follows from Riemann--Roch.
\end{proof}
\subsection{Cohen--Macaulayness of the coordinate ring}
\label{subsec:coordinate-ring-cm}

Let $W$ be a base-point-free weighted series of $(C,L)$,
without assuming that $\varphi_W$ is a closed immersion.
Put $T:=T(W)=\operatorname{im}(S(W)\longrightarrow R)$
and $Q:=R/T$. Let $U=\langle x\rangle\oplus\langle z\rangle
\subseteq T$ be a weighted pencil of weights $(a,b)$.

We would like to know when~\eqref{eq:wp-sections} remains
exact upon replacing $R$ by $T$ and $A_R$ by $T/(x,z)$.
Since $R$ is finite over $S(U)$ by
Corollary~\ref{cor:wp-section-ring}, so is $T$. Thus $x,z$
form a homogeneous system of parameters for $T$, and the
question amounts to asking whether $T$ is Cohen--Macaulay.

\begin{proposition}\label{prop:wp-cm}
With the above notation, $T$ is Cohen--Macaulay if and
only if the map
\[
Q\xrightarrow{(-z,x)}Q(b)\oplus Q(a)
\]
is injective. Moreover, if $\varphi_W$ is a closed immersion,
then they are equivalent to normal generation of
$\varphi_W$.
\end{proposition}

\begin{proof}
Let $f,g\in T$ with $xf+zg=0$. By~\eqref{eq:wp-sections},
there exists a unique $u\in R$ such that
\[
(f,g)=(-zu,xu).
\]
Thus~\eqref{eq:wp-sections} remains exact upon replacing
$R$ by $T$ and $A_R$ by $T/(x,z)$ if and only if
\[
xu,zu\in T\quad\Longrightarrow\quad u\in T,
\]
which is precisely the injectivity of the above map.
Since $T$ is a two-dimensional domain, the last assertion
follows from~\cite[Remarks~3.14~(1)--(2)]{brown-erman-linear-syzygy}.
\end{proof}

For the log linear series in Section~\ref{sec:log-series},
we will use the following special case.

\begin{corollary}\label{cor:wp-division}
Suppose that $\varphi_W$ is a closed immersion and
$U=\langle x,z\rangle\subseteq T$ is a weighted pencil of
weights $(1,d)$. Put $Z:=V(z)$. Then $T$ is Cohen--Macaulay
if and only if multiplication by $z$ induces an injection
$Q\hookrightarrow Q(d)$, or equivalently, if restriction
induces an injection
\[
(T/(z))_{n+d}\longrightarrow H^0(Z,L^{n+d}|_Z)
\qquad\text{for every }n\geq0.
\]
\end{corollary}

\begin{proof}
Let $\sigma\in R_n$. Since $C\simeq\Proj T$ and $\deg x=1$,
we have $\sigma/x^n\in(T_x)_0$. Clearing denominators, we see
that some power of $x$ annihilates the class of $\sigma$ in $Q$.
If $zv=0$ for some $0\neq v\in Q$, choose $j\geq1$ minimal
such that $x^jv=0$. Then $0\neq x^{j-1}v$ is annihilated by
both $x$ and $z$. The first assertion follows from
Proposition~\ref{prop:wp-cm}.

Since $Z=V(z)$, we have
\[
\ker\bigl[Q_n\xrightarrow{\cdot z}Q_{n+d}\bigr]
\simeq\frac{T_{n+d}\cap zR_n}{zT_n}
=\ker\bigl[(T/(z))_{n+d}\longrightarrow
H^0(Z,L^{n+d}|_Z)\bigr].\qedhere
\]
\end{proof}

\begin{example}\label{ex:wp-one-section}
We revisit~\cite[Example~2.1 and Remark~2.5]
{brown-erman-linear-syzygy}.
Let $C=\PP^1_{[s:t]}$, $L=\cO_C(2)$ and put
\[
W=\langle s^2,st\rangle\oplus\langle st^3,t^4\rangle,
\qquad W'=W\oplus\langle t^6\rangle.
\]
Since $t^6=t^2\cdot t^4$, we have $W'R=WR$. Thus
Remark~\ref{rem:weighted-redundant-section} describes the
effect of adjoining $t^6$ on the weighted syzygies of $R$.

Put $T=T(W)$ and $T'=T(W')$. Since
$T_2=T'_2=H^0(C,L^2)$, both weighted series induce closed
immersions. Observe that
\[
R/T=\overline{t^2}\mathbf{k}[t^4],\qquad
R/T'=\mathbf{k}\overline{t^2}.
\]
Taking the weighted pencil $U=\langle s^2,t^4\rangle$, we see
that multiplication by $t^4$ is injective on $R/T$ and zero
on $R/T'$. Thus adjoining $t^6$ destroys Cohen--Macaulayness
of the coordinate ring by Corollary~\ref{cor:wp-division}.

Suppose that $\operatorname{char}(\mathbf{k})=0$. Since
$R/T'$ is finite-dimensional whereas $R/T$ is not, the
induced linear series embeds the finite cover associated to
$W'$ but fails to embed the one associated to $W$ by
Proposition~\ref{prop:finite-cover-embedding}.
\end{example}

\section{Weighted syzygies of log linear series}
\label{sec:log-series}

Throughout this section, let $C$ be a smooth projective curve
of genus $g$ over an algebraically closed field $\mathbf{k}$,
$L$ an ample line bundle on $C$ and $D>0$ an effective divisor
on $C$. Put $A:=L(-D)$ and $R:=R(C,L)$.

Let $W=W_1\oplus W_d$ be a log complete series of type $(D,d)$
for $(C,L)$ in the sense of Brown and Erman
\cite[Definition~3.8]{brown-erman-linear-syzygy}. Recall that
$W_1=H^0(C,A)$ and $W_d$ is a complement to the image of
$\Sym^d W_1$ in $H^0(C,L^d)$. Brown and Erman
\cite[Theorem~1.5]{brown-erman-linear-syzygy} showed that if
$\deg A\geq2g+1+p$ for some $p\geq0$, then the embedding
defined by $W$ satisfies weighted $(N_{p+d\deg D})$-condition
in their sense. Since $A$ is normally generated in this case, by
Riemann--Roch we have $\dim W_d=h^0(C,L^d)-h^0(C,A^d)=d\deg D$.
Thus the shift in the index of $(N_p)$ is precisely the
number of generators of higher weight. We would like to
know whether the same holds when these generators have
different weights.

\begin{definition}\label{def:log-linear-series}
A weighted series $W=W_1\oplus V$ of $(C,L)$, where
$V=\bigoplus_{d\geq2}W_d$, is a \emph{log linear series
of type $D$} if $W_1=H^0(C,L(-D))\subseteq H^0(C,L)$
and $L(-D)$ is globally generated. We say that $W$ is
\emph{nonspecial} if $H^1(C,L(-D))=0$.
\end{definition}

In particular, $D$ is the fixed divisor of $W_1$. Thus $W$
is base-point-free if and only if the induced map
$\widetilde V\to\cO_D$ is surjective.

In what follows, let $W=W_1\oplus V$ be a base-point-free,
nonspecial log linear series of type $D$ for $(C,L)$ with
$m:=\dim V\geq1$. Put
$T:=T(W)=\operatorname{im}(S(W)\longrightarrow R)$
and $Q:=R/T$. Since $A$ is nonspecial, restriction induces
an isomorphism $Q_1=H^0(C,L)/H^0(C,A)\simeq H^0(D,L|_D)$.
In particular, $\dim Q_1=\deg D>0$, so $T\subsetneq R$.

We first relate ordinary property $(N_p)$ of $A$ to weighted
property $(N_{p+m})$ of $R$ over $S(W)$. We then compare
the syzygies of $T$ and $R$ and characterize
Cohen--Macaulayness of $T$ in terms of the periodicity
of $\dim Q_n, n\geq 0$.

\subsection{The shift in weighted property
\texorpdfstring{$(N_p)$}{(Np)}}
\label{subsec:log-section-ring}

As in Section~\ref{sec:hyperelliptic}, we compare the kernel
bundles associated to $W_1$ and $W$. Since $W_1$ has fixed
divisor $D$, the quotient in
Proposition~\ref{prop:weighted-kernel-comparison} is now
an elementary transformation of $\widetilde V$ along $D$.

\begin{theorem}\label{thm:log-series-Np}
With the above notation, for $1\leq i\leq\dim W-2$ and
$i+j>\overline w^{\,i+1}$, we have
\begin{equation}\label{eq:log-series-obstruction}
K_{i,j}(C,L;W)\simeq
\begin{cases}
K_{i-m,2}(C,A),
& i\geq m,\quad i+j=\overline w^{\,i+1}+1,\\[2pt]
0,&\text{otherwise}.
\end{cases}
\end{equation}
In particular, if $\deg A>0$, then for every $p\geq0$,
\[
(C,A)\text{ satisfies ordinary property }(N_p)
\quad\Longleftrightarrow\quad
R(C,L)\text{ satisfies weighted property }(N_{p+m})
\text{ over }S(W).
\]
\end{theorem}

\begin{proof}
Since $A=L(-D)$ is globally generated, the image of
$\phi_{W_1}:W_1\otimes L^{-1}\to\cO_C$ is $\cO_C(-D)$.
By Proposition~\ref{prop:weighted-kernel-comparison}, we have
a short exact sequence
\[
0\longrightarrow M_A\otimes L^{-1}
\longrightarrow M_{\widetilde W}
\longrightarrow\Gamma_{V,D}\longrightarrow0,
\]
where $\Gamma_{V,D}=\ker(\widetilde V\to\cO_D)$ is locally
free of rank $m$. In particular,
\begin{equation}\label{eq:log-series-det-Gamma}
\det\Gamma_{V,D}\simeq L^{-\lambda(V)}(-D).
\end{equation}

Fix $1\leq i\leq\dim W-2$ and $i+j>\overline w^{\,i+1}$.
By the definition of $\overline w^{\,i+1}$, every summand
of $\wedge^{i+1}\widetilde W\otimes L^{i+j}$ is of the
form $L^u$ with $u\geq1$. Since $A$ is nonspecial, we have
$H^1(C,L^u)=0$ for every $u\geq1$. Thus by
Proposition~\ref{prop:weighted-kernel-bundle},
\begin{equation}\label{eq:log-series-Koszul-kernel}
K_{i,j}(C,L;W)\simeq
H^1\!\big(C,\wedge^{i+1}M_{\widetilde W}\otimes L^{i+j}\big).
\end{equation}

Taking the $(i+1)$-st exterior power of the above exact
sequence and twisting by $L^{i+j}$, we obtain a filtration
of $\wedge^{i+1}M_{\widetilde W}\otimes L^{i+j}$ with
graded pieces
\begin{equation}\label{eq:log-series-exterior-filtration}
\wedge^a M_A\otimes\wedge^b\Gamma_{V,D}\otimes L^{i+j-a},
\qquad a+b=i+1.
\end{equation}
Write $v_1,\ldots,v_m$ for the weights of a homogeneous
basis of $V$ and put $v_I:=\sum_{\ell\in I}v_\ell$ for
$I\subseteq\{1,\ldots,m\}$. By
Lemma~\ref{lem:exterior-elementary-transform}, the inclusion
\[
(\wedge^b\widetilde V)(-D)
\longrightarrow\wedge^b\Gamma_{V,D}
\]
has cokernel supported on $D$. Since
$\wedge^b\widetilde V\simeq\bigoplus_{|I|=b}L^{-v_I}$,
the first cohomology group of~\eqref{eq:log-series-exterior-filtration}
vanishes provided that
\[
H^1\!\big(C,\wedge^a M_A\otimes L^u(-D)\big)=0,
\qquad u=i+j-a-v_I,\quad |I|=b.
\]
Since $u\geq1$ and $L^u(-D)=A^u((u-1)D)$, it suffices to show
that
\begin{equation}\label{eq:log-series-required-vanishing}
H^1\!\big(C,\wedge^a M_A\otimes A^u\big)=0.
\end{equation}

We first observe that~\eqref{eq:log-series-required-vanishing}
holds for every $a\geq0$ and $u\geq2$. Indeed, taking the
$(a+1)$-st exterior power of the evaluation sequence of $A$
and twisting by $A^{u-1}$ gives a surjection
\[
\wedge^{a+1}W_1\otimes A^{u-1}
\twoheadrightarrow\wedge^a M_A\otimes A^u.
\]
Since $H^1(C,A^{u-1})=0$, the desired vanishing follows.

It remains to consider $u=1$. If $a=0$, then
\eqref{eq:log-series-required-vanishing} follows from the
nonspeciality of $A$. Suppose that $a\geq1$. Since
$a+v_I\leq\overline w^{\,i+1}<i+j=a+v_I+1$,
we necessarily have
\[
a+v_I=\overline w^{\,i+1},\qquad
i+j=\overline w^{\,i+1}+1.
\]
Since every weight of $V$ is at least two and $a\geq1$,
the first equality implies that $b=m$ and $a=i+1-m$.
In particular, $i\geq m$.

Thus all the graded pieces in
\eqref{eq:log-series-exterior-filtration} have vanishing
first cohomology except possibly the one with $b=m$
when $i\geq m$ and $i+j=\overline w^{\,i+1}+1$.
In this case, by~\eqref{eq:log-series-det-Gamma}, we have
\[
\wedge^a M_A\otimes\det\Gamma_{V,D}\otimes L^{i+j-a}
\simeq\wedge^{i+1-m}M_A\otimes A.
\]
Since $\rank\Gamma_{V,D}=m$, this graded piece is a
quotient of $\wedge^{i+1}M_{\widetilde W}\otimes L^{i+j}$
whose kernel admits a filtration with graded pieces given
by~\eqref{eq:log-series-exterior-filtration} for $b<m$.
By the preceding vanishing and
\eqref{eq:log-series-Koszul-kernel}, we obtain
\[
K_{i,j}(C,L;W)
\simeq H^1\!\big(C,\wedge^{i+1-m}M_A\otimes A\big)
\simeq K_{i-m,2}(C,A),
\]
where the last isomorphism follows from
Proposition~\ref{prop:weighted-kernel-bundle} and
$H^1(C,A)=0$. This proves~\eqref{eq:log-series-obstruction}.

Finally, suppose that $\deg A>0$. By
\eqref{eq:log-series-required-vanishing} for $u\geq2$,
we have $K_{i,q}(C,A)=0$ for every $i\geq0$ and $q\geq3$.
Thus $(C,A)$ satisfies ordinary property $(N_p)$ if and
only if $K_{i,2}(C,A)=0$ for every $0\leq i\leq p$.
The last assertion follows from~\eqref{eq:log-series-obstruction}
and Corollary~\ref{cor:weighted-duality-last-column}.
\end{proof}
\subsection{Comparison with the coordinate ring}
\label{subsec:log-coordinate-ring}

Theorem~\ref{thm:log-series-Np} concerns the weighted
syzygies of the section ring $R$, whereas the weighted
$(N_p)$-condition of Brown and Erman concerns the homogeneous
coordinate ring $T=S(W)/I_C$. To pass from one to the other,
we generalize the comparison argument in
\cite[proof of Theorem~1.5]{brown-erman-linear-syzygy}.

\begin{proposition}\label{prop:log-series-comparison}
Suppose that $\varphi_W$ is a closed immersion and $T=S(W)/I_C$ is
Cohen--Macaulay. Then the inclusion $T\hookrightarrow R$
induces isomorphisms
\[
\Tor_p^{S(W)}(T,\mathbf{k})_j
\xrightarrow{\ \sim\ }
\Tor_p^{S(W)}(R,\mathbf{k})_j
\qquad\text{for }j>\overline w^{\,p+1}.
\]
Moreover, both groups vanish in this range whenever $p<m$.
\end{proposition}

\begin{proof}
Put $S=S(W)$, $n=\dim W_1$ and $r=\dim W-1=n+m-1$.
For $M=T$ or $R$, write
\[
\omega_M:=\Ext^{r-1}_S\bigl(M,S(-\lambda(W))\bigr)
\]
for its graded canonical module. Since both $T$ and $R$
are Cohen--Macaulay of dimension two,
Lemma~\ref{lem:weighted-cm-duality} gives a natural isomorphism
\[
\Tor_p^S(M,\mathbf{k})_j^\vee
\simeq
\Tor_{r-1-p}^S(\omega_M,\mathbf{k})_{\lambda(W)-j}.
\]
Under this isomorphism, the dual of the map in the statement
is induced by the natural map $\omega_R\to\omega_T$.
Observe that $\lambda(W)-\overline w^{\,p+1}
=\underline w_{r-p}$. Thus, setting $i=r-1-p$,
it suffices to show that
\begin{equation}\label{eq:canonical-module-comparison}
\Tor_i^S(\omega_R,\mathbf{k})_j
\xrightarrow{\ \sim\ }
\Tor_i^S(\omega_T,\mathbf{k})_j
\qquad\text{for all }j<\underline w_{i+1},
\end{equation}
and that both groups vanish in this range when $i\geq n-1$.

We first compare the two canonical modules.
Since $\varphi_W$ is a closed immersion and $W_1\neq0$,
the cokernel of $T\hookrightarrow R$ has dimension at most
one. By local duality, we obtain an inclusion
$\omega_R\hookrightarrow\omega_T$.
Moreover, global generation of $A$ gives
\[
A^e\subseteq\widetilde{T(e)}\subseteq L^e
\qquad\text{for all }e\geq0.
\]
Since $A$ is nonspecial, we have
$H^1(C,\widetilde{T(e)})=H^1(C,L^e)=0$ for all $e>0$.
By the preceding vanishing and the identification
$\widetilde T\xrightarrow{\sim}\widetilde R\simeq\cO_C$,
graded local duality and Serre duality give
\begin{equation}\label{eq:canonical-module-initial}
(\omega_R)_{<0}=(\omega_T)_{<0}=0,\qquad
(\omega_R)_0\xrightarrow{\ \sim\ }
(\omega_T)_0\simeq H^0(C,\omega_C).
\end{equation}

In what follows, let $M$ denote either $\omega_R$ or
$\omega_T$. The group $\Tor_i^S(M,\mathbf{k})_j$
is the middle homology of the degree-$j$ Koszul complex
\[
\bigl(\wedge^{i+1}W\otimes M\bigr)_j
\xrightarrow{\partial_{i+1}}
\bigl(\wedge^iW\otimes M\bigr)_j
\xrightarrow{\partial_i}
\bigl(\wedge^{i-1}W\otimes M\bigr)_j.
\]
Since $j<\underline w_{i+1}$ and $M_{<0}=0$, the leftmost
term vanishes. Thus $\Tor_i^S(M,\mathbf{k})_j$ is identified
with the space of Koszul cycles $\ker\partial_i$.
We distinguish two cases.

\smallskip
\noindent
\textup{(i)} Suppose that $p\geq m$, or equivalently,
$i\leq n-2$. Since $j<\underline w_{i+1}=i+1$, the only
possible nonzero group occurs when $j=i$. In this case,
\[
\Tor_i^S(M,\mathbf{k})_i
\simeq
\ker\bigl[
\wedge^iW_1\otimes M_0
\longrightarrow
\wedge^{i-1}W_1\otimes M_1
\bigr].
\]
By~\eqref{eq:canonical-module-initial}, the inclusion
$\omega_R\hookrightarrow\omega_T$ is an isomorphism in
degree zero and injective in degree one. Hence the two
kernels coincide, proving~\eqref{eq:canonical-module-comparison}.

\smallskip
\noindent
\textup{(ii)} Suppose that $p<m$, or equivalently,
$i\geq n-1$. We claim that
\begin{equation}\label{eq:canonical-extremal-vanishing}
\ker\bigl[
\wedge^{n-1}W_1\otimes M_0
\longrightarrow
\wedge^{n-2}W_1\otimes M_1
\bigr]=0.
\end{equation}
By~\eqref{eq:canonical-module-initial}, it suffices to
consider $M=\omega_R$. Recall that
$(\omega_R)_e\simeq H^0(C,\omega_C\otimes L^e)$.
Since $W_1=H^0(C,A)$, the above differential factors through
$\wedge^{n-2}W_1\otimes H^0(C,\omega_C\otimes A)$.
Taking exterior powers of the evaluation sequence of $A$
and tensoring by $\omega_C$, we obtain
\[
0\longrightarrow
\wedge^{n-1}M_A\otimes\omega_C
\longrightarrow
\wedge^{n-1}W_1\otimes\omega_C
\longrightarrow
\wedge^{n-2}W_1\otimes\omega_C\otimes A.
\]
Taking global sections identifies the kernel
in~\eqref{eq:canonical-extremal-vanishing} with
\[
H^0\bigl(C,\wedge^{n-1}M_A\otimes\omega_C\bigr)
\simeq H^1(C,A)^\vee=0,
\]
where the last equality follows from the nonspeciality of $A$.

We now show that $\Tor_i^S(M,\mathbf{k})_j=0$ by adapting
the contraction argument in
\cite[proof of Lemma~5.4]{brown-erman-linear-syzygy}.
The case $i=n-1$ follows immediately from
\eqref{eq:canonical-extremal-vanishing}, since
$j<\underline w_n=n$. Suppose that $i\geq n$ and that
$0\neq\sigma\in(\wedge^iW\otimes M)_j$
is a Koszul cycle. Let $x\in W_1$ be a nonzerodivisor
on $M$ and extend $x$ to a homogeneous basis of $W$.
We claim that some term of $\sigma$ omits $x$.
Indeed, otherwise we may write $\sigma=x\wedge\tau$,
where no term of $\tau$ contains $x$. Then
\[
0=\partial\sigma=x\tau-x\wedge\partial\tau.
\]
Since the two terms belong to complementary direct summands
of $\wedge^{i-1}W\otimes M$, we have $x\tau=0$,
contradicting the regularity of $x$ on $M$.

It follows that some term of $\sigma$ contains at most
$n-1$ factors of weight one and hence at least $i-n+1$
factors of higher weight. Choose a monomial contraction
$f\in\wedge^{i-n+1}V^\vee$ such that $f\sigma\neq0$.
Since the Koszul differential commutes with contraction
up to sign, $f\sigma$ is again a Koszul cycle.
Let $b$ denote the sum of the contracted weights.
We have $b\geq\underline w_{i+1}-n$, and hence $j-b<n$.
On the other hand, since $M_{<0}=0$ and
$0\neq f\sigma\in(\wedge^{n-1}W\otimes M)_{j-b}$,
we necessarily have $j-b=n-1$. Thus $f\sigma$ is
a nonzero Koszul cycle in
$\wedge^{n-1}W_1\otimes M_0$,
contradicting~\eqref{eq:canonical-extremal-vanishing}.
Hence both groups in
\eqref{eq:canonical-module-comparison} vanish.
The assertion follows from Lemma~\ref{lem:weighted-cm-duality}.
\end{proof}

As an immediate consequence of
Theorem~\ref{thm:log-series-Np} and
Proposition~\ref{prop:log-series-comparison}, we obtain
the following criterion for weighted $(N_p)$
of an embedded curve.

\begin{corollary}\label{cor:log-coordinate-Np}
Suppose that $\deg A>0$, $\varphi_W$ is a closed immersion
and $T$ is Cohen--Macaulay. Then for every $p\geq0$, we have
\[
(C,A)\text{ satisfies ordinary property }(N_p)
\quad\Longleftrightarrow\quad
C\subseteq\PP(W)\text{ satisfies weighted }(N_{p+m}).
\]
\end{corollary}

\begin{proof}
Since $T$ is Cohen--Macaulay of dimension two,
$\varphi_W$ is normally generated by
Remark~\ref{rem:normal-generation-comparison}.
The assertion follows from Theorem~\ref{thm:log-series-Np}
and Proposition~\ref{prop:log-series-comparison}.
\end{proof}

We return to the log complete series of type $(D,d)$
considered by Brown and Erman. If $\deg A\geq2g+1$, then
$\varphi_W$ is a closed immersion and $T$ is Cohen--Macaulay
by~\cite[Theorem~1.4]{brown-erman-linear-syzygy}.
Since $m=d\deg D$, Corollary~\ref{cor:log-coordinate-Np}
together with Green's $(2g+1+p)$ theorem~\cite{green-koszul}
recovers~\cite[Theorem~1.5]{brown-erman-linear-syzygy}.

Moreover, suppose that $g\geq2$ and $\deg A=2g+p$ for
some $p\geq1$. By Corollary~\ref{cor:log-coordinate-Np}
and~\cite[Theorem~2]{green-lazarsfeld-boundary}, the
embedding $C\subseteq\PP(W)$ fails weighted
$(N_{p+d\deg D})$ if and only if $C$ is hyperelliptic
or $|A|$ admits a $(p+2)$-secant $p$-plane.

\subsection{A periodicity criterion for Cohen--Macaulayness}
\label{subsec:log-periodicity-cm}

To apply Corollary~\ref{cor:log-coordinate-Np}, it remains
to determine when $T$ is Cohen--Macaulay.
For a log complete series of type $(D,d)$
as in~\cite[Setup~1.3]{brown-erman-linear-syzygy},
Brown and Erman~\cite[Proposition~6.3(2)]{brown-erman-linear-syzygy}
showed that $\dim Q_n=\dim Q_{n+d}$ for every $n\geq0$.
We show that for a nonspecial log linear series inducing
a closed immersion, the sequence $\{\dim Q_n\}_{n\geq0}$
is always eventually periodic. Moreover, the periodicity
holds starting in degree zero if and only if $T$ is
Cohen--Macaulay.

Suppose throughout this subsection that $\varphi_W$ is a
closed immersion. Recall from Section~\ref{sec:finite-cover-comparison}
that $e_P$ is the greatest common divisor of the weights of
the coordinates nonvanishing at $P$. Since $D$ is the fixed
divisor of $W_1$, we have $e_P=1$ for every
$P\notin\operatorname{Supp}(D)$. Put
\[
\delta:=\operatorname{lcm}\{e_P:P\in\operatorname{Supp}(D)\},
\qquad
M:=\max\{j:W_j\neq0\}.
\]

\begin{theorem}\label{cor:log-cm-hilbert}
The sequence $\{\dim Q_n\}_{n\geq0}$ is eventually
periodic with minimal period $\delta$. Moreover, the
following are equivalent.
\begin{enumerate}[\normalfont(i)]
\item\label{itm:log-cm-ring}
$T$ is Cohen--Macaulay.
\item\label{itm:log-cm-periodicity}
The sequence $\{\dim Q_n\}_{n\geq0}$ is periodic.
\item\label{itm:log-cm-dimension}
$\dim Q_\ell=\dim Q_{\ell+\delta}$ for every
$0\leq\ell\leq M$.
\end{enumerate}
\end{theorem}

\begin{proof}
We first show that whenever $d>0$ and $Q_d=0$, we have
\begin{equation}\label{eq:log-cm-inequality}
\dim Q_\ell\geq\dim Q_{\ell+d}
\qquad\text{for every }\ell\geq0,
\end{equation}
with equality for every $\ell\geq0$ if and only if
$T$ is Cohen--Macaulay.

Since $\dim Q_1=\deg D>0$, we have $d\geq2$.
Moreover, since $A$ is globally generated and nonspecial,
$L$ is globally generated. Choose $z\in T_d=R_d$
nonvanishing on $D$ and put $Z:=V(z)$ and $B:=T/(z)$.
Then a general $x\in W_1$ together with $z$ gives a
weighted pencil of weights $(1,d)$.

By Riemann--Roch, for every $\ell\geq1$, we have
\begin{equation}\label{eq:log-cm-hilbert}
\dim B_{d+\ell}
=\dim T_{d+\ell}-\dim T_\ell
=d\deg L+\dim Q_\ell-\dim Q_{d+\ell}.
\end{equation}
Since $H^1(C,L^d\otimes A^{-1})=H^1(C,A^{d-1}(dD))=0$,
the base-point-free pencil trick gives
\[
W_1T_d=W_1R_d=H^0(C,L^d\otimes A).
\]
If $A\simeq\cO_C$, the equality is immediate.
Since $H^1(C,A)=0$ and $Z\cap D=\varnothing$,
$W_1T_d$ restricts surjectively onto $H^0(Z,L^{d+1}|_Z)$.
Multiplying by $x^{\ell-1}$, we obtain surjections
\[
x^{\ell-1}W_1B_d\longrightarrow H^0(Z,L^{d+\ell}|_Z)
\qquad\text{for every }\ell\geq1.
\]
Thus $\dim B_{d+\ell}\geq d\deg L$, giving
\eqref{eq:log-cm-inequality} by~\eqref{eq:log-cm-hilbert},
with equality for $\ell=0$ by assumption.
Moreover, since $B_d=R_d/\mathbf{k}z$ restricts injectively
to $Z$, Corollary~\ref{cor:wp-division} gives
\[
T\text{ is Cohen--Macaulay}
\quad\Longleftrightarrow\quad
\dim Q_\ell=\dim Q_{\ell+d}
\quad\text{for every }\ell\geq0.
\]
This proves the claim.

By Proposition~\ref{prop:finite-cover-degrees}, there exists
an integer $N>0$ such that for every $n\geq N$,
\[
Q_n=0\quad\Longleftrightarrow\quad\delta\mid n.
\]
Let $d\geq N$ be any multiple of $\delta$. Since $Q_d=0$,
by~\eqref{eq:log-cm-inequality}, for each $0\leq\ell<d$
we have
\[
\dim Q_\ell\geq\dim Q_{\ell+d}
\geq\dim Q_{\ell+2d}\geq\cdots.
\]
Each of these $d$ sequences of nonnegative integers
eventually stabilizes. Thus $\dim Q_n=\dim Q_{n+d}$
for $n\gg0$. Applying the same argument to $d+\delta$,
we obtain
\[
\dim Q_n=\dim Q_{n+d+\delta}=\dim Q_{n+\delta}
\qquad\text{for }n\gg0.
\]
On the other hand, since $Q_n=0$ precisely at the multiples
of $\delta$ for $n\geq N$, every eventual period is divisible
by $\delta$. This proves the first assertion.

The preceding claim also proves
\textup{(i)}$\Rightarrow$\textup{(ii)}.
Since every eventual period of a periodic sequence is a
period, \textup{(ii)} implies \textup{(iii)}.

Conversely, suppose that \textup{(iii)} holds.
Since $Q_\delta=Q_0=0$, we may take $d=\delta$ in the
above argument. By~\eqref{eq:log-cm-hilbert}, we have
$\dim B_{d+\ell}=d\deg L$ for $1\leq\ell\leq M$.
Thus the above surjections give
\[
B_{d+\ell}=x^{\ell-1}W_1B_d
\qquad\text{for }1\leq\ell\leq M.
\]
In particular, $B/(W_1)$ vanishes in $M$ consecutive
degrees $d+1,\ldots,d+M$. Since it is generated in weights
at most $M$, it vanishes in every degree greater than $d$.
Hence $B_{d+\ell}=W_1B_{d+\ell-1}$ for every $\ell\geq1$.
Since $M\geq2$ and $B_{d+2}=xB_{d+1}$, we obtain
\[
B_{d+\ell}=W_1^{\ell-2}B_{d+2}
=xB_{d+\ell-1}
\qquad\text{for every }\ell\geq2.
\]
Thus $d\deg L\leq\dim B_{d+\ell}\leq\dim B_{d+1}=d\deg L$
for every $\ell\geq1$. The assertion follows from
\eqref{eq:log-cm-hilbert} and the preceding claim.
\end{proof}

In particular, if $\delta=1$, then $T$ cannot be
Cohen--Macaulay since $Q_0=0$ and $\dim Q_1=\deg D>0$.
This explains why adjoining $t^6$ in
Example~\ref{ex:wp-one-section} destroys Cohen--Macaulayness,
as $e_P$ drops from $2$ to $\gcd(2,3)=1$ at $P=[0:1]$.

We conclude this section with a family of log linear series
with arbitrarily many distinct higher weights to which
Theorem~\ref{cor:log-cm-hilbert} and
Corollary~\ref{cor:log-coordinate-Np} apply.

\begin{example}\label{ex:log-series-multiple-weights}
Let $P\in C$ and let $A$ be a nonspecial, normally
generated, very ample line bundle on $C$. Put $L=A(P)$
and fix an integer $d\geq3$. Consider the log linear series
$W=\bigoplus_{j=1}^d W_j$ of type $P$, where
$W_1=H^0(C,A)$ and $W_j$ are chosen such that
\[
H^0(C,L^j(-2P))\oplus W_j=
\begin{cases}
H^0(C,L^j(-P)),&2\leq j<d,\\
H^0(C,L^d),&j=d.
\end{cases}
\]
By Riemann--Roch, $\dim W_j=1$ for $2\leq j<d$
and $\dim W_d=2$.

Since $A$ is normally generated, $W_1^2=H^0(C,L^2(-2P))$.
For $n\geq3$, the base-point-free pencil trick gives
\[
W_1H^0(C,L^{n-1}(-P))=H^0(C,L^n(-2P))
\]
since $H^1(C,L^{n-2})=0$. Thus by induction and the
choice of $W_j$, we have
\[
T_n=H^0(C,L^n(-P))\quad\text{for }1\leq n<d,
\qquad T_d=R_d.
\]
In particular, $\varphi_W$ is a closed immersion and
$\delta=M=d$.

Since $Q_d=0$, by~\eqref{eq:log-cm-inequality}, we have
$\dim Q_{\ell+d}\leq\dim Q_\ell$ for every $\ell\geq0$.
For $1\leq\ell<d$, every monomial of weight $\ell+d$
vanishes at $P$, so
\[
1\leq\dim Q_{\ell+d}\leq\dim Q_\ell=1.
\]
Since $Q_0=Q_d=Q_{2d}=0$, it follows from
Theorem~\ref{cor:log-cm-hilbert}~\textup{(\ref{itm:log-cm-dimension})}
that $T$ is Cohen--Macaulay.

Finally, since $m=\sum_{j=2}^d\dim W_j=d$,
Corollary~\ref{cor:log-coordinate-Np} gives
\[
(C,A)\text{ satisfies ordinary property }(N_p)
\quad\Longleftrightarrow\quad
C\subseteq\PP(W)\text{ satisfies weighted }(N_{p+d}).
\]
Thus the shift in the index of $(N_p)$ is the same as
for a log complete series of type $(P,d)$, although the
higher weights are now $2,\ldots,d-1,d,d$.
\end{example}

\section{Extremal syzygies and weighted pencils}
\label{sec:sharp-weighted-pencil}

Throughout this section, let $C$ be a smooth projective curve of
genus $g\geq1$ over an algebraically closed field $\mathbf{k}$
and let $L$ be an ample line bundle on $C$. We return to the case
when $W$ is a minimal weighted generating series of $(C,L)$.
Suppose that $W$ contains a weighted pencil
$U=\langle x\rangle\oplus\langle z\rangle$ of weights $(a,b)$.
Write
\begin{equation*}
W=U\oplus V,\qquad V=\bigoplus_{\ell=1}^s\langle y_\ell\rangle,
\qquad \deg y_\ell=v_\ell,\qquad v_1\leq\cdots\leq v_s.
\tag{$\star$}\label{eq:pencil-decomposition}
\end{equation*}
As in Corollary~\ref{cor:wp-section-ring}, put $R:=R(C,L)$,
$A_R:=R/(x,z)$ and
\[
\tau:=\max\{n\in\bbZ:H^1(C,L^n)\neq0\},\qquad D:=a+b+\tau.
\]

For $L=\cO_C(dP)$, Banks, Cobb and Sayrafi bound the weights
of the minimal generators of $R$ and the support of its graded
Betti numbers in~\cite[Theorems~A and~B]{banks-cobb-sayrafi}.
Using the weighted base-point-free pencil trick in
Section~\ref{sec:wp-cm}, we generalize these bounds to a
weighted pencil as in~\eqref{eq:pencil-decomposition} and
study their sharpness. When $W_D\neq0$, we give a geometric
description of the extremal Koszul cohomology groups in terms
of a linear subsystem of $|\omega_C\otimes L^{-\tau}|$ and
determine the precise range of weighted property $(N_p)$.
We conclude with applications to nonspecial line bundles
and pointed curves.

\subsection{Betti support and weighted property
\texorpdfstring{$(N_p)$}{(Np)}}
\label{subsec:pencil-betti-support}
\label{subsec:extremal-weight-Np}

We use the Artinian reduction of~
\cite[Proposition~3.8 and proof of Theorem~B]{banks-cobb-sayrafi}.
Since $W$ minimally generates $R$, by
\eqref{eq:minimal-generators-quotient} we have
\begin{equation}\label{eq:pencil-minimal-generators}
V\simeq W/U\simeq Q(A_R)=(A_R)_+/(A_R)_+^2.
\end{equation}
Moreover, $x,z$ form a regular sequence on $R$ by
Corollary~\ref{cor:wp-section-ring}.
Lemma~\ref{lem:weighted-regular-reduction} and
Theorem~\ref{thm:weighted-syzygy} give
\begin{equation}\label{eq:pencil-reduction}
K_{p,q}(C,L;W)\simeq\Tor_p^{S(W)}(R,\mathbf{k})_{p+q}
\simeq\Tor_p^{S(V)}(A_R,\mathbf{k})_{p+q}.
\end{equation}

We first bound the weights and the dimension of $W$.

\begin{proposition}\label{prop:pencil-generator-bounds}
The weights of $W$ are at most $D$ and
$3\leq\dim W\leq ab\deg L+1$. Moreover, equality holds in the
upper bound on $\dim W$ if and only if $(A_R)_+^2=0$.
\end{proposition}

\begin{proof}
Since $g\geq1$, we have $\tau\geq0$ and hence $D>a,b$.
By Corollary~\ref{cor:wp-section-ring}, $(A_R)_m=0$ for
$m>D$ and $(A_R)_D\simeq H^1(C,L^\tau)\neq0$. Since $V$
minimally generates $A_R$ by~\eqref{eq:pencil-minimal-generators},
it follows that $V\neq0$ and $v_s\leq D$.
Finally, $\dim_{\mathbf{k}}A_R=ab\deg L$ gives
\[
\dim W=2+\dim V
=ab\deg L+1-\dim_{\mathbf{k}}(A_R)_+^2.\qedhere
\]
\end{proof}

The following example shows that the sharpness of both upper
bounds depends on the choice of the weighted pencil.

\begin{example}\label{ex:elliptic-generator-bounds}
Let $C$ be an elliptic curve and $L=\cO_C(P)$ for some
$P\in C$. Then $\tau=0$ and the minimal generator weights of
$R(C,L)$ are $(1,2,3)$. Write $W=\langle x,y,z\rangle$,
where $\deg x=1$, $\deg y=2$ and $\deg z=3$. Since $x$
vanishes only at $P$ and neither $y$ nor $z$ vanishes at
$P$, both $\langle x,y\rangle$ and $\langle x,z\rangle$
are weighted pencils. Taking $U=\langle x,y\rangle$, we have $D=3$ and
$A_R\simeq\mathbf{k}[z]/(z^2)$. Thus both upper bounds in
Proposition~\ref{prop:pencil-generator-bounds} are sharp.
On the other hand, taking $U=\langle x,z\rangle$, we have
$D=4$ and $A_R\simeq\mathbf{k}[y]/(y^3)$, so neither upper
bound is sharp. Observe that although $D$ depends on the
choice of the weighted pencil, the largest shift in the
last column is $v_1+D=3+3=2+4=6$ in both cases, in
accordance with Corollary~\ref{cor:weighted-duality-last-column}.
\end{example}

We next bound the support of the graded Betti table of $R$
over $S(W)$. For $I\subseteq\{1,\ldots,s\}$, put
$v_I:=\sum_{\ell\in I}v_\ell$. Denote by $\underline v_p$
and $\overline v^p$ the sums of the $p$ smallest and the
$p$ largest weights of $V$, respectively.

\begin{theorem}\label{thm:sharp-pencil-support}
With the above notation, for $p\geq1$, we have
\[
K_{p,q}(C,L;W)\neq0\quad\Longrightarrow\quad
1\leq p\leq s,\qquad
\underline v_p+v_1\leq p+q\leq\overline v^p+D.
\]
Moreover, the upper bound is attained for $p=s$. More
precisely,
\[
K_{s,\sum_\ell v_\ell+D-s}(C,L;W)
\simeq H^1(C,L^\tau)\neq0.
\]
The lower bound is attained for every $1\leq p\leq s$ if
and only if it is attained for $p=s$, or equivalently, if
\[
K_{0,a+b-v_1}(C,\omega_C,L;W)\neq0.
\]
\end{theorem}

\begin{proof}
By~\eqref{eq:pencil-reduction}, the $p$-th term of the Koszul
complex computing $K_{p,q}(C,L;W)$ over $S(V)$ is
\begin{equation}\label{eq:pencil-koszul-term}
\big(\wedge^p V\otimes A_R\big)_{p+q}
=\bigoplus_{|I|=p}(A_R)_{p+q-v_I}.
\end{equation}
Since $(A_R)_m=0$ for $m>D$, this term vanishes for $p>s$
or $p+q>\overline v^p+D$.

Suppose that $p+q<\underline v_p+v_1$. Then $p+q-v_I<v_1$
for every $I$ of cardinality $p$. Since $V$ generates $A_R$,
the only possible nonzero summands
in~\eqref{eq:pencil-koszul-term} are copies of $\mathbf{k}$.
Thus the Koszul differential is the weight-$(p+q)$ component
of the composition
\[
\wedge^p V\xrightarrow{\delta}\wedge^{p-1}V\otimes V
\longrightarrow\wedge^{p-1}V\otimes A_R.
\]
The first map is injective by exactness of the Koszul complex
of $S(V)$. The second map is injective by
\eqref{eq:pencil-minimal-generators}. Hence
$K_{p,q}(C,L;W)=0$.

Since $r(W)=s+1$ and $\lambda(W)+\tau=\sum_\ell v_\ell+D$,
Corollary~\ref{cor:weighted-duality-last-column} gives
\[
K_{s,\sum_\ell v_\ell+D-s}(C,L;W)
\simeq H^1(C,L^\tau)\neq0.
\]

Suppose now that the lower bound is attained for $p=s$.
By~\eqref{eq:pencil-reduction}, there is a nonzero cycle
\[
(y_1\wedge\cdots\wedge y_s)\otimes f,
\qquad f\in(A_R)_{v_1}.
\]
Thus $y_if=0$ for every $i$. Since
$V_{v_1}\simeq(A_R)_{v_1}$, we may choose $y_1=f$.
As in~\cite[Corollary~4.3]{banks-cobb-sayrafi},
for every $1\leq p\leq s$ the cycle
\[
(y_1\wedge\cdots\wedge y_p)\otimes y_1
\]
represents a nonzero class. Indeed, the coefficient of
$y_1\wedge\cdots\wedge y_p$ in any boundary belongs to
$(y_{p+1},\ldots,y_s)$, which does not contain $y_1$
by~\eqref{eq:pencil-minimal-generators}.

Finally, since $\lambda(W)=a+b+\underline v_s$, weighted
duality~\eqref{eq:weighted-duality} gives
\[
K_{s,\underline v_s+v_1-s}(C,L;W)^\vee
\simeq K_{0,a+b-v_1}(C,\omega_C,L;W).\qedhere
\]
\end{proof}

Suppose now that the upper bound on the weights of the
minimal generators in Proposition~\ref{prop:pencil-generator-bounds}
is attained, i.e., $W_D\neq0$. Since $D>a,b$, we have
$W_D=V_D$ and hence by~\eqref{eq:pencil-minimal-generators},
\begin{equation}\label{eq:pencil-top-quotient}
W_D\simeq\frac{R_D}{(R_+^2)_D}
\simeq\frac{(A_R)_D}{\big((A_R)_+^2\big)_D}.
\end{equation}
By Corollary~\ref{cor:wp-section-ring} and Serre duality,
the pencil $U$ therefore gives a linear subsystem
\[
\PP(W_D)\subseteq
\PP((A_R)_D)
\simeq|\omega_C\otimes L^{-\tau}|.
\]
Here we place both $W_D$ and $(A_R)_D$ in degree one, so
$H^0(\PP(W_D),\cO_{\PP(W_D)}(1))=W_D$. We describe the extremal
Koszul cohomology groups in the first few columns.

\begin{theorem}\label{thm:sharp-weighted-pencil-Np}
Suppose that $\gamma:=\dim W_D>0$. Then the upper bound in
Theorem~\ref{thm:sharp-pencil-support} is attained for every
$1\leq p\leq s$. Moreover, for $1\leq p\leq\gamma$, we have
\[
K_{p,(p+1)D-p}(C,L;W)\simeq
H^0\big(\PP(W_D),\Omega^{p-1}_{\PP(W_D)}(p+1)\big).
\]
In particular,
$\beta_{p,(p+1)D}(R(C,L);W)=p\binom{\gamma+1}{p+1}$.
Finally,
\[
(C,L,W)\text{ satisfies weighted property }(N_p)
\quad\Longleftrightarrow\quad 0\leq p\leq\gamma-1.
\]
\end{theorem}

\begin{proof}
Since $v_s=D$, we have $y_i y_s=0$ in $A_R$ for every $i$.
As in the proof of Theorem~\ref{thm:sharp-pencil-support},
the cycle
\[
(y_{s-p+1}\wedge\cdots\wedge y_s)\otimes y_s
\]
represents a nonzero class of weight $\overline v^p+D$.

For $1\leq p\leq\gamma$, the upper bound in
Theorem~\ref{thm:sharp-pencil-support} is
$\overline v^p+D=(p+1)D$. Put $q=(p+1)D-p$.
For every $I$ with $|I|=p$, we have $p+q-v_I\geq D$,
with equality if and only if $v_\ell=D$ for every
$\ell\in I$. Since $(A_R)_m=0$ for $m>D$, the relevant
part of the Koszul complex in~\eqref{eq:pencil-reduction}
becomes
\[
\big(\wedge^{p+1}V\otimes A_R\big)_{p+q}
\xrightarrow{\delta}
\wedge^p W_D\otimes(A_R)_D
\longrightarrow0.
\]

For $\eta\in\wedge^p W_D$, $y\in V_m$ with $m<D$ and
$f\in(A_R)_{D-m}$, we have
\[
\delta\big((y\wedge\eta)\otimes f\big)
=\eta\otimes yf,
\]
since $W_D\cdot(A_R)_{D-m}=0$. As $V$ generates $A_R$,
the images of these summands span
\[
\wedge^p W_D\otimes
\sum_{0<m<D}V_m(A_R)_{D-m}
=
\wedge^p W_D\otimes\big((A_R)_+^2\big)_D.
\]
Every summand with at least two exterior factors of weight
less than $D$ maps to zero. The only remaining summand
contributing to the image of $\delta$ is
$\wedge^{p+1}W_D$. Thus, by~\eqref{eq:pencil-top-quotient},
we obtain an exact sequence
\begin{equation}\label{eq:ef-boundary-sequence}
0\longrightarrow\wedge^{p+1}W_D
\xrightarrow{\delta}\wedge^p W_D\otimes W_D
\longrightarrow K_{p,q}(C,L;W)\longrightarrow0,
\end{equation}
where $\delta$ is the usual Koszul differential.

As in the proof of Theorem~\ref{thm:hyp-sharp}, taking
global sections in~\eqref{eq:gp-exterior-euler} with $W_d$
replaced by $W_D$ and comparing with~\eqref{eq:ef-boundary-sequence}
gives
\[
K_{p,q}(C,L;W)
\simeq H^0(\PP(W_D),\Omega^{p-1}_{\PP(W_D)}(p+1)).
\]
In particular,
\[
\beta_{p,p+q}
=\gamma\binom{\gamma}{p}-\binom{\gamma}{p+1}
=p\binom{\gamma+1}{p+1}.
\]

Finally, for $1\leq p\leq\gamma-1$, we have
$\overline w^{p+1}=(p+1)D$. By
Theorem~\ref{thm:sharp-pencil-support}, $(C,L,W)$ satisfies
weighted property $(N_p)$ in this range. On the other hand,
$\beta_{\gamma,(\gamma+1)D}=\gamma>0$ and
$\overline w^{\gamma+1}<(\gamma+1)D$. Hence weighted
property $(N_\gamma)$ fails.
\end{proof}

As in the pointed case considered in
\cite[Proposition~4.2(b) and Corollary~4.3]{banks-cobb-sayrafi},
both bounds in Theorem~\ref{thm:sharp-pencil-support} are
attained in every column whenever $(A_R)_+^2=0$. Indeed,
in this case $V\simeq(A_R)_+$ and $v_s=D$, while
$(y_1\wedge\cdots\wedge y_s)\otimes y_1$ is a nonzero cycle
in the last column. This applies in particular when $2v_1>D$.

\begin{corollary}\label{cor:weighted-pencil-pure}
Suppose that $W_D\neq0$. Then the minimal free resolution
of $R$ over $S(W)$ is pure if and only if
$v_1=\cdots=v_s=D$. In this case, the only nonzero Betti
numbers are $\beta_{0,0}=1$ and
$\beta_{p,(p+1)D}=p\binom{s+1}{p+1}$ for $1\leq p\leq s$.
\end{corollary}

\begin{proof}
If $v_1=\cdots=v_s=D$, the two bounds in
Theorem~\ref{thm:sharp-pencil-support} coincide.
The assertion follows from
Theorem~\ref{thm:sharp-weighted-pencil-Np} with $\gamma=s$.

Conversely, suppose that $v_1<D=v_s$ and put
$I=\ker(S(V)\to A_R)$. Since $(A_R)_m=0$ for $m>D$,
both $y_1y_s$ and $y_s^2$ belong to $I$. By minimality,
$I\subseteq S(V)_+^2$, so $S(V)_+I\subseteq S(V)_+^3$.
Thus both monomials give nonzero classes in $I/S(V)_+I$.
By~\eqref{eq:pencil-reduction}, we have
$\beta_{1,v_1+D}\neq0$ and $\beta_{1,2D}\neq0$.
Hence the resolution is not pure.
\end{proof}

\subsection{Nonspecial line bundles and pointed curves}
\label{subsec:nonspecial-pointed-curves}

We first consider a nonspecial base-point-free line bundle $L$.
Taking a base-point-free pencil $U\subseteq H^0(C,L)$, we have
$a=b=1$, $\tau=0$ and $D=2$. In this case, the number of
generators of weight two is determined by the quadrics
containing the image of $C$ under $|L|$.

\begin{corollary}\label{cor:nonspecial-weighted-Np}
Suppose that $L$ is nonspecial and base-point-free. Put
$r=h^0(C,L)-1=\deg L-g$ and $Y=\varphi_L(C)\subseteq\PP^r$.
Then $W=W_1\oplus W_2$, where $W_1=H^0(C,L)$, and
\[
\gamma:=\dim W_2
=\dim K_{0,2}(C,L)
=g-\binom r2+h^0(\PP^r,\mathcal I_Y(2)).
\]
In particular, $g-\binom r2\leq\gamma\leq g$. For a pencil
of weights $(1,1)$, the following are equivalent.
\begin{enumerate}[\normalfont(i)]
\item $\gamma=g$.
\item The lower bound in Theorem~\ref{thm:sharp-pencil-support}
is attained in every column.
\item $Y$ is a rational normal curve.
\end{enumerate}
In this case both bounds are attained in every column.

Suppose that $\gamma>0$. Then $(C,L,W)$ satisfies weighted
property $(N_p)$ if and only if $0\leq p\leq\gamma-1$.
Moreover, $\beta_{p,2p+2}=p\binom{\gamma+1}{p+1}$ for
$1\leq p\leq\gamma$, and the minimal free resolution of $R$
over $S(W)$ is pure if and only if $\deg L=g+1$.
\end{corollary}
\begin{proof}
Since $D=2$, Proposition~\ref{prop:pencil-generator-bounds}
gives $W=W_1\oplus W_2$ and $\dim W\leq\deg L+1$.
Thus $\gamma\leq g$, and by minimality and Riemann--Roch,
\[
\gamma=\dim K_{0,2}(C,L)
=h^0(C,L^2)-\binom{r+2}{2}
+h^0(\PP^r,\mathcal I_Y(2))
=g-\binom r2+h^0(\PP^r,\mathcal I_Y(2)).
\]

If $\gamma=g$, then $\dim W=\deg L+1$, so
$(A_R)_+^2=0$ by Proposition~\ref{prop:pencil-generator-bounds}.
Thus both bounds are attained in every column, proving
\textup{(i)}$\Rightarrow$\textup{(ii)}.

For \textup{(ii)}$\Rightarrow$\textup{(iii)}, may assume
$r\geq2$, otherwise $Y=\PP^1$. As $\dim V_1=r-1$,
taking $p=r-1$ gives
\[
0\neq K_{r-1,1}(C,L;W)
\simeq K_{r-1,1}(C,L)
\simeq\Tor_{r-1}^{S(W_1)}(\mathbf{k}[Y],\mathbf{k})_r.
\]
The first isomorphism follows from
Remark~\ref{rem:ordinary-weighted-comparison} if $W_2\neq0$
and is immediate otherwise. The second follows since
$\mathbf{k}[Y]$ and $R$ agree in degrees zero and one and
$\mathbf{k}[Y]_2\hookrightarrow R_2$. Since $Y$ is
nondegenerate of codimension $r-1$, Green's $K_{p,1}$-theorem~\cite[Theorem~(3.c.1)]{green-koszul}
implies that the last group vanishes unless $\deg Y=r$.
Thus $Y$ is a curve of minimal degree, hence a rational
normal curve.

Conversely, if $Y$ is a rational normal curve, then
$h^0(\PP^r,\mathcal I_Y(2))=\binom r2$, proving
\textup{(iii)}$\Rightarrow$\textup{(i)}.

Suppose now that $\gamma>0$. The assertions on weighted
property $(N_p)$ and $\beta_{p,2p+2}$ follow from
Theorem~\ref{thm:sharp-weighted-pencil-Np} with $D=2$.
By Corollary~\ref{cor:weighted-pencil-pure}, the resolution
is pure if and only if $V=V_2$, i.e., $r=1$, or equivalently,
$\deg L=g+1$.
\end{proof}
\begin{remark}
The implication \textup{(iii)}$\Rightarrow$\textup{(ii)} in
Corollary~\ref{cor:nonspecial-weighted-Np} may fail for
special line bundles. Let $C$ be a hyperelliptic curve of
genus $g\geq3$ with hyperelliptic pencil $A$. Both
$|\omega_C|$ and $|A^g|$ map $C$ onto rational normal curves. For $L=\omega_C=A^{g-1}$, we have $v_1=1$ for a pencil
of weights $(1,1)$ and
\[
K_{0,1}(C,\omega_C,L;W)
\simeq K_{0,2}(C,L;W)=0
\]
by normal generation of $W$. Thus the lower bound in
Theorem~\ref{thm:sharp-pencil-support} is not attained in
the last column. On the other hand, $A^g$ is nonspecial,
so both bounds are attained in every column by
Corollary~\ref{cor:nonspecial-weighted-Np}.
\end{remark}

We next consider line bundles of the form $L=\cO_C(dP)$
and recover the bounds of Banks, Cobb and Sayrafi
\cite{banks-cobb-sayrafi}. Let $P\in C$ and denote by
$F(P)$ the largest gap of the Weierstrass semigroup $H(P)$.

\begin{proposition}\label{prop:pointed-minimal-pencil}
Let $L=\cO_C(dP)$, $d\geq1$, and put
$q_d=\min\{q\geq1:qd\in H(P)\}$. Then there exists a minimal
weighted generating series of $(C,L)$ containing a weighted
pencil of weights $(1,q_d)$. For this pencil, $a+b$ is
minimal and $D=q_d+\lceil F(P)/d\rceil$.
\end{proposition}

\begin{proof}
As in~\cite[Proposition~3.8]{banks-cobb-sayrafi}, take $x=1$
and let $z$ be a function with pole divisor $q_d\,dP$.
As a section of $L$, $x$ vanishes along $dP$, whereas
$z$ does not vanish at $P$ as a section of $L^{q_d}$.
Since every section of positive weight less than $q_d$
vanishes at $P$, the sum $1+q_d$ is minimal and
$z\notin(R_+^2)_{q_d}$. If $q_d=1$, then $x,z$ are linearly
independent. Thus their images in $Q(R)$ extend to a
homogeneous basis. By Riemann--Roch, $h^1(C,L^n)$ counts the gaps greater
than $nd$ for $n\geq0$. Thus $\tau=\lceil F(P)/d\rceil-1$
and $D=q_d+\lceil F(P)/d\rceil$.
\end{proof}

Applying Proposition~\ref{prop:pencil-generator-bounds} and
Theorem~\ref{thm:sharp-pencil-support} to this pencil recovers
the bounds in~\cite[Theorems~A and~B]{banks-cobb-sayrafi}. If $d>F(P)$, then $L$ is nonspecial and base-point-free.
By Corollary~\ref{cor:nonspecial-weighted-Np}, we have
$\gamma\geq g-\binom{d-g}{2}$. Thus $(C,L,W)$ satisfies
weighted property $(N_p)$ for $0\leq p\leq g-1-\binom{d-g}{2}$,
recovering~\cite[Theorem~C(b)]{banks-cobb-sayrafi}.
Finally, if $P$ is ordinary and $d=g+1$, then
Corollary~\ref{cor:nonspecial-weighted-Np} gives the pure
resolution in~\cite[Corollary~4.4]{banks-cobb-sayrafi}.


\begin{thebibliography}{Park26}

\bibitem[AH11]{abramovich-hassett}
Dan Abramovich and Brendan Hassett,
\textit{Stable varieties with a twist},
in \textit{Classification of Algebraic Varieties},
EMS Ser. Congr. Rep., European Mathematical Society,
Z\"urich, 2011, pp.~1--38.
\url{https://doi.org/10.4171/007-1/1}.


\bibitem[BCS26]{banks-cobb-sayrafi}
Maya Banks, John Cobb, and Mahrud Sayrafi,
\textit{Weighted syzygies of pointed curves},
arXiv:2609.00312v1 (2026).
\url{https://arxiv.org/abs/2609.00312}.

\bibitem[BR26]{banks-ramkumar-minimal}
Maya Banks and Ritvik Ramkumar,
\textit{Varieties of minimal degree in weighted projective space},
arXiv:2604.17735 (2026).
\url{https://arxiv.org/abs/2604.17735}.

\bibitem[BL25]{bangere-lacini-adjoint}
Purnaprajna Bangere and Justin Lacini,
\textit{Syzygies of adjoint linear series on projective varieties},
Duke Math. J. \textbf{174} (2025), no.~3, 473--499.
\url{https://doi.org/10.1215/00127094-2024-0035}.


Christine Berkesch, Daniel Erman, and Gregory G. Smith,


\bibitem[BE24a]{brown-erman-strands}
Michael K. Brown and Daniel Erman,
\textit{Linear strands of multigraded free resolutions},
Math. Ann. \textbf{390} (2024), no.~2, 2707--2725.
\url{https://doi.org/10.1007/s00208-024-02803-1}.

\bibitem[BE24b]{brown-erman-positivity}
Michael K. Brown and Daniel Erman,
\textit{Positivity and nonstandard graded Betti numbers},
Bull. Lond. Math. Soc. \textbf{56} (2024), no.~1, 111--123.
\url{https://doi.org/10.1112/blms.12917}.

\bibitem[BE25]{brown-erman-linear-syzygy}
Michael K. Brown and Daniel Erman,
\textit{Linear syzygies of curves in weighted projective space},
Compos. Math. \textbf{161} (2025), no.~4, 916--944.



\bibitem[Cas93]{castelnuovo-multiples}
Guido Castelnuovo,
\textit{Sui multipli di una serie lineare di gruppi di punti appartenente ad una curva algebrica},
Rend. Circ. Mat. Palermo \textbf{7} (1893), 89--110.
\url{https://doi.org/10.1007/BF03012436}.


\bibitem[Dol82]{dolgachev-weighted}
Igor Dolgachev,
\textit{Weighted projective varieties},
in \textit{Group Actions and Vector Fields} (Vancouver, B.C., 1981), J.~B. Carrell (ed.),
Lecture Notes in Math., vol.~956, Springer, Berlin, 1982, pp.~34--71.
\url{https://doi.org/10.1007/BFb0101508}.

\bibitem[EL93]{ein-lazarsfeld-arbitrary}
Lawrence Ein and Robert Lazarsfeld,
\textit{Syzygies and Koszul cohomology of smooth projective varieties of arbitrary dimension},
Invent. Math. \textbf{111} (1993), no.~1, 51--67.
\url{https://doi.org/10.1007/BF01231279}.

Lawrence Ein and Robert Lazarsfeld,
Invent. Math. \textbf{190} (2012), no.~3, 603--646.


\bibitem[ENP20]{ein-niu-park-secant}
Lawrence Ein, Wenbo Niu, and Jinhyung Park,
\textit{Singularities and syzygies of secant varieties of nonsingular projective curves},
Invent. Math. \textbf{222} (2020), 615--665.
\url{https://doi.org/10.1007/s00222-020-00976-5}.

\bibitem[Fuj77]{fujita-equations}
Takao Fujita,
\textit{Defining equations for certain types of polarized varieties},
in \textit{Complex Analysis and Algebraic Geometry} (W.~L. Baily, Jr. and T.~Shioda, eds.), Cambridge University Press, Cambridge, 1977, pp.~165--174.
\url{https://doi.org/10.1017/CBO9780511569197.013}.

\bibitem[Gre84]{green-koszul}
Mark L. Green,
\textit{Koszul cohomology and the geometry of projective varieties},
J. Differential Geom. \textbf{19} (1984), no.~1, 125--171.
\url{https://doi.org/10.4310/jdg/1214438426}.


\bibitem[GL88]{green-lazarsfeld-boundary}
Mark Green and Robert Lazarsfeld,
\textit{Some results on the syzygies of finite sets and algebraic curves},
Compos. Math. \textbf{67} (1988), no.~3, 301--314.
\url{https://www.numdam.org/item/CM_1988__67_3_301_0/}.


\bibitem[Har77]{hartshorne} Robin Hartshorne, {\em{Algebraic Geometry}}, Graduate Texts in Mathematics \textbf{52}, Springer-Verlag, New York, 1977.


Kazuhiro Konno,



\bibitem[MS05]{miller-sturmfels}
Ezra Miller and Bernd Sturmfels,
\textit{Combinatorial Commutative Algebra},
Graduate Texts in Mathematics \textbf{227},
Springer, New York, 2005.



\bibitem[NW26]{niu-wei-symmetric}
Wenbo Niu and Peter Yi Wei,
\textit{Generalizing Green's Syzygy Theorems to Symmetric Products of Curves},
arXiv:2610.16350v2 [math.AG] (2026).
\url{https://arxiv.org/abs/2610.16350}.

\bibitem[Par98]{pardini-period-map}
Rita Pardini,
\textit{On the period map for abelian covers of projective varieties},
Ann. Scuola Norm. Sup. Pisa Cl. Sci. (4)
\textbf{26} (1998), no.~4, 719--735.
\url{https://www.numdam.org/item/ASNSP_1998_4_26_4_719_0/}.

\bibitem[Par00]{pareschi-abelian}
Giuseppe Pareschi,
\textit{Syzygies of abelian varieties},
J. Amer. Math. Soc. \textbf{13} (2000), no.~3, 651--664.
\url{https://doi.org/10.1090/S0894-0347-00-00335-0}.



\bibitem[Park26]{park-survey}
Jinhyung Park,
\textit{Syzygies of algebraic varieties through symmetric products of algebraic curves},
in \textit{Japan--Korea Developments in Pure and Applied Mathematics}, Springer Proc. Math. Stat. \textbf{546}, Springer, Singapore, 2026, pp.~73--96.
\url{https://doi.org/10.1007/978-981-95-8569-4_4}.

\bibitem[SD72]{saint-donat-curves}
B. Saint-Donat,
\textit{Sur les \'equations d\'efinissant une courbe alg\'ebrique},
C. R. Acad. Sci. Paris S\'er. A--B \textbf{274} (1972), A324--A327.


\bibitem[Stacks]{Stacks}
The Stacks Project Authors,
\emph{The Stacks Project},
\url{https://stacks.math.columbia.edu},
Lemma 30.16.1, Tag 0B5T.


\bibitem[VZB22]{voight-zureick-brown}
John Voight and David Zureick-Brown,
\textit{The canonical ring of a stacky curve},
Mem. Amer. Math. Soc. \textbf{277} (2022), no.~1362.
\url{https://arxiv.org/abs/1501.04657}.

\end{thebibliography}
\end{document}